\documentclass[10pt,twoside,letterpaper]{article}
\usepackage[preprint]{aistats2027}
\usepackage[round]{natbib}
\usepackage[protrusion=true,expansion=true]{microtype}
\usepackage{longtable,xurl}
\input{theory_preamble.tex}
\newcommand{\TrCaptionPartition}{%
\textbf{The cost of separate privatization depends on the number and sizes of centers.}
All private procedures protect replacement of one observation, with $\varepsilon=0.5$ except in (d).
In (a) and (c), $n_i=N/m$. At $m=1$ the data are pooled before privatization (central DP), and at $m=N$ each observation is privatized separately (local DP).
In (a) and (b), $\Delta=0.2$ and $k_i=k^\star(n_i\varepsilon^2)$. We calibrate each test separately to size $0.05$. The raw-sum test adds the privatized center statistics with equal weights. The likelihood-ratio test sums their log-likelihood ratios. The pooled test uses a single privatized statistic computed from all $N$ observations.
In (b), five centers have size $20+j$ and five have size $20-j$, $j=0,2,\ldots,18$. In (c) and (d), $R_C$ is the minimum worst-case MSE over linear unbiased combinations of independently privatized center means, and $R_P$ is the worst-case MSE of the privatized pooled mean. Neither estimate is projected onto $[0,1]$. In (c), the pooled and nonprivate curves nearly coincide. In (d), the ten center sizes are $(100+9j,100-j,\ldots,100-j)$, $j=0,\ldots,99$. For fixed sizes, $R_C/R_P$ approaches its upper bound $1/H$ as $\varepsilon\to0$, where $H=\sum_i(n_i/N)^2$ (Theorem~\ref{tr:thm:mse}).}

\newcommand{\TrCaptionWeights}{%
\textbf{Our variance-scaled variant keeps worst-case
MSE below $9/8$ times the optimum}. This uniform bound is sharp (Proposition~\ref{tr:prop:minweights}). For ten centers ($N=2935$), we divide each rule's worst-case MSE before projection by the minimum
$R_C$ attained by inverse-variance weighting. In (a), all centers share a common privacy budget. In (b), as $h$ increases, we assign smaller budgets to larger centers and larger budgets to smaller centers, keeping the geometric mean fixed. The upper panels show all five ratios on a logarithmic vertical scale. The lower panels use a linear vertical scale near $1$ to compare our variant with the optimum
(Appendix~\ref{sec:weighting-components}).}
\newcommand{\TrCaptionSOne}{%
\textbf{The assignment of fixed budgets affects power.}
For the Gaussian hypotheses in panels (a) and (b)
of Figure~\ref{fig:partition-power},
five centers have size $32$ and five have size $8$. At contrast $h$, five budgets are
$0.5\,2^h$ and five are $0.5\,2^{-h}$. The two curves match the larger budgets
to larger or smaller centers, holding both multisets fixed within each pair.
Every likelihood-ratio test has numerical size $0.05$. At $h=1$, powers are
$0.6423$ and $0.3474$; geometric-mean budget stays fixed across $h$.}
\newcommand{\TrCaptionSTwo}{%
\textbf{Clipping that maximizes local asymptotic power of weighted-sum tests need not maximize finite-sample likelihood-ratio power.}
Gaussian testing fixes $N=200,\Delta=0.2$ with balanced sizes and budgets
(a) $0.25$, (b) $0.5$, (c) $1$. The selected threshold is
$c_i=0.2k^\star(n_i\varepsilon^2)$; other curves use fixed $c=0.05,0.40$
or $c=\varepsilon$ from \citet{canonne2019structure}.
All likelihood-ratio tests are recalibrated at size $0.05$.
The fixed $c=0.05$ gives higher power in five of fifteen displayed
designs. We use the published clipping choice within our own
calibrated likelihood-ratio test.}
\newcommand{\TrCaptionSThree}{%
\textbf{Clipping the privatized statistic preserves its likelihood ratio
and removes tail variation.}
(a) At $m=50,n_i=4,\varepsilon=0.5,\Delta=0.2$, the log-likelihood ratio
is normalized by its positive tail value. Clipped and unclipped statistics use the same vertical normalization at the boundary of the noiseless range. (b) Power gains over $\sum_iT_i$ at size $0.05$ use the same mechanisms as
Figure~\ref{fig:partition-power}(a). At $m=50$, summing clipped statistics
recovers $97.4\%$ of the gain: powers are $0.1852,0.2207,0.2216$
for the sum, clipped sum, and likelihood ratio, respectively.}
\newcommand{\TrCaptionSFour}{%
\textbf{The selected threshold adapts to sample size and budget.}
(a) $k^\star(q)$ solves \eqref{tr:eq:root}, with $q=n\varepsilon^2$.
It matches Huber's normal-location equation at $\eta=8/(8+q)$
\citep{huber1964robust}. (b) Relative linear efficacy $E(k;q)/\rho(q)$
for $\Delta=0.4$, fixed thresholds, and the choice $c=\varepsilon$ at
$n=25,100,400$. These analytic curves concern the defined linear criterion;
finite-sample likelihood-ratio power is evaluated separately in
Figure~\ref{fig:clipping-power}.}
\newcommand{\TrCaptionSFive}{%
\textbf{Fisher information and linear efficacy distinguish nonlinear from linear use.}
(a) Under the balanced Gaussian designs through $m=50$, each criterion is
divided by its own central value. Thresholds remain $k^\star(n_i\varepsilon^2)$.
(b) At $m=50,n_i=4,\varepsilon=0.5,\Delta=0.2$, numerical likelihood-ratio
power varies with $k$. A grid search and local refinement find
$k\simeq0.19147$, power $0.222054$, compared with $0.221626$ at
$k^\star(1)\simeq0.08900$. This numerical optimum is specific to the displayed configuration.}
\newcommand{\TrCaptionSSix}{%
\textbf{Balanced partitions incur MSE inflation approaching the number of centers.}
For Bernoulli means in \eqref{tr:eq:mean}, $N=1000$, equal sizes $n_i=N/m$ with $m\mid N$,
and the common budgets shown, $R_C/R_P=(N\varepsilon^2+8m)/(N\varepsilon^2+8)$
compares minimum worst-case MSE over fixed unbiased weighted sums of separate
releases with pooled-mean MSE at the same $N,\varepsilon$, under record-level privacy.
The dotted line $m=1/H$ is an upper bound approached as $\varepsilon$ tends
to zero for each fixed $m$ (Theorem~\ref{tr:thm:mse}).
Lower ratios mean less cost from separate privatization.}
\newcommand{\TrCaptionSSeven}{%
\textbf{Weighting losses depend on size--budget configurations.}
Each empirical distribution summarizes exact MSE ratios over $500$ independent
20-center designs. Gaussian-copula correlations are (a) $-0.8$, (b) $0$,
(c) $0.8$, with sizes approximately $10$--$1000$ and budgets $0.01$--$2$
(Section~\ref{sec:weighting-components}). %Minimum, variance-scaled minimum,
The four curves compare the Li et al. weights, our variance-scaled variant, sample-size weighting and equal weighting on the same privatized means. At each horizontal-axis value, the vertical axis gives the fraction of designs for which the ratio of worst-case MSE to the minimum attained by inverse-variance weighting is at most that value. The variance-scaled variant satisfies the uniform $9/8$ bound.}
\newcommand{\TrCaptionSEight}{%
\textbf{Adding a center reduces optimal MSE but can
increase MSE under equal or sample-size weighting.} 
A new center with size $n_0$ and budget $\varepsilon_0$ joins the ten-center
base design in Section~\ref{sec:weighting-components}. The shading is the
percentage change in minimum linear MSE. %Below each boundary, the indicated
Below each boundary, adding the new center increases the worst-case MSE when the corresponding weighting rule is used both before and after the center joins.
}
\newcommand{\TrCaptionSNine}{%
\textbf{Protecting a complete center dataset changes the comparison.}
Bernoulli data have $N=1000$, equal sizes $n_i=N/m$ with $m\mid N$, and common
$\varepsilon=0.5$. Separately privatized center means use noise scale
$1/\varepsilon$; the pooled mean protects replacement of the same original
center dataset and uses scale $1/(m\varepsilon)$.
The constant estimator has worst-case MSE $1/4$.
The protected group changes with $m$. The separate-release curve gives the minimum worst-case MSE over fixed linear unbiased combinations of the privatized center means.
}
\newcommand{\TrCaptionSTen}{%
\textbf{Common independent binary distributions admit a sufficient count.}
Ten centers form level-$0.10$ Gaussian $z$-test decisions for means $0$ versus
$0.32$, followed by randomized response protecting their entire datasets
\citep{warner1965randomized}. Five centers have
$(n_i,\varepsilon_i)=(115+j,0.4\,2^{j/65})$ and five have
$(115-j,0.4\,2^{-j/65})$, with $h=j/65$.
Enumeration and boundary randomization give both tests exact size $0.05$.
The likelihood-ratio combination follows \citet{chair1986optimal}; the count
is sufficient at $h=0$. The vertical axis shows the power of the likelihood-ratio test minus the power of the count test.}

\usepackage[hidelinks]{hyperref}

\providecommand{\TrGraphicsRoot}{}
\graphicspath{{\TrGraphicsRoot}}
\begin{document}
\runningtitle{Optimizing Differentially Private Inference for Heterogeneous Data Partitions}
\twocolumn[%
\aistatstitle{Optimizing Differentially Private Inference \\ for Heterogeneous Data Partitions}%
\aistatsauthor{M. Amin Rahimian \And Marios Papachristou \And Yuxin Liu}%
\aistatsaddress{University of Pittsburgh \And Arizona State University \And University of Pittsburgh}%
]
\begin{abstract}% We study differentially private testing and mean estimation from $N$ observations

We study hypothesis testing and mean estimation from $N$ observations partitioned across $m$ centers, such as hospitals, that cannot pool records. Center $i$ adds independent noise to a statistic of its $n_i$ observations to ensure $\varepsilon_i$-differential privacy under the replacement of one observation. 
%For Gaussian mean testing, each center applies a fixed bounded function to individual observations, sums the results, and adds Laplace noise calibrated to the function's range. As the number of independent centers grows with fixed proportions of each $(n_i,\varepsilon_i)$ pair, we examine limiting power against shrinking mean differences. Among weighted-sum tests, center-specific clipping of individual observations and equal weights on the privatized statistics jointly maximize this power. The optimal clipping threshold increases strictly with $n_i\varepsilon_i^2$, so larger samples or privacy budgets permit less clipping.  %%PROMiSSED IN REBUTTAL
For Gaussian mean testing, each center applies a fixed bounded function to individual observations, sums the results, and adds Laplace noise calibrated to the function's range. We consider tests that reject when a weighted sum of the privatized center statistics is large. As the number of independent centers grows with fixed proportions of each $(n_i,\varepsilon_i)$ pair, we examine the limiting power against shrinking mean differences. %Within this class, clipping individual observations before summation and using equal weights jointly maximize this power. %%%making this more salient:
We show that the maximum limiting power over both the bounded functions and the weights is attained by clipping individual observations at center-specific thresholds before summation and weighting the privatized center statistics equally. %%%%
The optimal clipping threshold at center $i$ satisfies Huber's robust-location equation and increases strictly with $n_i\varepsilon_i^2$, so larger samples or larger privacy budgets allow for less clipping. %; thus, larger samples or privacy budgets permit less clipping. %%%%%
%For any given choice of center-specific clipping thresholds, the full-vector likelihood-ratio test maximizes finite-sample power for testing one specified Gaussian mean against another, while compressing this vector to a positive-weight scalar sum can strictly reduce statistical power.
For any given choice of center-specific clipping thresholds, the full-vector likelihood-ratio test maximizes finite-sample power for testing one specified Gaussian mean against another, while compressing this vector to a positive-weight scalar sum can strictly reduce statistical power.  %Restricting the analyst to a positive-weight sum of the privatized center statistics can strictly reduce achievable power. %%%%%%
%For $m\geq3$, using only a positive-weight sum of the original privatized statistics strictly reduces achievable power at every significance level $\alpha\in(0,1)$. 
% With at least three centers, any test based solely on a positive-weight sum of the privatized center statistics has strictly lower power at the same significance level.
%Clipping each privatized statistic to its noiseless range preserves the joint likelihood ratio, but summing the clipped statistics can discard information. %%%
%Clipping each privatized center statistic to the bounds imposed by observation clipping preserves the joint likelihood ratio, but summing the resulting statistics can discard information. 
For a common Bernoulli mean, we derive the minimum worst-case mean-squared error (MSE) among fixed linear unbiased combinations of Laplace-privatized center means. For fixed $N$, $m$, and a common privacy budget, balancing center sizes maximizes this error when designing privacy mechanisms to protect individual records (i.e., under record-level adjacency) and minimizes it when protecting one center's entire dataset (i.e., under center-level adjacency). 
%under record-level adjacency and minimizes it under whole-center adjacency, which allows replacement of all observations at one center.
 %This reversal arises because a center mean has sensitivity $1/n_i$ to replacing one observation and $1$ to replacing all observations. 
%This reversal arises because the sensitivity of a center's sample mean to replacing one observation decreases with its sample size, whereas its sensitivity to replacing all observations remains constant.  
For example, a multicenter study gains more precision by recruiting its final participant at the larger of two centers under record-level adjacency and at the smaller center under center-level adjacency. 
%We establish the minimax MSE rate $\left(1+\sum_{i=1}^{m}\min\{n_i,n_i^2\varepsilon_i^2\}\right)^{-1}$ over all estimators and mechanisms that independently privatize each center's observations under record-level $\varepsilon_i$-differential privacy. 
Under record-level adjacency, we establish the minimax MSE rate $\left(1+\sum_{i=1}^{m}\min\{n_i,n_i^2\varepsilon_i^2\}\right)^{-1}$ over all estimators and all mechanisms that operate independently across centers and satisfy $\varepsilon_i$-differential privacy at each center $i$. 
Our results show how center sizes and privacy budgets guide the construction and combination of privatized statistics.\end{abstract}
\section{Introduction}\label{sec:introduction}
%Statistical inference from separately privatized center statistics must account for both \textit{where} noise is added and \textit{how} the released statistics are combined.
%Multicenter clinical studies provide a concrete example: collaborating hospitals may seek to detect a common effect or estimate an outcome probability without pooling patient records. Each hospital can analyze its own observations jointly, but a coordinating analyst receives only privatized summaries. Distributed survival analyses and genetic association studies illustrate the relevance of this distinction between access to local observations and access to released statistics, see for instance,  \citet{papachristou2025dpinference}.
%In multicenter clinical studies, for example, collaborating hospitals may seek to detect a common effect or estimate an outcome probability without pooling patient records. \citet{papachristou2025dpinference} study this constraint in distributed survival and genetic association analyses. In our setting, each hospital serves as a center and can jointly analyze the observations in its own patient records. A coordinating analyst receives only a privatized statistic from each hospital.
A single organization may have too few observations to detect an effect reliably or estimate an outcome probability precisely. In a multicenter clinical study, for example, hospitals can combine evidence by sharing summary statistics
without pooling patient records~\citep{koga2024multisite}. Each hospital serves as a center, analyzes its own records, and sends a single privatized statistic to a coordinating analyst. Statistical power and estimation precision depend on both \textit{where} noise is added to protect patient privacy and \textit{how} the analyst
combines the released statistics. We quantify \textit{how much} statistical power and estimation precision can be lost when centers add noise separately and derive rules for combining their privatized statistics when sample sizes and privacy budgets differ across centers.

%The unit of private computation is itself an important design choice: When pooling within a healthcare organization is feasible, its hospitals can compute one joint statistic before adding noise, and, without such pooling, the protocol instead perturbs each hospital's statistic separately. These arrangements use the same patients but introduce different amounts of independent privacy noise. Unequal recruitment and different privacy budgets further change how informative each release is. Analogous questions arise whenever firms or administrative units contribute private summaries to a joint analysis. Therefore, the resulting design problem is not only how much data to collect, but also how the available data and privacy budgets should enter the analysis.

Suppose the hospitals agree on how to count patients who experience a particular outcome. Each hospital may be authorized to release its own privatized count, yet the hospitals may lack the authorization, infrastructure, or trust needed to compute the total jointly. When feasible, a trusted organization can pool patient records, or the hospitals can use secure aggregation to compute the total without disclosing their individual counts to the analyst \citep{bonawitz2017secureaggregation}. Even the exact total, however, can reveal sensitive information. An analyst who knows the outcomes of all but one patient can infer the remaining patient's outcome from the total. To limit such disclosures, we consider record-level differential privacy (DP), which restricts how much replacing one patient's record can change the distribution of the reported statistic. One way to achieve this guarantee is to add random noise before reporting the count. Computing the total jointly allows noise to be added directly to the total, avoiding the accumulation of independent noise from separately privatized hospital counts. %Secure aggregation alone does not guarantee differential privacy of the released total. Under a common record-level privacy budget, adding calibrated Laplace noise to the total can yield a more accurate estimate than summing independently privatized hospital counts.

We focus on separate privatization at each center under record-level differential privacy. We study $m$ centers with sample sizes $n_i$, privacy budgets $\varepsilon_i$, and a total sample size $N=\sum_{i=1}^m n_i$. The sample sizes and privacy budgets are public. Each record belongs to exactly one center, and we assume that all centers follow the prescribed protocol. %Each center releases one statistic using independent Laplace noise calibrated to replacement of one observation. 
Center $i$ adds independent Laplace noise to its statistic before sharing it. The noise scale equals the largest possible change in the statistic under replacement of one observation, divided by $\varepsilon_i$. In the hospital example, replacing one patient's record can change the count by at most one, so the noise scale is $1/\varepsilon_i$. 
Related settings are studied under the names inter-silo record-level differential privacy \citep{lowy2023private} and federated differential privacy
\citep{li2024federated}. %Here, \emph{center-level} refers to where the privatization occurs, and the protected units are the observations in each center (not the entire center's dataset). The local and central benchmarks instead privatize each observation separately or combine observations before privatization, respectively. 
We compare this arrangement with two benchmarks that also protect the replacement of one observation. Under local differential privacy, each observation is privatized separately. Under central differential privacy, noise is added to a statistic computed from the pooled observations. 
\textit{We ask how center sizes and privacy budgets determine statistical power and mean-squared error (MSE), and how clipping, combination, and data allocation should adapt.}
%We distinguish two potential sources of statistical loss. First, separately privatizing center statistics can reduce accuracy relative to privatizing a statistic computed from the pooled observations. Second, even for the same privatized center statistics, the way the analyst combines them can affect statistical power. Comparing different ways of combining these statistics requires no additional privacy budget.

%For Gaussian mean testing, we first consider tests that reject when a weighted sum of the privatized center statistics is large. Within this class, we study how each center should summarize its observations and how the analyst should weight the resulting privatized statistics to maximize power. To assess how much power we can lose by restricting attention to weighted sums, we compare these tests with the full-vector likelihood-ratio test, which maximizes power at a given significance level for two specified Gaussian means. An unusually large realization of Laplace noise at one center can dominate the weighted sum. We therefore ask whether clipping the privatized statistics before summation can improve statistical power.

%For Bernoulli mean estimation, we derive the exact worst-case MSE and compare separate and central privatization directly. In both models, observations are independent and share a common parameter, while centers may differ in their sample sizes and privacy budgets.
%Two distinct comparisons are essential. 
We distinguish two potential sources of statistical loss. 
First, separately privatizing center statistics can lose accuracy relative to privatizing a pooled statistic. 
%Second, even with the same private releases, restricting the analyst to their weighted sum can lose power relative to using their joint likelihood ratio. 
Second, even with the same privatized center statistics, the power of a test can depend on how the analyst combines them. 
%The second comparison does not recover access to pooled patient records.
%Gaussian mean testing allows us to separate these effects and optimize bounded per-observation contributions before Laplace noise is added.
%For Gaussian mean testing, we compare three tests that use the same privatized center statistics and require no additional privacy budget.
%For Gaussian mean testing, we compare different ways of combining the same privatized center statistics without incurring any additional privacy costs. 
%Weighted-sum tests allow us to analytically optimize both the bounded functions applied to individual observations and the weights assigned to the privatized statistics.
%We study weighted-sum tests to determine how each center should summarize its observations and how the analyst should weight the resulting privatized statistics to maximize power. %For two specified Gaussian means, the full-vector likelihood-ratio test establishes the highest attainable power at a given significance level.
%The clipped-sum test clips each privatized statistic to the range of values it could take before noise was added and then sums the clipped values.

For Gaussian mean testing, we first consider tests that reject when a weighted sum of the privatized center statistics is large. Within this class, we study how each center should summarize its observations and how the analyst should weight the resulting privatized statistics %to maximize power.%, and compare the result against the uniformly most powerful baseline of the likelihood-ratio test. 
to detect small differences in the mean. For two specified Gaussian means, we compare these tests with the full-vector likelihood-ratio test, which maximizes power at a given significance level using the same privatized statistics. 
%Comparing this test with the unweighted sum of the original privatized statistics reveals how power changes when we remove variation that leaves the likelihood ratio unchanged.
%To isolate the effect of clipping on power, we compare two tests that give all centers equal weight and differ only in whether the analyst clips the privatized statistics before summing them.
%An unusually large realization of Laplace noise at one center can dominate the weighted sum.
The Laplace noise added by a single center can be large enough to dominate the weighted sum. 
We therefore ask whether clipping the privatized statistics before summation can improve statistical power. 

%Bernoulli mean estimation provides exact worst-case MSE and a direct comparison with central privatization. In both models, heterogeneity concerns sample sizes and privacy budgets, while observations are independent and share a common parameter.
For Bernoulli mean estimation, we derive the exact worst-case MSE and compare separate and central privatization directly. In both models, observations are independent and share a common parameter, while centers may differ in their sample sizes and privacy budgets. 

\noindent\textbf{Relation to prior work.}
Private clipped likelihood-ratio tests \citep{canonne2019structure},
data-driven clipping under Gaussian differential privacy
\citep{chen2026nearoptimal}, and likelihood-ratio combination of independent
releases \citep{neyman1933efficient,tsitsiklis1993decentralized} provide important
antecedents. \citet[Section~2]{ferrando2021combining} derive inverse-variance weights for combining separately Laplace-privatized group means when the population variance is known. \citet{li2024federated} %establish privacy-adjusted weights and central--federated--local rate comparisons. 
derive weights that depend on each center's sample size and the common privacy budget. For equally sized centers with a common mean, they compare estimation rates under central, federated, and local differential privacy. 
%Our contribution is their characterization for the specified separately privatized statistics: optimal bounded contributions, lossless post-processing and strict power comparisons, exact risk, and the effect of the partition. 
%For separately privatized Laplace statistics, we characterize optimal bounded contributions for linear local power and establish lossless post-processing and strict power comparisons. 
%For Gaussian testing, we optimize observation clipping thresholds and aggregation weights for detecting small mean differences. We identify when every positive-weight sum of the privatized statistics loses power relative to the full-vector likelihood-ratio test. 
For Gaussian testing, we identify the observation clipping thresholds and aggregation weights that maximize the limiting power of weighted-sum tests when the mean difference shrinks in proportion to the inverse square root of the number of independent centers (holding the proportion of centers with each $(n_i,\varepsilon_i)$ pair fixed). 
%We also derive exact estimation risk and characterize how it changes with data partitioning and privacy-budget assignment. 
For Bernoulli estimation, we determine exactly how center sizes and privacy budgets affect the minimum worst-case MSE among linear unbiased combinations of privatized center means. We also give a simple weighting rule whose worst-case MSE is at most \(9/8\) times this minimum and show that this bound is sharp. 
%Section~\ref{tr:sec:related} details the distinctions in mechanisms, privacy definitions, and asymptotic regimes.
Section~\ref{tr:sec:related} discusses these distinctions in detail.

\subsection{Main Contributions} 
\noindent\textbf{Optimal clipping of individual observations for weighted-sum tests.}
% For Gaussian observations, we maximize the Pitman efficacy over all bounded
% per-observation contributions with Laplace noise calibrated to their range.
% The maximizing contribution is a clipped observation, whose threshold solves
% Huber's normal-location minimax equation at
% $\eta=8/(8+n_i\varepsilon_i^2)$ and increases with
% $n_i\varepsilon_i^2$ \citep{huber1964robust}.
% Theorems~\ref{tr:thm:clipping} and~\ref{tr:thm:power} translate this optimization
% into maximal local asymptotic power among the specified linear tests, not
% finite-sample optimality over all private tests.
%For Gaussian observations, we compare fixed transformations that map each observation to a bounded value before summation, with Laplace noise calibrated to the width of the transformation's range. We show that clipping each observation to an optimally chosen interval maximizes Pitman efficacy: 
Clipping observations to a wider interval preserves more information about extreme values but also increases how much replacing one observation can change the sum. For a given privacy budget, this increase in sensitivity requires more Laplace noise. 
For Gaussian observations, each center applies a fixed bounded transformation to each observation, adds the resulting values, and perturbs the total with Laplace noise calibrated to the width of the transformation's range. %We optimize over all such transformations and show that clipping each observation to an optimally chosen interval maximizes Pitman efficacy (the squared rate at which the expected test statistic changes with the common mean, divided by its variance). 

%We optimize over all such transformations and show that clipping each observation to an optimally chosen interval maximizes linear local efficacy: the squared derivative of the privatized statistic's expectation with respect to the common mean, divided by its variance, evaluated at mean zero.
We let the number of independent centers grow while holding fixed the proportion of centers with each $(n_i,\varepsilon_i)$ pair. Each additional center contributes new independent observations and draws independent Laplace noise. We optimize over all such bounded transformations and aggregation weights. At the optimum, each center clips individual observations at a threshold determined by its sample size and privacy budget, and the analyst gives equal weight to the resulting privatized sums. 
This yields the greatest limiting power among the resulting weighted-sum tests when %fixed center designs (keeping the fraction of each $(n_i,\varepsilon_i)$ pair fixed) are repeated across increasingly many independent centers and 
the tested mean difference shrinks proportionally with the inverse square root of the number of centers (Theorems~\ref{tr:thm:clipping} and~\ref{tr:thm:power}). For a fixed nonzero mean difference, the power of any consistent test approaches one. Shrinking the mean difference at this rate allows us to distinguish the limiting powers of competing tests. The optimal threshold increases with $n_i\varepsilon_i^2$: larger samples or larger privacy budgets require less clipping. The same defining equation for the optimal thresholds also appears in Huber's robust Gaussian location problem \citep{huber1964robust}.
%The optimality concerns this local asymptotic comparison, not finite-sample power among all private tests.

% \paragraph{Lossless clipping and likelihood-ratio combination.}
\noindent\textbf{Clipping privatized center statistics without losing information.} 
%Clipping a Laplace-privatized bounded sum to its noiseless support interval preserves its likelihood ratio. 
Because individual observations are clipped, each center's sum lies in a bounded interval before Laplace noise is added. 
%For Laplace noise, clipping each released statistic to the range of its noiseless sum loses no information. %Beyond the clipping range, the noise density decays at the same exponential rate for all parameter values, so that values farther out add no evidence, the clipped values form a sufficient statistic, and the likelihood ratio depends on the release only through the clipped value. 
Outside that range, the density of the released statistic has the same exponential decay rate under every parameter value, so moving farther into either tail leaves the likelihood ratio unchanged. 
For example, two values just above and far above the noiseless upper bound provide identical evidence for either hypothesis but contribute different amounts to a positive-weight sum. %The clipped releases therefore form a sufficient statistic. 
The analyst can therefore clip each privatized statistic to its noiseless range without changing the joint likelihood ratio. The vector of clipped statistics is sufficient, although summing them can discard information. 
In our Gaussian model with $m\ge3$, every test
based only on a positive-weight sum of the untransformed releases is strictly
less powerful than the full-vector Neyman--Pearson test at every size
$\alpha\in(0,1)$ (Theorem~\ref{tr:thm:strict}). %For repeated center types, linear efficacy $J$ and Fisher information $I$ govern their respective local asymptotic powers (Theorem~\ref{tr:thm:power}), and, under the specified shrinking-budget regime, $J/I\to1/2$ (Proposition~\ref{tr:prop:shrinking}).
%When each fixed combination of sample size $n_i$, privacy budget $\varepsilon_i$, and clipping threshold $k_i$ is replicated across $r$ independent centers
%As the total number $m$ of independent centers grows, with equal number ($r$) of centers using each fixed combination of sample size $n_i$, privacy budget $\varepsilon_i$, and clipping threshold $k_i$, linear efficacy $J$ determines the limiting power of the linear test which rejects the null hypothesis when a fixed weighted sum $\sum_{i=1}^m w_i T_i$ of the private center statistics exceeds a threshold calibrated to attain the prescribed type-I error. Similarly, Fisher information $I$ determines the limiting power of the likelihood-ratio test as $r$ grows (Theorem~\ref{tr:thm:power}). We also consider $r$ independent centers for each fixed pair $(n_i,e_i)$, with sample size $n_i$, privacy budget $\varepsilon_{i,r}=\tau_r e_i$ for $e_i>0$, and optimally chosen clipping thresholds. The weighted-sum test's asymptotic efficiency relative to the likelihood-ratio test, $J_r/I_r$, converges to $1/2$ as $r$ grows unbounded, provided $\tau_r$ tends to zero and $r\tau_r^2$ grows unbounded (Proposition~\ref{tr:prop:shrinking}).
%We repeat each fixed combination of sample size, privacy budget, and clipping threshold across $r$ independent centers, each contributing new observations. 
We increase the number of independent centers by a factor of $r$ while holding fixed the proportion of centers with each combination of sample size, privacy budget, and observation clipping threshold. 
For mean differences shrinking at rate $r^{-1/2}$, optimized linear local efficacy $J$ and Fisher information $I$ determine the limiting powers of the optimally weighted-sum and likelihood-ratio tests, respectively (Theorem~\ref{tr:thm:power}). %Their ratio $J/I$ is the local asymptotic relative efficiency
The ratio \(J/I\) measures the asymptotic efficiency of the optimally weighted sum relative to the full-vector likelihood-ratio test using the same privatized statistics (Pitman efficiency; see Appendix~\ref{rw:robustness}). 
With these mechanisms held fixed, the weighted-sum test needs asymptotically $I/J$ times as many centers in the same proportions to match the likelihood-ratio test's power at the same shrinking mean difference and significance level. 

We also consider shrinking budgets $\varepsilon_{i,r}=\tau_r e_i$, with fixed $n_i,e_i>0$ and optimally chosen clipping thresholds. In this regime, the relative efficiency satisfies $J_r/I_r\to1/2$ when $\tau_r\to0$ and $r\tau_r^2\to\infty$ (Proposition~\ref{tr:prop:shrinking}).

% This is a relative-efficiency loss, not a ratio of finite-sample powers.

\noindent\textbf{Exact estimation error and the cost of separate privatization.} %\textbf{Exact MSE and the effective number of centers.}
%We derive the exact worst-case MSE of every fixed linear unbiased combination of Laplace-privatized Bernoulli center means. With a common privacy budget, the optimal combination's MSE is inflated relative to central privatization by at most $H^{-1}$, where $H=\sum_i(n_i/N)^2$, and approaches this bound as $N\varepsilon^2\to0$ (Theorem~\ref{tr:thm:mse}). Variance-scaled minimum weights achieve MSE within a factor $9/8$ of the optimum (Proposition~\ref{tr:prop:minweights}). Separate one-shot minimax bounds recover the privacy-adjusted effective-sample-size rate under heterogeneous budgets (Proposition~\ref{tr:prop:minimax}).
When inferring the common success probability, $\theta$, of Bernoulli observations, we derive the exact worst-case MSE (over all values of $\theta$) of every fixed weighted sum of Laplace-privatized center means whose weights sum to one. %Here, worst-case means the largest MSE over all values of the common success probability. 
%We identify the weights that minimize this error.
Since all privatized center means attain their maximum variance at $\theta=1/2$, the minimizing weights are inversely proportional to their variances at that value. 
%With a common privacy budget $\varepsilon$, the minimum MSE is at most $H^{-1}$ times the MSE obtained by pooling the observations and privatizing their mean once, where $H=\sum_i(n_i/N)^2$. The factor $H^{-1}$ is the effective number of centers: it equals $m$ for equally sized centers and is smaller when observations are concentrated in fewer centers. The MSE ratio approaches this bound as $N\varepsilon^2$ tends to zero, when privacy noise dominates sampling variation (Theorem~\ref{tr:thm:mse}). 
We compare this minimum worst-case MSE with that obtained by pooling the same observations and privatizing their mean once, under the same common record-level privacy budget $\varepsilon$. %The MSE inflation is at most $1/H$, where $H=\sum_{i=1}^m(n_i/N)^2$, and approaches this bound as $N\varepsilon^2$ tends to zero, when privacy noise dominates sampling variation. For equally sized centers, $1/H=m$, so the bound quantifies the MSE penalty from replacing one pooled release with $m$ separate releases. For unequal sizes, $1/H$ is smaller than $m$,  giving a smaller upper bound on the MSE penalty from separate privatization than for equally sized centers 
The ratio of separate to pooled worst-case MSE is at most $1/H$, where $H=\sum_{i=1}^m(n_i/N)^2$. For equally sized centers, $1/H=m$. %With the sample shares $n_i/N$ held fixed, this ratio approaches the bound as $N\varepsilon^2$ tends to zero, when privacy noise dominates sampling variation. 
This $1/H$ upper bound is asymptotically tight as $N\varepsilon^2\to0$ with the sample shares $n_i/N$ held fixed, so that privacy noise dominates sampling variation 
(Theorem~\ref{tr:thm:mse}). A simple rule with weights proportional to $\min\{n_i,n_i^2\varepsilon_i^2/8\}$ admits a tight worst-case MSE bound of $9/8$ times the minimum in this weighted-sum class (Proposition~\ref{tr:prop:minweights}). %Separate bounds characterize the best achievable worst-case MSE, up to constant factors, when each center releases once, allowing arbitrary independent private mechanisms and estimators rather than only Laplace noise and weighted sums 
More generally, we establish the minimax MSE rate over all estimators and all mechanisms that operate independently across centers and satisfy pure $\varepsilon_i$-differential privacy at each center $i$ under record-level adjacency (Proposition~\ref{tr:prop:minimax}).

\noindent\textbf{How partitioning and privacy-budget assignment affect accuracy.} %{Partition and privacy-budget design.} 
% Splitting a center while retaining its privacy budget strictly decreases
% optimized linear local power and increases minimum linear MSE. At fixed
% $N,m$ and a common budget, balanced sizes minimize the former and maximize
% the latter. For fixed multisets of sizes and budgets, matching larger budgets
% to larger centers maximizes linear local power and minimizes linear MSE
% (Theorem~\ref{tr:thm:assignment}).
% In a separate extension protecting replacement of an entire center dataset,
% balanced sizes instead minimize the specified linear estimation risk
% (Proposition~\ref{tr:prop:whole}).
%\end{itemize}
For each allocation, let $J^\star$ denote the maximum linear local efficacy $J$ over all choices of center-specific observation clipping thresholds and $R_C$ the minimum worst-case MSE among fixed linear unbiased combinations of Laplace-privatized center means. 
Splitting an existing center into two centers with the same privacy budget replaces one private release with two, without adding observations. This strictly reduces $J^\star$ and increases $R_C$. For a fixed total sample size $N$, number of centers $m$, and common privacy budget, we show that allocating observations as equally as possible across centers minimizes $J^\star$ and maximizes $R_C$. When center sizes and the available privacy budgets are fixed, but their assignment can change, pairing larger budgets with larger centers maximizes $J^\star$ and minimizes $R_C$ (Theorem~\ref{tr:thm:assignment}). Unlike splitting an existing center, adding a new center with independent observations while retaining the existing releases strictly decreases $R_C$ (Proposition~\ref{tr:prop:joining}). Under record-level adjacency, increasing a center's sample size reduces both sampling variation and the privacy noise required to release its mean. %Because the variance of the privacy noise decreases quadratically with sample size,
At a common privacy budget, the variance of the privacy noise is proportional to $1/n_i^2$, so each additional observation contributes more to estimation precision at a larger center.  %These results protect replacement of one observation. Under the stronger guarantee protecting replacement of an entire center's dataset, equally balanced center sizes instead minimize the MSE within the specified class of private means and fixed linear unbiased estimators (Proposition~\ref{tr:prop:whole}).
These comparisons use differential privacy under \emph{record-level adjacency}, which concerns the replacement of any one observation while all other observations remain unchanged and is designed to protect individual records \citep{dwork2006calibrating,lowy2023private}. 

%We also consider a stronger requirement: the same privacy bound must hold when all observations at any one center are replaced together, with its sample size and all other centers' data unchanged. 
We also consider \emph{center-level adjacency}, under which all observations at one center may be replaced while its sample size and all other centers' data remain unchanged. 
Under this stronger privacy guarantee, for fixed $N,m$ and a common privacy budget, %equally balanced center sizes minimize 
balancing center sizes now minimizes the worst-case MSE among fixed linear unbiased combinations of the Laplace-privatized center means (Proposition~\ref{tr:prop:whole}). With optimal weights, the precision of the combined estimate is the sum of the inverse worst-case variances of the privatized center means. Each term is strictly convex in center size under record-level adjacency and strictly concave under center-level adjacency. Consequently, a multicenter study with one observation per participant gains more precision by recruiting its final participant at the larger of the two centers under record-level adjacency and at the smaller center under center-level adjacency.

The numerical comparisons connect these results to finite-sample power and MSE (Figures~\ref{fig:partition-power} and~\ref{fig:heterogeneous-weights}). In our Gaussian example, the means under the two hypotheses differ by $\Delta=0.2$, and we set the significance level to $0.05$. With five centers of size $32$, five of size $8$, and five budgets each of $1$ and $0.25$, matching the larger budgets to larger rather than smaller centers increases the numerically computed power of the likelihood-ratio test from \(34.74\%\) to \(64.23\%\) 
%raises numerically calibrated likelihood-ratio power from $0.3474$ to $0.6423$ at size $0.05$ 
(Figure~\ref{fig:budget-alignment}), keeping the data sizes and budget multiset fixed. %These are statistical comparisons conditional on the permitted privacy budgets, not recommendations to weaken protection for particular patients. 
These comparisons quantify statistical performance under the privacy budgets permitted for each center. %Likewise, splitting a fixed dataset is different from adding independent observations. 
%The clinical setting motivates the data-access problem; our experiments use controlled Gaussian and Bernoulli models rather than clinical outcome data.
Our numerical experiments use controlled Gaussian and Bernoulli models. We also use aggregate counts from four cohorts in the public UCI Heart Disease dataset to illustrate how the choice of weights affects the estimation of the pooled proportion of positive cases when outcome proportions differ across cohorts.

 %After discussing the related work in Section~\ref{tr:sec:related}, in Section~\ref{tr:sec:model} we provide the mathematical setup for the private inference, followed by the testing and estimation results in Sections~\ref{tr:sec:testing}~and~\ref{tr:sec:estimation}; simulations in Section~\ref{sec:experiments}, and conclusions and future work in Section~\ref{sec:conclusion}. The appendices contain proofs, experimental details, and further related work. 
 
 %Section~\ref{tr:sec:testing}
% studies clipping and test combination, and Section~\ref{tr:sec:estimation}
% studies exact MSE, weighting, and partition design. Section~\ref{sec:experiments} reports numerical comparisons, and
% Section~\ref{sec:conclusion} concludes; the appendices contain proofs,
% experimental details, and further related work.
%\input{sections/figure_1.tex}
\section{Related work}\label{tr:sec:related}\label{sec:related-work}

\noindent\textbf{Private inference across centers.}
Privatizing each center's statistics before sharing them places our setting between local and central privacy. Related arrangements are studied as inter-silo record-level differential privacy by \citet{lowy2023private} and federated differential privacy by \citet{li2024federated}. %Here \emph{center-level} describes where privatization occurs, and the protected unit remains one observation, as in the local and central comparisons. 
%\citet{papachristou2025dpinference} develop iterative private inference for multicenter clinical studies and discuss organizational versus hospital-level aggregation. 
\citet{papachristou2025dpinference} study multicenter clinical inference in which neighboring centers exchange privatized statistics over multiple rounds to reach a consensus. % and discuss organizational versus hospital-level aggregation. 
The authors also compare adding noise separately at each hospital with adding noise after pooling data within each organization. 
%We study separate privatization at a fixed total sample size, distinguishing the comparison with pooling from the additional effect of combining the same privatized center statistics.
In our setting, each center sends a single privatized statistic to an analyst. We compare different partitions at a fixed total sample size, using pooling as a benchmark. We also examine how statistical performance depends on the way the analyst combines the same privatized statistics.

\noindent\textbf{Private testing and clipping.}
\citet{canonne2019structure} establish sample-complexity optimality up to constants for centrally private simple-hypothesis tests using clipped log-likelihood ratios. \citet{awan2018ump} obtain finite-sample uniformly most powerful private tests for binomial data. 
%\citet{chen2026nearoptimal} develop data-driven clipping under Gaussian differential privacy, with asymptotic-efficiency and type-I-error guarantees. Our centers instead add Laplace noise separately under pure differential privacy. Their Proposition~12 shows a loss of Bahadur efficiency---an asymptotic sample-size comparison for vanishing type-II error---under fixed hypotheses and nontrivial fixed clipping, subject to their tail and noise assumptions. Our result instead concerns power for detecting smaller mean differences as more centers contribute data, in Theorem~\ref{tr:thm:power}. 
\citet{chen2026nearoptimal} develop data-driven clipping under Gaussian
differential privacy, with guarantees for type-I error and asymptotic
sample requirements. For a fixed pair of hypotheses, their
Proposition~12 shows that %nontrivial fixed clipping requires
tests based on individual log-likelihood ratios clipped to a fixed interval require asymptotically more observations than the nonprivate likelihood-ratio
test to make the probability of missing the alternative tend to zero (Bahadur efficiency),
subject to their tail and noise assumptions. %Our centers add Laplace noise separately under pure differential privacy, and Theorem~\ref{tr:thm:power} compares power for detecting shrinking mean differences as more centers contribute data. With Laplace noise scaled to the function's range, maximizing linear local efficacy over bounded functions applied separately to each observation before summation yields clipping. 
In our setting, each center adds independent Laplace noise to ensure pure differential privacy. Among bounded functions applied to individual observations before summation, with noise calibrated to each function's range, clipping maximizes the limiting power of weighted-sum tests against shrinking Gaussian mean differences (Theorems~\ref{tr:thm:clipping} and~\ref{tr:thm:power}). 
%The normalized threshold $k^\star(q_i)$, where $q_i=n_i\varepsilon_i^2$, grows without bound as $q_i\to\infty$. 
%Across designs, the optimal clipping threshold $k^\star(q_i)$ increases without bound as $q_i=n_i\varepsilon_i^2\to\infty$. In Theorem~\ref{tr:thm:power}, however, $q_i$ and $k_i$ remain fixed as the number of independent centers grows. 
Increasing a center's sample size or privacy budget reduces the importance of privacy noise relative to sampling variation, allowing for less aggressive clipping. Indeed, the optimal clipping threshold $k^\star(q_i)$ for individual observations at center $i$ grows without bound as $q_i=n_i\varepsilon_i^2\to\infty$. In Theorem~\ref{tr:thm:power}, the total sample size grows through the addition of independent centers, while each center's sample size and privacy budget remain fixed. Consequently, the optimal clipping thresholds remain finite even as the total sample size tends to infinity.
Bounded contributions have classical robustness antecedents \citep{huber1965robust,hampel1974influence}; \citet{dasarathan2014bounded} also optimize a mean--variance detection criterion for bounded transmissions over noisy channels. %Our threshold and optimal-value correspondence with Huber's normal-location calculation does not transfer a contamination-robustness guarantee. 
%The correspondence with Huber's normal-location calculation identifies the same threshold equation and an associated optimal-value identity for our Gaussian linear local efficacy criterion. 
\citet{huber1964robust} considers a Gaussian location model in which a fraction \(\eta\) of the observations may come from an arbitrary distribution and uses clipping to limit the influence of outliers. % when estimating a Gaussian location parameter in the presence of potentially contaminated observations. 
%In our setting, clipping controls the sensitivity of the released statistic to individual observations (Proposition~\ref{tr:prop:huber}). 
In our setting, clipping bounds the sensitivity of each center's sum to replacing one observation, and our optimal clipping threshold $k^\star(q_i)$ solves Huber's equation for robust Gaussian location estimation with a contamination fraction $\eta=8/(8+q_i)$ (Proposition~\ref{tr:prop:huber}). 
\citet{zhao2024userlevelhuber} instead use Huber-loss minimization for central user-level private mean estimation, including unequal sample sizes.

\noindent\textbf{Combining evidence across studies.}
\citet{vuursteen2023combined} quantify the detection cost of summing nonprivate study statistics or combining $p$-values, for example by Fisher's method, instead of pooling observations. The Test of Tests \citep{kazan2023test} runs nonprivate tests on subsets and privatizes their rejection count once. \citet{federatedtests} characterize the minimum detectable signal strength for nonparametric tests %under center-level privacy
when each center ensures record-level differential privacy. We instead compare sum-based and likelihood-ratio tests of the same \emph{separately privatized} center statistics. %Building on classical likelihood-ratio combination \citep{neyman1933efficient,tsitsiklis1993decentralized}, %we show that clipping each privatized center statistic to the range of its noiseless sum preserves its likelihood ratio for every pair of parameter values. 
%we show that, under the specified Laplace mechanisms, 
The classical likelihood-ratio test sums the log-likelihood ratios of the independent privatized center statistics \citep{neyman1933efficient,tsitsiklis1993decentralized}. When distinguishing two known signal levels in Laplace noise, the likelihood ratio is constant below the lower level and constant above the higher level \citep{marks1978detection}. In our setting, each center adds Laplace noise to a bounded random sum. We show that 
clipping each privatized center statistic to the range of its noiseless sum preserves its likelihood ratio for every pair of parameter
values. For at least three centers, we provide conditions under which every test based solely on a positive-weight sum of the untransformed statistics has strictly smaller power than the likelihood-ratio test at the same significance level.

\noindent\textbf{Asymptotic power and local privacy.}
\citet{steinberger2023efficiency} develops efficiency theory under local differential privacy; %\citet{kalinin2025efficient} identify an optimal Gaussian mean-estimation mechanism in a high-privacy regime using randomized response on a centered sign.
\citet{kalinin2025efficient} obtain an asymptotically efficient estimator of a Gaussian mean in the high-privacy regime. They first estimate the mean and then use randomized response to report whether each remaining observation exceeds that estimate. 
When each center has one observation, our mechanism clips that observation's log-likelihood-ratio contribution and adds Laplace noise. %To compare detection of small effects, we add independent centers with the same sample sizes and privacy budgets, using new observations, and let the mean difference shrink at rate $r^{-1/2}$ as the center configurations are repeated $r$ times. Here $q_i$ and normalized thresholds stay fixed. %Maximizing linear local efficacy is equivalent to maximizing local asymptotic power of the linear test in this experiment, not of the likelihood ratio test. A separate limit allows shrinking budgets. The selected thresholds need not maximize finite-sample likelihood ratio power. In this repeated-center experiment, maximizing linear local efficacy maximizes local asymptotic power within the class of upper-tail weighted-sum tests (Theorem~\ref{tr:thm:power}). 
Appendix~\ref{tr:app:details} compares optimal clipping with a simpler sign test in which each center adds Laplace noise to the difference between the numbers of observations above and below the known median under the null hypothesis.

Theorem~\ref{tr:thm:power} compares the limiting powers of the weighted-sum and likelihood-ratio tests for fixed privacy budgets. 
Proposition~\ref{tr:prop:shrinking} studies a separate limit with shrinking privacy budgets.

\noindent\textbf{Heterogeneous private estimation.}
%\citet{li2024federated} provide privacy-adjusted weights, unequal-sample-size bounds, and central--center-level--local rate comparisons. 
When the population variance is known, \citet[Section~2]{ferrando2021combining} combine separately Laplace-privatized group means using inverse-variance weights. For sub-Gaussian populations whose means may differ across centers, \citet[Theorems~1 and~2]{li2024federated}
establish minimax rates for estimating a target mean up to logarithmic factors. For equally sized centers with a common mean, \citet[Table~2]{li2024federated} compare estimation rates under central, federated, and local differential privacy. Their averaging rule also accommodates unequal sample sizes, assigning selected centers weights proportional to $\min\{n_i,n_i^2\varepsilon^2\}$ under a common privacy budget $\varepsilon$. 
\citet{cai2024functional,cai2024hetero} establish rates under heterogeneous sample sizes and privacy constraints in functional and nonparametric models. With one observation per participant, \citet{fallah2024optimal} study heterogeneous privacy requirements, and \citet{aliakbarpour2026heterogeneous} give high-probability guarantees using privacy-dependent weighting. Under user-level differential privacy, \citet{cummings2022heterogeneous} estimate the population mean of user-specific Bernoulli success probabilities when users contribute different numbers of observations. %Building on these trade-offs, our Bernoulli analysis gives
In our model, all centers share a common Bernoulli success probability, so the choice of weights affects precision without changing the estimation target. We derive the exact worst-case mean-squared error for fixed linear unbiased combinations of specified privatized center means. %We compare exact inverse-variance weights with the weighting component of \citet{li2024federated} on those same means, identifying the heterogeneous-budget substitution as an adaptation.
To isolate the effect of weighting, we apply the averaging weights of \citet[Eq.~(8)]{li2024federated} to the same privatized means, replacing $\varepsilon$ with $\varepsilon_i$ for unequal privacy budgets. %We also show that weights proportional to $\min\{n_i,n_i^2\varepsilon_i^2/8\}$ yield a worst-case MSE of at most $9/8$ times the minimum (Proposition~\ref{tr:prop:minweights}).
Our variance-scaled variant uses weights proportional to $\min\{n_i,n_i^2\varepsilon_i^2/8\}$ and has worst-case MSE at most $9/8$ times the minimum (Proposition~\ref{tr:prop:minweights}).

\noindent\textbf{Changing the partition and the protected unit.}
Our exact comparison with a pooled Laplace mechanism identifies the MSE inflation $H^{-1}$, where $H=\sum_i(n_i/N)^2$, in the limit $N\varepsilon^2\to0$ with a common budget (Theorem~\ref{tr:thm:mse}). We also characterize MSE changes from splitting centers, changing their sizes, and reassigning budgets, separately from numerical trends in finite-sample power. %Protecting an entire center dataset is a different guarantee, related to user-level local privacy \citep{kent2026userlevel}.
%Under center-level adjacency, each center plays the role of a user in user-level local differential privacy, protecting their entire datasets rather than individual records \citep{kent2026userlevel}. 
Under center-level adjacency, replacing all observations at one center corresponds to replacing one user's entire dataset under user-level local differential privacy \citep{kent2026userlevel}. 
For fixed $N$, $m$, and a common privacy budget, balancing center sizes maximizes 
%the minimum worst-case MSE 
the minimum worst-case MSE (the minimax estimation risk) over fixed linear unbiased combinations of the privatized center means 
under record-level adjacency and minimizes it under center-level adjacency (Theorem~\ref{tr:thm:assignment} and Proposition~\ref{tr:prop:whole}). 
%Under this stronger guarantee, balanced sizes minimize our specified worst-case linear MSE at fixed $N$, $m$, and a common budget, reversing the record-level adjacency result.
Appendix~\ref{app:additional-related-work} gives further details.

 \section{Problem formulation}\label{tr:sec:model}
% Center $i\in[m]$ has $n_i\ge1$ independent observations, with $N=\sum_i n_i$ and public privacy budget $\varepsilon_i>0$. Under \emph{center-level privacy}, each center shares a privatized statistic; \emph{local privacy} privatizes individual observations, and \emph{central privacy} privatizes after pooling. Related intermediate settings are called federated DP and inter-silo record-level DP \citep{li2024federated,lowy2023private}. 
Center $i\in[m]$ holds a dataset $D_i$ of $n_i\ge1$ observations. Let $X_{ij}$ denote the $j$th observation at center $i$, for $j=1,\ldots,n_i$. Each of the $N=\sum_i n_i$ observations belongs to exactly one center. The sample sizes $n_i$ and privacy budgets $\varepsilon_i>0$ are public. 
All observations are independent across and within centers. 
%We use independent, one-shot center mechanisms. Each satisfies 
Under the prescribed protocol, each center releases a single privatized statistic computed from its own observations, with noise drawn independently across centers. The analyst observes only the vector of released statistics. Under record-level adjacency, the mechanism at center $i$ satisfies 
$M_i(A\mid D_i)\le e^{\varepsilon_i}M_i(A\mid D_i')$ 
%when $D_i,D_i'$ differ in one observation. 
for every measurable event $A$ whenever $D_i'$ is obtained from $D_i$ by replacing one observation. 
Designs and all tuning parameters
are independent of the confidential sample. 
%All three comparisons protect replacement of one observation.
Conditional on the data and design, the joint distribution of the releases factors across centers. Replacing one observation at center $i$ can change only the $i$th factor. Thus, the release vector satisfies $\varepsilon_i$-differential privacy for replacements at center $i$ and $(\max_i\varepsilon_i)$-differential privacy for replacements at any center. 
% Computing several tests from the same release vector is post-processing and incurs no additional privacy cost. Fresh releases from the same observations require additional privacy accounting.

\noindent\textbf{Testing Gaussian means.}
For $X_{ij}\sim N(\theta,1)$, test $\theta=-\Delta/2$ against
$\theta=\Delta/2$, with $\Delta>0$. %Let $\psi_k(x)=\max\{-k,\min(x,k)\}$, $c_i=\Delta k_i>0$, and
Each observation $X_{ij}$ contributes $\Delta X_{ij}$ to the log-likelihood ratio in favor of the alternative. Let $\psi_k(x)=\max\{-k,\min(x,k)\}$ and $c_i=\Delta k_i>0$. Center $i$ clips each observation to $[-k_i,k_i]$, equivalently clipping its log-likelihood contribution to $[-c_i,c_i]$ since $\psi_{c_i}(\Delta X_{ij})=\Delta\psi_{k_i}(X_{ij})$. Center $i$ computes $S_i$ and releases $T_i$, where 
\begin{equation}
 S_i=\Delta\sum_j\psi_{k_i}(X_{ij}),\qquad
 T_i=S_i+\trLap(2c_i/\varepsilon_i).\label{tr:eq:mechanism}
\end{equation}
%Independent centered Laplace noise has scale as shown, and the  sensitivity is $2c_i$ \citep{dwork2006calibrating}.
Each clipped contribution lies in $[-c_i,c_i]$, so $-n_ic_i\le S_i\le n_ic_i$. Replacing one observation changes at most one contribution, making the replacement sensitivity of $S_i$ equal to $2c_i$. Center $i$ therefore adds centered Laplace noise of scale $2c_i/\varepsilon_i$ \citep{dwork2006calibrating}. We consider three ways for the analyst to combine the same privatized statistics. The \emph{weighted-sum test} uses $\sum_i w_iT_i$ with fixed weights $w_i$. We also call it a \emph{linear test} because the statistic is linear in the releases, even though each center clips its observations. Setting $w_i=1$ for all $i$ gives the \emph{raw-sum test}. The \emph{clipped-sum test} uses $\sum_i\psi_{n_ic_i}(T_i)$. The analyst clips each privatized statistic to the noiseless range of $S_i$ before summation, making this test statistic nonlinear in the releases. The \emph{full-vector likelihood-ratio test} uses the joint log-likelihood ratio $\sum_i\ell_i(T_i)$, where $\ell_i(t)=\log\{f^T_{1i}(t)/f^T_{0i}(t)\}$ and $f^T_{0i}$ and $f^T_{1i}$ are the densities of $T_i$ under the null and alternative hypotheses, respectively. Each test rejects for large values of its statistic. We calibrate each critical value separately under the null hypothesis, randomizing at equality when necessary to attain a size of $\alpha$. 

%Write $\widetilde T_i=T_i/\Delta$ and $U_i=T_i/c_i$\label{tr:eq:normalizations}.
To compare the tests' ability to detect vanishing mean differences, we increase the number of independent centers by a factor of $r$ while holding fixed the proportion of centers with each combination $(n_i,\varepsilon_i,k_i)$. We take $\Delta=h/\sqrt r$ for fixed $h>0$. The limiting power of a test at fixed size $\alpha$ under these \emph{local alternatives} is its \emph{local asymptotic power}. For the asymptotic analysis, we remove the common factor $\Delta$ by writing
$\widetilde T_i=T_i/\Delta=\sum_j\psi_{k_i}(X_{ij})+\trLap(2k_i/\varepsilon_i)$. For fixed $k_i$ and $\varepsilon_i$, the noise scale in $\widetilde T_i$ remains constant as $\Delta$ shrinks. %For numerical convolution, we use $U_i=T_i/c_i=\widetilde T_i/k_i$\label{tr:eq:normalizations}. This allows us to discretize each clipped contribution $\psi_{k_i}(X_{ij})/k_i$ on a common grid over $[-1,1]$ across centers. 
%For the finite-sample power calculations in Section~\ref{sec:experiments}, we use $U_i=T_i/c_i=\widetilde T_i/k_i$. This normalization allows us to represent each clipped contribution $\psi_{k_i}(X_{ij})/k_i$ on a common numerical grid over $[-1,1]$ across centers. 
%At reference location zero, put 
For small $\Delta$, the difference between the expected values of $\widetilde T_i$ under the alternative and null hypotheses is approximately $\Delta$ times the derivative of $\trE_\theta[\widetilde T_i]$ at their midpoint $\theta=0$. Here $\trE_0$ denotes expectation at this midpoint, whereas the finite-sample null corresponds to $\theta=-\Delta/2$. 
Holding the release mechanisms fixed, define
\[
d_i=\left.\frac{\partial}{\partial\theta}
\trE_\theta[\widetilde T_i]\right|_{\theta=0},
\qquad s_i^2=\trVar_0(\widetilde T_i).
\]
Here $d_i$ measures the response of the expected release to a small change in the population mean, and $s_i^2$ accounts for both sampling variability and privacy noise. 
%Put $q_i=n_i\varepsilon_i^2$, $A(k)=\trP(|Z|\le k)$, $B(k)=\trE\psi_k(Z)^2$, $Z\sim N(0,1)$, and $E(k;q)=A(k)^2/[B(k)+8k^2/q]$. Then $d_i=n_iA(k_i)$ and $s_i^2=n_i[B(k_i)+8k_i^2/q_i]$. % are the mean derivative and variance of $\widetilde T_i$.
Let $Z\sim N(0,1)$, with density $\phi$ and distribution
function $\Phi$. For $k>0$, $\trP(|Z|\le k)=2\Phi(k)-1$.
Writing $q_i=n_i\varepsilon_i^2$, we have
$d_i=n_i[2\Phi(k_i)-1]$ and
$s_i^2=n_i[\trVar(\psi_{k_i}(Z))+8k_i^2/q_i]$.
Define
\[
E(k;q)=\frac{[2\Phi(k)-1]^2}
{\trVar(\psi_k(Z))+8k^2/q}.
\]

% The optimized linear local efficacy and Fisher information are
We measure the \emph{linear local efficacy} of a weighted sum by the squared derivative of its mean divided by its variance, both evaluated at zero. For any nonzero weight vector $\mathbf w$, independence and the Cauchy--Schwarz inequality give
\[
\frac{(\sum_i w_i d_i)^2}{\sum_i w_i^2s_i^2}
\leq \sum_i\frac{d_i^2}{s_i^2}.
\]
For an upper-tail test, the maximizing weights are proportional to $d_i/s_i^2$ with a positive proportionality constant. For given observation clipping thresholds $\mathbf k=(k_1,\ldots,k_m)$, the optimized linear local efficacy $J$ and Fisher information $I$ are
\begin{equation}
 % J=\sum_i d_i^2/s_i^2,\qquad
 % I=\sum_i\trE_0\dot\ell_i(\widetilde T_i)^2,\label{tr:eq:Jlin}
 \begin{aligned}
J(\mathbf k)&=\sum_i J_i(k_i), &
J_i(k_i)&=\frac{d_i^2}{s_i^2}=n_iE(k_i;q_i),\\
I(\mathbf k)&=\sum_i I_i(k_i), &
I_i(k_i)&=\trE_0[\dot\ell_{0i}(\widetilde T_i)^2].
\end{aligned}
\label{tr:eq:Jlin}
\end{equation}
%where $\dot\ell_i=\partial_\theta\log f_{\theta i}|_0$ and $f_{\theta i}$ is the density of $\widetilde T_i$. Derivatives hold mechanisms fixed.
%Here $f_{\theta i}$ is the density of $\widetilde T_i$ and $\dot\ell_{0i}(t)=\left.\partial_\theta\log f_{\theta i}(t)\right|_{\theta=0}$ is its score at zero. 
In the expression for $I_i(k_i)$, $\dot\ell_{0i}(t)=\left.\partial_\theta\log f_{\theta i}(t)\right|_{\theta=0}$ is the score at zero, where $f_{\theta i}$ denotes the density of $\widetilde T_i$ under parameter $\theta$. 
Theorem~\ref{tr:thm:clipping} shows that $J^\star=\max_{\mathbf k}J(\mathbf k)$ is also the maximum linear local efficacy over all bounded observation transformations with range-calibrated Laplace noise and all aggregation weights.  
% For the two testing hypotheses, $$\ell_i(t)=\log \left \{ \frac {f^T_{1i}(t)} {f^T_{0i}(t)} \right \}$$ denotes the log-likelihood ratio of $T_i$. Tests may be randomized at a critical value to attain size $\alpha$.

\noindent\textbf{Estimating Bernoulli trial success probabilities.}
For $X_{ij}\sim\trBer(\theta)$, $\theta\in[0,1]$, %centers share
the sample mean $\bar X_i$ has replacement sensitivity $1/n_i$. We write $Y_i$ for the privatized center mean and $v_i$ for its maximum variance over $\theta$. Then
\begin{equation}
 Y_i=\bar X_i+\trLap(1/(n_i\varepsilon_i)),\qquad
 v_i=\frac1{4n_i}+\frac2{n_i^2\varepsilon_i^2}.
 \label{tr:eq:mean}
\end{equation}
%Write $\mathcal V=\sum_i v_i^{-1}$. 
%Here, $v_i$ is the largest variance of $Y_i$ over $\theta\in[0,1]$, attained at $\theta=1/2$. Its two terms account for sampling variability and privacy noise, respectively. 
The two terms in $v_i$ account for sampling variability and privacy noise, respectively. For weights fixed before observing the releases and satisfying $\sum_i w_i=1$, the estimator $\sum_i w_iY_i$ is unbiased. Since the releases are independent and $\theta=1/2$ simultaneously maximizes their variances, the worst-case MSE is exactly $\sum_i w_i^2v_i$. 
Define $\mathcal V=\sum_i v_i^{-1}$. The weights $w_i^\star=v_i^{-1}/\mathcal V$ minimize the worst-case MSE of $\sum_i w_iY_i$ among fixed weights summing to one, and the minimum is $1/\mathcal V$ (Theorem~\ref{tr:thm:mse}). These weights coincide with the inverse-variance weights of \citet[Section~2]{ferrando2021combining} when the population variance is set to the maximum Bernoulli variance $1/4$. %Bernoulli data permit exact unbiased sample-mean perturbation with finite replacement sensitivity, while Gaussian data isolate the testing effect of clipping.

%\paragraph{Private Inference Objectives.}
\noindent\textbf{Choice of models.}
%Bernoulli data permit exact, unbiased sample-mean perturbation with finite replacement sensitivity, while Gaussian data isolate the testing effect of clipping. Testing optimality concerns the specified Laplace mechanisms: clipping optimizes linear local power in Theorem~\ref{tr:thm:power}, whereas the likelihood-ratio test optimizes power for fixed mechanisms. Estimation optimizes fixed linear unbiased combinations of \eqref{tr:eq:mean}.
For Gaussian testing, lowering the clipping threshold reduces the scale of the Laplace noise but also brings the expected releases under the two hypotheses closer together. For Bernoulli estimation, the observations are bounded and their variance is determined by their mean, allowing us to calculate the exact worst-case MSE for any given allocation of observations across centers.
%Unrestricted one-shot minimax bounds and whole-center-dataset protection are treated separately in the appendix.
Appendix~\ref{tr:app:extensions} examines sample allocation under center-level adjacency, and Appendix~\ref{tr:app:minimax} establishes the minimax MSE rate over all estimators and all mechanisms that operate independently across centers under record-level differential privacy. %
 % \section{Optimal clipping \& statistical power for testing Gaussian population means}\label{tr:sec:testing}
\vspace{-10pt}
\section{Optimal Clipping \& statistical power for Gaussian mean testing}
\label{tr:sec:testing}
\vspace{-8pt}
%We present our first result.
For Gaussian testing, we study how clipping observations and combining privatized center statistics affect the ability to detect a mean difference. %We first characterize the clipping rule that maximizes the criterion governing local power. 
%We first show that clipping individual observations maximizes linear local efficacy among bounded transformations when each center calibrates Laplace noise to the range of its transformation. 
We first determine how each center's sample size and privacy budget affect its optimal threshold for clipping individual observations. 
%We then show how clipping the noisy statistics preserves the information needed for testing, identify conditions under which weighted sums lose power, and compare the limiting powers of weighted-sum and likelihood-ratio tests as more independent centers contribute data and the tested mean difference shrinks.
We then show that clipping each privatized statistic to its noiseless range preserves the likelihood ratio and identify conditions under which a weighted sum of the original releases loses power. Finally, we compare the local asymptotic powers of the optimally weighted-sum and full-vector likelihood-ratio tests based on the same releases.

\begin{trtheorem}[Optimal bounded contributions]\label{tr:thm:clipping}
% Let $q=n\varepsilon^2>0$ and $a_h=(\sup h-\inf h)/2$ for a bounded measurable contribution $h$ with $a_h>0$. For $\sum_jh(X_j)+\trLap(2a_h/\varepsilon)$, the efficacy divided by $n$ is
%Consider a center with $n$ observations and privacy budget $\varepsilon>0$, and set $q=n\varepsilon^2$. 
Consider an arbitrary center $i$. To simplify notation, write $n=n_i$, $\varepsilon=\varepsilon_i$, $X_j=X_{ij}$, and $q=n\varepsilon^2$. Let $u$ be a bounded measurable function chosen independently of the observations. Write $a_u=(\sup u-\inf u)/2$ for half the width of its range and assume $a_u>0$. Center $i$ releases the privatized sum $\widetilde T_u=\sum_{j=1}^n u(X_j)+\xi$, where $\xi\sim\trLap(2a_u/\varepsilon)$ is independent of the observations. % For the release $\sum_{j=1}^n u(X_j)+\trLap(2a_u/\varepsilon)$, %the linear local efficacy per observation is
%The linear local efficacy per observation, evaluated at $\theta=0$, 
Consequently, the linear local efficacy of $\widetilde T_u$ per observation satisfies %is given by the following expression with  $X\sim N(\theta,1)$ and $Z\sim N(0,1)$:
\begin{align}
\frac{1}{n}
\frac{\left(\left.\frac{\partial}{\partial\theta}
\mathbb E_\theta[\widetilde T_u]\right|_{\theta=0}\right)^2}
{\operatorname{Var}_0(\widetilde T_u)} &=
\frac{\{\trE[Zu(Z)]\}^2}{\trVar(u(Z))+8a_u^2/q} \nonumber \\ & \leq  2\Phi(k^\star(q))-1 =: \rho(q). \label{tr:eq:linear-efficacy-bound}
\end{align}
Here $\rho(q)$ is the maximum attainable linear local efficacy per observation, achieved by clipping each observation at the threshold $k^\star = k^\star(q)$, where
\begin{equation}
 \frac{2\phi(k^\star)}{k^\star}-2\Phi(-k^\star)=\frac8q.\label{tr:eq:root}%, \qquad \rho(q)=A(k^\star(q))
\end{equation} %Here $\phi$ and $\Phi$ denote the standard normal density and distribution function, respectively. 
For each $q>0$, the threshold equation has a unique positive solution $k^\star(q)$. Both $k^\star(q)$ and $\rho(q)$ increase strictly with $q$. 
%Both $k^\star$ and $\rho$ increase strictly. 
At the root, %$B(k^\star)+8(k^\star)^2/q=A(k^\star)$\label{tr:eq:value},
$\trVar(\psi_{k^\star}(Z))+8(k^\star)^2/q=\rho(q) = 2\Phi(k^\star)-1$, hence $k_i=k^\star(q_i)$ and equal coefficients on $T_i$ jointly attain $J^\star=\sum_i n_i\rho(q_i)$. Every maximizing transformation coincides with $u=\psi_{k^\star(q)}$ up to nonzero affine rescaling and null-set changes that do not enlarge its range.
\end{trtheorem}
Theorem~\ref{tr:thm:clipping} establishes that no bounded transformation of individual observations yields greater linear local efficacy than optimally clipping them when Laplace noise is calibrated to the range of the transformation.  %For $u=\psi_{k_i}$, center $i$ contributes $n_iE(k_i;q_i)$ to $J$ in~\eqref{tr:eq:Jlin}. 
For $u=\psi_{k_i}$, the linear local efficacy per observation in~\eqref{tr:eq:linear-efficacy-bound} is $d_i^2/(n_i s_i^2)=E(k_i;q_i)$, so center $i$ contributes $n_iE(k_i;q_i)$ to $J$ in~\eqref{tr:eq:Jlin}. 
At the optimal clipping threshold $k_i=k^\star(q_i)$, the derivative of $\trE_\theta[\widetilde T_i]$ at $\theta=0$ equals $\trVar_0(\widetilde T_i)$, and the expressions for $d_i$ and $s_i^2$ in Section~\ref{tr:sec:model} simplify to $d_i=s_i^2=n_i\rho(q_i)$. 
% \[
% d_i=s_i^2=n_i\rho(q_i),
% \qquad \frac{d_i}{s_i^2}=1.
% \]  % At $k_i=k^\star(q_i)$, the identity in Theorem~\ref{tr:thm:clipping} gives
% \[
% d_i=s_i^2=n_i\rho(q_i),
% \qquad \frac{d_i}{s_i^2}=1.
% \]
% The optimal clipping thresholds already account for differences in sample sizes and privacy budgets across centers, making equal weights optimal for combining the $\widetilde T_i$. Since $T_i=\Delta\widetilde T_i$ with a common $\Delta$, the unweighted sum of the $T_i$ used in Section~\ref{sec:experiments} also attains $J^\star$. %At the optimal clipping threshold $k_i=k^\star(q_i)$, the expressions for $d_i$ and $s_i^2$ in Section~\ref{tr:sec:model} simplify to
% \[
% d_i=s_i^2=n_i\rho(q_i),
% \qquad \frac{d_i}{s_i^2}=1.
% \]
Thus, although centers may contribute unequally to $J^\star$, the optimal clipping thresholds already account for differences in sample sizes and privacy budgets, making aggregation with equal weights ${d_i}/{s_i^2}=1$ optimal.

%The threshold is the root of Huber's robust-location equation at $\eta=8/(8+q)$ \citep{huber1964robust}
The optimal threshold also solves Huber's equation for robust Gaussian location estimation with contamination fraction $\eta=8/(8+q)$ \citep{huber1964robust}, even though our Gaussian model assumes no contamination (Proposition~\ref{tr:prop:huber}), and larger samples or budgets require less clipping. %The probability $\rho(q)$ is evaluated at the reference location. 
At $\theta=0$, $\rho(q)=\trP(|Z|\le k^\star(q))$ is the probability that clipping leaves an observation unchanged. Since the nonprivate Gaussian sum has a linear local efficacy of one per observation, $\rho(q)$ is also the fraction of this efficacy retained after optimal clipping and privatization. 
Lemma~\ref{tr:lem:general-score} extends the optimization to
regular models with a symmetric score distribution.

Clipping individual observations bounds each center's sum before privatization, but Laplace noise can push the released statistic outside this range. Theorem~\ref{tr:thm:strict} shows that the analyst can clip each privatized statistic to its noiseless range without changing the joint likelihood ratio, whereas combining the original releases into a weighted sum can strictly reduce statistical power.

\begin{trtheorem}[Sufficient clipping and strict power loss]\label{tr:thm:strict}
%For independent $T_i=S_i+\trLap(b_i)$, with fixed $a_i,b_i>0$ and $|S_i|\le a_i$ under every parameter, $C_i=\psi_{a_i}(T_i)$ is sufficient for the entire parameter family. In particular, each log-likelihood ratio $\ell_i(t)$ is constant on both exterior tails and $\ell_i(T_i)=\ell_i(C_i)$.
%Let $S_1,\ldots,S_m$ be independent with $|S_i|\le a_i$ under every parameter value. Let $T_i=S_i+\xi_i$, where the $\xi_i\sim\trLap(b_i)$ are mutually independent and independent of $(S_1,\ldots,S_m)$. The bounds $a_i>0$ and scales $b_i>0$ do not depend on the parameter. 
For bounds $a_i>0$ and noise scales $b_i>0$ that do not depend on the parameter, let $S_1,\ldots,S_m$ be independent with $|S_i|\le a_i$ under every
parameter value. Let $T_i=S_i+\xi_i$, where the $\xi_i\sim\trLap(b_i)$ are mutually independent and independent of $(S_1,\ldots,S_m)$. %%%%%
Then the vector $(C_1,\ldots,C_m)$, where $C_i=\psi_{a_i}(T_i)$, is sufficient for the entire
parameter family. In particular, the log-likelihood ratio $\ell_i(t)$ equals $\ell_i^-=\ell_i(-a_i)$ for $t\le-a_i$
and $\ell_i^+=\ell_i(a_i)$ for $t\ge a_i$. Hence $\ell_i(T_i)=\ell_i(C_i)$.
%If $m\ge3$ and each upper tail value exceeds its lower tail value, then,
If $m\ge3$ and $\ell_i^+>\ell_i^-$ for every $i$, then, for every $w_i>0$ and $0<\alpha<1$, every test based on $\sum_iw_iT_i$ with size at most $\alpha$ has strictly smaller power than the size-$\alpha$ likelihood-ratio test of the full vector. 
%These hypotheses hold for \eqref{tr:eq:mechanism}.
%In~\eqref{tr:eq:mechanism}, $a_i=n_ic_i$, $b_i=2c_i/\varepsilon_i$, and $\ell_i^+>0>\ell_i^-$ for every $i$.
For Gaussian mean testing under~\eqref{tr:eq:mechanism}, we have $a_i=n_ic_i$, $b_i=2c_i/\varepsilon_i$, and $\ell_i^+>\ell_i^-$ for every $i$.
\end{trtheorem}
The most powerful test uses $\sum_i\ell_i(T_i)$ by the
Neyman--Pearson lemma \citep{neyman1933efficient}.
%Clipping each noisy statistic preserves its likelihood ratio, while summing those clipped values need not preserve the joint likelihood ratio.
%Once $T_i$ exceeds either endpoint of its noiseless range, the distance beyond that endpoint affects the weighted sum without changing the likelihood ratio (Figure~\ref{fig:release-saturation}(a)).
When $T_i$ lies outside $[-a_i,a_i]$, moving it farther into the same tail changes the weighted sum without changing the likelihood ratio (Figure~\ref{fig:release-saturation}(a)). Thus, the clipped vector preserves the joint likelihood ratio, although summing its components can still discard information.

\begin{trtheorem}[Local power as the number of independent centers increases]\label{tr:thm:power}
%Fix finitely many combinations $(n_i,\varepsilon_i,k_i)$ of sample size, privacy budget, and clipping threshold, with positive finite parameters and $J,I>0$ in \eqref{tr:eq:Jlin}. For each combination, observe $r$ independent centers, each contributing new observations.
Fix a design for a group of $m$ centers with positive finite parameters $(n_i,\varepsilon_i,k_i)$, $i\in[m]$. Different centers may have identical parameters. Let $J,I>0$ in~\eqref{tr:eq:Jlin} refer to one such group. For each $r\ge1$, observe $r$ independent groups with this design. Each of the $rm$ centers contributes new independent observations and draws independent Laplace noise. This gives $rN$ observations while preserving the proportion of centers with each parameter combination.
For fixed $h>0$, test $\theta=-h/(2\sqrt r)$ against $\theta=h/(2\sqrt r)$. %Let $\Delta_r=h/\sqrt r$ denote the mean difference and $\widetilde T_{ai}=T_{ai}/\Delta_r$ the rescaled statistic from center $i$ in group $a$.
For $a=1,\ldots,r$ and $i=1,\ldots,m$, let $T_{ai}$ denote the statistic released by the $i$th center in the $a$th group. Write $\Delta_r=h/\sqrt r$ for the mean difference and $\widetilde T_{ai}=T_{ai}/\Delta_r$ for the rescaled statistic. 
At fixed size $\alpha\in(0,1)$, the upper-tail test of $\sum_{a=1}^r\sum_i(d_i/s_i^2)\widetilde T_{ai}$ and the likelihood-ratio
test have limiting powers
\begin{equation}
 \Phi(h\sqrt J-z_{1-\alpha}),\qquad
 \Phi(h\sqrt I-z_{1-\alpha}),\label{tr:eq:power-limits}
\end{equation}
respectively, with $z_{1-\alpha}=\Phi^{-1}(1-\alpha)$ and $J< I$. 
%Thus Theorem~\ref{tr:thm:clipping} maximizes 
The clipping thresholds and equal weights in
Theorem~\ref{tr:thm:clipping} therefore maximize local asymptotic power over fixed bounded contributions applied separately to each observation, range-calibrated Laplace noise, and upper-tail linear tests.
\end{trtheorem}
%Privacy noise remains nonnegligible for each fixed combination of sample size, privacy budget, and clipping threshold.
As $r$ increases, the observation clipping thresholds $k_i$ remain fixed, while the thresholds $c_{i,r}=\Delta_r k_i$ for the log-likelihood contributions shrink. The Laplace noise in $\widetilde T_{ai}$ retains its fixed scale $2k_i/\varepsilon_i$. %At $\theta=0$, both sampling variability and privacy noise contribute variances proportional to $r$ to the weighted sum. Consequently, privacy noise remains asymptotically nonnegligible and reduces the limiting power of the weighted-sum test. 
Under either hypothesis, the variance of the weighted sum due to privacy noise grows at the same rate as its sampling variance. Consequently, privacy noise remains asymptotically nonnegligible and reduces the limiting power of the weighted-sum test relative to the same test without added noise.

By~\eqref{tr:eq:power-limits}, maximizing local asymptotic power over observation clipping thresholds amounts to maximizing $J(\mathbf k)$ for the optimally weighted-sum test and $I(\mathbf k)$ for the full-vector likelihood-ratio test. Theorem~\ref{tr:thm:clipping} gives $\max_{\mathbf k}J(\mathbf k)=\sum_i n_i\rho(q_i)$. For the likelihood-ratio test, independence across centers gives $\sup_{\mathbf k} I(\mathbf k) =\sum_i\sup_{k>0} I_i(k)$.

Writing $f_{\theta i,k}$ for the density of
$\widetilde T_i$ at observation clipping threshold $k$,
we have
\[
I_i(k)=\int_{\mathbb R}
\frac{\left[\left.\partial_\theta f_{\theta i,k}(t)
\right|_{\theta=0}\right]^2}{f_{0i,k}(t)}\,dt.
\]
% Thus, each center's threshold can be chosen through
% a separate one-dimensional numerical optimization. For example, when $n_i=4$ and $\varepsilon_i=0.5$, linear local efficacy is maximized at $k^\star(1)\simeq0.08900$, while Fisher information is numerically maximized at $k\simeq0.19211$.
% Figure~\ref{fig:criteria}(b) and Appendix~\ref{sec:verification} illustrate how the choice of threshold affects finite-sample power.
%Since $k_i$ affects only $I_i(k_i)$
Since only $I_i(k_i)$ in the sum defining $I(\mathbf k)$ depends on $k_i$, we can optimize each center's clipping threshold independently through a one-dimensional numerical search. The resulting thresholds need not coincide with those that maximize linear local efficacy. The optimal observation clipping threshold can therefore depend on how the analyst combines the privatized statistics. %For a center with $n_i=4$ and $\varepsilon_i=0.5$, for example, the Fisher information governing the limiting power of the likelihood-ratio test ($I_i(k)$) is numerically maximized at $k\simeq0.19211$, whereas the limiting power of the weighted-sum test ($J_i(k)$) is maximized at $k^\star(1)\simeq0.08900$. 
For example, at a center with $n_i=4$ and $\varepsilon_i=0.5$, the contribution $I_i(k)$ to Fisher information is numerically maximized at $k\simeq0.19211$, whereas the contribution $J_i(k)$ to linear local efficacy is maximized at $k^\star(1)\simeq0.08900$. Figure~\ref{fig:criteria}(b) and Appendix~\ref{sec:verification} illustrate how the choice of threshold affects finite-sample power. 
%The linear test's relative efficiency is $J/I$, and Proposition~\ref{tr:prop:shrinking} gives its limit $1/2$ under a specified shrinking-budget regime.

%The linear test's local asymptotic relative efficiency is $J/I$ (Pitman efficiency; see Appendix~\ref{rw:robustness} for more information), and Proposition~\ref{tr:prop:shrinking} gives its limit, which equals $1/2$, under a specified shrinking-budget regime.
For any fixed design in Theorem~\ref{tr:thm:power}, $J(\mathbf k)<I(\mathbf k)$ (Lemma~\ref{tr:lem:FI}).
%Equality would require each center's score $\dot\ell_{0i}(t)$ to be proportional to $t$, yet the score is constant on each tail beyond the noiseless range. 
Equality would require the score $\dot\ell_{0i}(\widetilde T_i)$ at $\theta=0$ to be a nonzero multiple of $\widetilde T_i$ for every center. However, moving $\widetilde T_i$ farther into either tail beyond its noiseless range leaves the score unchanged. By~\eqref{tr:eq:power-limits}, the full-vector likelihood-ratio test therefore has strictly greater limiting power. 
The Pitman asymptotic relative efficiency of the optimally weighted-sum test is $J/I$ (Appendix~\ref{rw:robustness}). To match the likelihood-ratio test's limiting power at the same shrinking mean difference and significance level, the weighted-sum test requires asymptotically $I/J$ times as many centers in the same proportions. 
%Under the separate shrinking-budget regime of Proposition~\ref{tr:prop:shrinking}, the relative efficiency satisfies $J_r/I_r\to1/2$. 
Proposition~\ref{tr:prop:shrinking} considers a separate regime in which the centers' privacy budgets decrease as $r$ increases and shows that the relative efficiency satisfies $J_r/I_r\to1/2$. 

%\section{Mean-squared error \& optimal sample-size allocation for estimating mean of Bernoulli trials}
\section{Optimal allocation \& MSE for Bernoulli estimation}
\label{tr:sec:estimation}

%For Bernoulli estimation, we ask how to weight privatized center means and how much accuracy is lost when observations are privatized separately across centers. 
We consider linear unbiased estimators $\sum_i w_iY_i$ of the Bernoulli success probability $\theta$, with weights fixed before observing the privatized center means in~\eqref{tr:eq:mean}. Without projection onto $[0,1]$, we can determine exactly how the weights affect the contributions of sampling variability and privacy noise to the worst-case MSE at any sample size. 
We first derive the weights that minimize worst-case MSE and compare the resulting error with that obtained by pooling the observations before privatization under a common privacy budget. 

% We then examine how splitting centers, 
% %redistributing a fixed total sample
% redistributing a fixed number $N$ of observations among a fixed number $m$ of centers under a common privacy budget, and assigning privacy budgets affect estimation error and the local power criterion for Gaussian weighted-sum tests.
%We then examine how splitting a center affects estimation precision and the optimal linear local efficacy of Gaussian weighted-sum tests. 
We then examine how splitting a center affects the minimum worst-case MSE. We show that the resulting loss of estimation precision has a counterpart in Gaussian mean testing, where the same split reduces the maximum linear local efficacy of weighted-sum tests. 
For fixed $N$ and $m$ and a common privacy budget, we ask how to distribute observations across centers. Given the center sizes and a collection of potentially unequal privacy budgets, we ask how to assign these budgets to the centers.

%Let $R_C$ denote the minimum worst-case MSE among fixed linear unbiased combinations of the privatized center means. 
For the privatized center means $Y_i$ in~\eqref{tr:eq:mean} and fixed weights satisfying $\sum_i w_i=1$, let $R(\mathbf w)$ denote the worst-case MSE of $\sum_i w_iY_i$ and $R_C$ its minimum over such weights. Recall that $\mathcal V=\sum_i v_i^{-1}$ denotes the total estimation precision. For the comparison with pooling, assume a common privacy budget $\varepsilon$. Write $p_i=n_i/N$ for center $i$'s share of the observations and let $H=\sum_i p_i^2$ measure the concentration of observations across centers ($H=1/m$ for equally sized centers and $H=1$ for a single center). The privatized pooled mean has a worst-case MSE of $R_P=1/(4N)+2/(N^2\varepsilon^2)$. For Gaussian weighted-sum tests, pooling yields a maximum linear local efficacy of $N\rho(q_P)$, where $q_P=N\varepsilon^2$.

\begin{trtheorem}[Exact MSE and comparison with central privacy]\label{tr:thm:mse}
%For the privatized center means $Y_i$ in~\eqref{tr:eq:mean} and fixed weights satisfying $\sum_iw_i=1$, the worst-case MSE of $\sum_i w_iY_i$ is $R(\mathbf w)=\sum_iw_i^2v_i$. Writing $\mathcal V=\sum_i v_i^{-1}$ for the total estimation precision, its unique minimum is $R_C=1/\mathcal V$, attained at $w_i^\star=v_i^{-1}/\mathcal V$.
%For common $\varepsilon$, write $p_i=n_i/N$, $H=\sum_i p_i^2$, $q_P=N\varepsilon^2$, and $R_P=1/(4N)+2/(N^2\varepsilon^2)$.
%The two relative criteria
%Pooling the observations before privatization yields a worst-case MSE of $R_P$ for the privatized Bernoulli sample mean and a maximum linear local efficacy of $N\rho(q_P)$ for Gaussian weighted-sum tests. Relative to pooling, separate privatization retains a fraction $r_E$ of estimation precision (the reciprocal of worst-case MSE) and a fraction $r_L$ of maximum linear local efficacy. These ratios
For arbitrary privacy budgets $\varepsilon_i>0$, the worst-case MSE is $R(\mathbf w)=\sum_i w_i^2v_i$ and its minimum $R_C=1/\mathcal V$ is uniquely attained at $w_i^\star=v_i^{-1}/\mathcal V$. Under a common privacy budget $\varepsilon$, the ratios
\begin{align}
 r_E&=R_P/R_C=(1+q_P/8)\sum_i\frac{p_i^2}{1+p_iq_P/8},\nonumber\\
 r_L&=J^\star/[N\rho(q_P)]=\sum_i p_i\frac{\rho(p_iq_P)}{\rho(q_P)}
 \label{tr:eq:relative-formulas}
\end{align}
satisfy $H\le r_E,r_L\le\min\{1,(1+q_P/8)H\}$.
% \begin{equation}
%  H\le r_E,r_L\le\min\{1,(1+q_P/8)H\}.\label{tr:eq:Hbounds}
% \end{equation}
%Consequently $r_E/H,r_L/H\to1$ as $q_P\to0$, and the MSE inflation $R_C/R_P\le H^{-1}$ approaches that bound. For balanced centers,
With the sample shares $p_i$ held fixed, both $r_E$ and $r_L$ converge to $H$ as $q_P=N\varepsilon^2\to0$. Consequently, the MSE inflation factor $R_C/R_P=1/r_E$ approaches its upper bound $1/H$. For equally sized centers ($n_i=N/m$ for all $i$), $R_C=1/(4N)+2m/(N^2\varepsilon^2)$.
\end{trtheorem}
Relative to pooling, $r_E$ measures the fraction of estimation precision (inverse worst-case MSE) retained under separate privatization, and $r_L$ measures the corresponding fraction of maximum linear local efficacy for Gaussian weighted-sum tests. As privacy constraints become more stringent, both fractions approach the same concentration index $H$. For $m$ equally sized centers, for example, separate privatization retains only a fraction $1/m$ of both estimation precision and maximum linear local efficacy in the limit $N\varepsilon^2\to0$ with $m$ fixed. The exact MSE interpolates between central ($m=1$) and local ($m=N$)
Laplace privatization. Related rate comparisons and unequal-size weights
appear in \citet{li2024federated}. %Proposition~\ref{tr:prop:minimax} provides  the one-shot pure-DP Bernoulli minimax bounds.
Proposition~\ref{tr:prop:minimax} in Appendix~\ref{tr:app:minimax} establishes the minimax MSE rate over all estimators and all mechanisms that operate independently across centers under record-level differential privacy. Its proof uses the fact that projecting the optimally weighted estimate onto $[0,1]$ cannot increase its squared error.

A center with $n$ observations and a privacy budget $\varepsilon$ contributes $F_L(n,\lambda)=n\rho(n\lambda)$ to the maximum linear local efficacy $J^\star$ and $F_E(n,\lambda)=4n^2\lambda/(n\lambda+8)$ to the estimation precision $\mathcal V=1/R_C$, where $\lambda=\varepsilon^2$.

\begin{trtheorem}[Center sizes and privacy-budget assignment]\label{tr:thm:assignment}
%Write $\lambda=\varepsilon^2>0$. The contributions $F_L(n,\lambda)=n\rho(n\lambda)$ and $F_E(n,\lambda)=4n^2\lambda/(n\lambda+8)$ to $J^\star$ and $\mathcal V$ are increasing, strictly convex in $n$, and satisfy $\partial_n\partial_\lambda F>0$.
Each $F\in\{F_L,F_E\}$ is increasing in both $n$ and $\lambda$, strictly convex in $n$, and satisfies $\partial_n\partial_\lambda F>0$. 
%Splitting a center into two positive sizes with the same budget strictly decreases either summed criterion. 
Splitting a center into two nonempty centers, each with the original privacy budget, strictly decreases both $J^\star$ and $\mathcal V$ and therefore increases $R_C$. 
For fixed $N,m$ and common budget, 
%balanced sizes minimize both quantities (integer sizes differ by at most one). 
$J^\star$ and $\mathcal V$ are minimized when center sizes differ by at most one. 
For fixed multisets of sizes and budgets, matching larger budgets to larger
centers maximizes both quantities, and the opposite ordering minimizes both quantities. 
For sample-size weights $w_i=n_i/N$, the worst-case MSE is
\begin{equation}
 R_{\rm size}=\frac1{4N}+\frac2{N^2}\sum_i\varepsilon_i^{-2},
 \label{tr:eq:size-invariance}
\end{equation}
independent of that assignment. Its ratio to $R_C$ is therefore smallest
under opposite ordering and largest under the same ordering.
\end{trtheorem}
%Sample-size weighting cannot exploit beneficial budget assignment.
Strict convexity in $n$ implies that, at a common privacy budget, an additional observation contributes more to both testing efficacy and estimation precision at a larger center. %Thus, transferring one observation from a larger center to a smaller one decreases both $J^\star$ and $\mathcal V$ whenever their sample sizes differ by at least two. 
Whenever two center sizes differ by at least two, transferring one observation from the larger center to the smaller one makes their sizes more equal and strictly decreases both $J^\star$ and $\mathcal V$. 
This explains why balancing center sizes maximizes the minimum worst-case MSE.

The positive mixed derivatives imply that increasing the privacy budget from $\varepsilon_1$ to $\varepsilon_2>\varepsilon_1$ yields greater gains in both testing efficacy and estimation precision at a larger center. If the smaller of the two centers has the larger privacy budget, exchanging their budgets increases both $J^\star$ and $\mathcal V$ because the larger center gains more statistical value than the smaller one loses. %A larger center has more observations whose statistical value is limited by the privacy constraint. Relaxing that constraint therefore yields a greater absolute gain in the center's contribution to testing efficacy and estimation precision.  This explains why assigning larger privacy budgets to larger centers improves both inference criteria. 

Under sample-size weighting, multiplying each privatized center mean by $n_i/N$ reduces its Laplace noise scale to $1/(N\varepsilon_i)$, independently of the center's size. Consequently, reassigning privacy budgets leaves $R_{\rm size}$ unchanged. The ratio $R_{\rm size}/R_C$ varies across assignments entirely because the optimal MSE $R_C$ varies. 

\subsection{Data-sharing agreements and collective estimation performance}\label{sec:data-sharing-logistics}
%When hospitals or firms negotiate a data-sharing agreement, how much influence should each partner have on the combined estimate? 
In multicenter studies, sharing privatized statistics can reduce hospitals' reliance on complex data use agreements~\citep{rahimian2025privacy}. Once collaborating organizations agree on what to share, how much influence should each have on the combined estimate? In the MELLODDY drug discovery project, for example, the default weighting rule gave each observation equal weight, while alternative rules allowed pharmaceutical firms to contribute more equally to model updates~\citep{oldenhof2023industry}. If each partner acts as one center, equal weighting gives each partner the same influence, whereas sample-size weighting gives each observation the same influence. Both rules preserve unbiasedness in our model, but neither accounts for differences in privacy budgets.

%Weights proportional to $\min\{n_i,n_i^2\varepsilon_i^2/8\}$ have worst-case MSE at most $(9/8)R_C$ (Proposition~\ref{tr:prop:minweights}). 
% We next quantify the cost of basing each center's
% weight on its dominant source of uncertainty. Approximating each $v_i$ by the larger of the two variance terms in~\eqref{tr:eq:mean} gives weights proportional to $\min\{n_i,n_i^2\varepsilon_i^2/8\}$. This variance-scaled minimum rule has worst-case MSE at most $(9/8)R_C$ (Proposition~\ref{tr:prop:minweights}). 
%Motivated by the averaging weights of \citet[Eq.~(8)]{li2024federated}, we consider a variance-scaled minimum rule with weights proportional to $\min\{n_i,n_i^2\varepsilon_i^2/8\}$. 
The averaging weights of \citet[Eq.~(8)]{li2024federated}, adapted to center-specific privacy budgets, are proportional to $\min\{n_i,n_i^2\varepsilon_i^2\}$. %These weights capture the correct order
These unnormalized weights have the same order 
as each center's estimation precision $v_i^{-1}$, but omit the constants governing sampling variation and privacy noise. Accounting for these constants leads us to consider a variance-scaled variant with weights proportional to $\min\{n_i,n_i^2\varepsilon_i^2/8\}$.  %The factor $8$ ensures that the two terms in the minimum are equal precisely when the worst-case sampling variance and the privacy noise variance in~\eqref{tr:eq:mean} are equal. Despite accounting for only the larger variance component at each center, this rule has a worst-case MSE of at most $(9/8)R_C$ (Proposition~\ref{tr:prop:minweights}).
The factor $8$ makes each weight inversely proportional to the larger of the two variance components in~\eqref{tr:eq:mean}. Before projection, this rule has worst-case MSE below $(9/8)R_C$. The two-center example in Proposition~\ref{tr:prop:minweights} shows that this bound is sharp. 
%Adding independent observations reduces optimal risk (Proposition~\ref{tr:prop:joining}), and  protecting whole center datasets instead makes balanced sizes optimal (Proposition~\ref{tr:prop:whole}).

%Splitting a center redistributes a fixed number of observations. 
The terms of collaboration may also determine what constitutes a center. For example, hospitals within the same health system may be authorized to pool their observations and release a single privatized mean~\citep{papachristou2025dpinference}. Requiring separate releases instead divides the same observations among smaller centers. Adding a new center with independent observations leaves the existing releases available and increases total estimation precision $\mathcal V$. %Consequently, reoptimizing the weights strictly reduces $R_C$ (Proposition~\ref{tr:prop:joining}).
%Consequently, the participating centers can expect a strict reduction in the worst-case MSE if the weights are reoptimized. 
Consequently, reoptimizing the weights strictly
reduces the worst-case MSE $R_C$. If the agreement requires equal or sample-size weighting, however, admitting a new center can increase the worst-case MSE relative to using the same weighting rule before it joined (Proposition~\ref{tr:prop:joining}). Indeed, whether a new center is willing to join can itself depend on the privacy guarantee. For example, \citet{liu2026cournot} show how privacy noise can encourage firms in a Cournot competition  to share their demand signals by limiting what their rivals learn. 

%Beyond protecting individual patient records, a hospital may also wish to limit what other participants can infer about its own observed outcome rate. 
Beyond protecting individual patient records, a hospital may also wish to limit what other participants can infer about its own observed outcome rate~\citep{rahimian2022practical}. Under center-level adjacency, the sensitivity of each center's sample mean is $1$, regardless of its sample size. With a common privacy budget $\varepsilon$, the Laplace noise scale is therefore $1/\varepsilon$ at every center. Each center's contribution to estimation precision is now strictly concave in its sample size, so an additional observation contributes more precision at a smaller center. Therefore, for fixed $N$ and $m$, distributing observations as evenly as possible minimizes the worst-case MSE under optimal weighting (Proposition~\ref{tr:prop:whole}), whereas the allocation result in Theorem~\ref{tr:thm:assignment} gives the opposite conclusion under record-level adjacency.
%For fixed $N$ and $m$ and a common privacy budget, distributing observations as evenly as possible maximizes the worst-case MSE of the optimally weighted estimator under record-level adjacency (Theorem~\ref{tr:thm:assignment}) and minimizes it under center-level adjacency (Proposition~\ref{tr:prop:whole}).
%\begin{figure*}[t]\centering
% \includegraphics[width=\textwidth]{figures/fig1_power.pdf}
% \caption{\TrCaptionPower}\label{fig:partition-power}
% \end{figure*}
% \begin{figure*}[t]\centering
% \includegraphics[width=\textwidth]{figures/fig2_mse.pdf}
% \caption{\TrCaptionMSE}\label{fig:partition-MSE}
% \end{figure*}
% \begin{figure*}[t]\centering
% \includegraphics[width=\textwidth]{figures/fig3_weights.pdf}
% \caption{\TrCaptionWeights}\label{fig:heterogeneous-weights}
%\end{figure*}
\begin{figure*}[t]\centering
\includegraphics[width=\textwidth]{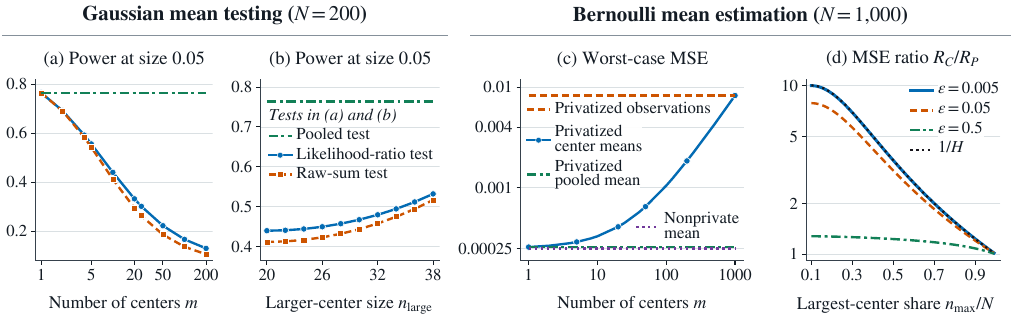}
%\caption{\TrCaptionPower}\label{fig:partition-power}
\caption{\TrCaptionPartition}\label{fig:partition-power}
\end{figure*}

\section{Numerical experiments}\label{sec:experiments}
We evaluate power at size $0.05$ for Gaussian means $-0.1$ and $0.1$, and worst-case MSE for Bernoulli means. Testing uses \eqref{tr:eq:mechanism} with $k_i=k^\star(n_i\varepsilon_i^2)$ unless stated otherwise, and estimation uses \eqref{tr:eq:mean}. %Every main comparison protects replacement of one observation. 

\subsection{Gaussian mean testing}
\label{sec:testing-experiments}

We compare the raw-sum, clipped-sum, and full-vector likelihood-ratio tests based on the same privatized center statistics, using the pooled test as a benchmark. %As shown after Theorem~\ref{tr:thm:clipping}, the chosen clipping thresholds yield $d_i=s_i^2$ at every center. Consequently, the raw-sum test maximizes linear local efficacy even when sample sizes and privacy budgets differ across centers. 
For given clipping thresholds, the weights that maximize linear local efficacy are proportional to $d_i/s_i^2$ (Section~\ref{tr:sec:model}). As shown after Theorem~\ref{tr:thm:clipping}, at $k_i=k^\star(q_i)$ we have $d_i=s_i^2$ for every center. Thus, the raw-sum test with equal weights $w_i=1$ attains the maximum linear local efficacy $J^\star$ even when sample sizes and privacy budgets differ across centers. 
%Numerical convolution calibrates each test separately, without a Gaussian approximation to the privatized distributions. 
We use numerical convolution to determine each test's critical value separately under the null hypothesis, without a Gaussian approximation of the privatized distributions. Appendix~\ref{sec:experiment-details} specifies the designs, calibration, grid refinements, and independent simulation checks.

%\paragraph{Testing.}
\noindent\textbf{Power loss relative to pooling.} 
%Figure~\ref{fig:partition-power} distinguishes separate privatization from the additional loss of summing the same center statistics. 
When each center adds independent noise to its statistic, even the full-vector likelihood-ratio test can have less power than the pooled test. %Using only the raw sum of the same releases can reduce power further because two vectors of releases can have the same sum but different likelihood ratios.
%Using only the raw sum can reduce power further because an unusually large noise realization at one center can have the same effect on the sum as evidence supporting the alternative from several centers.
Using only the raw sum can reduce power further because it prevents the analyst from distinguishing between release vectors that have the same sum but provide different amounts of evidence against the null hypothesis (e.g., an unusually large noise realization at one center can have the same effect on the sum as evidence supporting the alternative from several centers). The likelihood-ratio test can exploit these differences to achieve greater power at the same significance level.

At $m=1$, all three tests in Figure~\ref{fig:partition-power}(a) coincide. As the fixed sample is divided among more centers of equal size, both the full-vector likelihood-ratio test and the raw-sum test lose power. For every $m>1$ shown, the likelihood-ratio test is more powerful than the raw-sum test, but most of the power loss relative to pooling persists even when the analyst uses the full vector.
%In Figure~\ref{fig:partition-power}(a), the three tests coincide at $m=1$. For every other $m$ shown, separate privatization accounts for most of the power loss relative to pooling.
%At $m=1$, the three tests in Figure~\ref{fig:partition-power}(a) coincide. For every other $m$ shown, separate privatization accounts for most of the power loss relative to pooling. 
%At fixed $N=200$ and $\varepsilon=0.5$, the power of the test based on a pooled statistic privatized once is $0.7640$. 
For $N=200$, $\Delta=0.2$, and $\varepsilon=0.5$, the pooled test has power $0.7640$. 
%The likelihood-ratio test remains more powerful than the sum test as the number of balanced centers increases. 
With the same 200 observations divided equally among 50 centers, using the full vector raises power from $0.1852$ to $0.2216$, recovering only $3.64$ of the $57.88$ percentage points lost relative to the pooled test's power ($0.7640$). Separate privatization accounts for the remaining $54.24$ percentage points of lost statistical power. 

The loss from separate privatization also depends on how the observations are distributed across centers. In Figure~\ref{fig:partition-power}(b), both tests gain power as center sizes become more unequal. At fixed $m=10$, changing equal sizes to five centers of size $38$ and five of size $2$ increases likelihood-ratio power from $0.4396$ to $0.5320$. Under this unequal allocation, even the raw-sum test has higher power ($0.5167$) than the full-vector likelihood-ratio test with equal center sizes ($0.4396$). %These curves evaluate the given procedures along the displayed designs.
% The local-power expressions in Theorem~\ref{tr:thm:power}, evaluated using
% each design's total $J$ and $I$, approximate the balanced sum-test and
% likelihood-ratio powers within $0.0050$ and $0.0035$, respectively, and 
% both errors are below $0.0016$ on the unequal-size path.
% %These are numerical comparisons at fixed $N$, rather than error bounds from the asymptotic theorem. 
% These numerical discrepancies are evaluated at fixed $N$ over the displayed designs. The ratio $I/J$ of Fisher information to optimized linear local efficacy increases
% from $1.004$ to $1.723$ between the central and local endpoints.
% Post-noise clipping removes variation that is irrelevant to each center's
% likelihood ratio. At $m=50$, summing the clipped center statistics raises
% power from $0.1852$ to $0.2207$, compared with $0.2216$ for the
% likelihood-ratio test: it recovers $97.4\%$ of this particular power gap
% (Figure~\ref{fig:release-saturation}). The clipping threshold selected by
% Theorem~\ref{tr:thm:clipping} is exact for its linear criterion; for
% likelihood-ratio testing, a fixed $c=0.05$ has higher power in five of
% the fifteen designs in Figure~\ref{fig:clipping-power}.

\noindent\textbf{Clipping privatized statistics.} 
% We next ask how much of the power advantage of the full-vector likelihood-ratio test over the raw-sum test we can recover by clipping the privatized statistics before summation. Once a privatized statistic lies outside its noiseless range, moving it farther into the same tail changes the raw sum but leaves the likelihood ratio unchanged (Figure~\ref{fig:release-saturation}(a)). With 50 centers of size four, clipping each privatized statistic to its noiseless range before summation raises power from $0.1852$ to $0.2207$. This recovers $97.4\%$ of the power gap between the raw-sum test and the full-vector likelihood-ratio test ($0.2216$) (Figure~\ref{fig:release-saturation}(b)). With five centers of size $38$ and five of size $2$, clipping slightly lowers power from $0.5167$ to $0.5161$, while the full-vector likelihood-ratio test has power $0.5320$. 
We next ask how much of the power advantage of the
full-vector likelihood-ratio test over the raw-sum test
we can recover by clipping each privatized statistic
to its noiseless range before summation.
Moving a privatized statistic farther into either tail
beyond its noiseless range changes its contribution
to the raw sum but leaves its contribution to the
joint log-likelihood ratio unchanged
(Figure~\ref{fig:release-saturation}(a)).
Clipping can therefore improve power by limiting
the influence of extreme realizations of privacy
noise on the sum.
With 50 centers of size four, clipping raises power
from $0.1852$ to $0.2207$. Since the full-vector
likelihood-ratio test has power $0.2216$, clipping
recovers $97.4\%$ of its advantage over the raw-sum
test (Figure~\ref{fig:release-saturation}(b)).
With five centers of size $38$ and five of size $2$,
clipping slightly lowers power from $0.5167$ to
$0.5161$, while the full-vector likelihood-ratio
test has power $0.5320$.
Although clipping preserves the joint likelihood
ratio, it can disproportionately reduce the
contributions of smaller centers to the sum,
potentially reducing statistical power.

\IfPackageLoadedWithOptionsTF{aistats2027}{preprint}{%
To remove the variation within each tail while
preserving its average contribution to the sum,
the analyst can instead replace each release
outside its noiseless range by its conditional
mean given that it lies in that tail.
Proposition~\ref{tr:prop:tail-means} shows that applying
this nonlinear transformation before summation yields
strictly greater local asymptotic power than the raw-sum
test at the same observation clipping thresholds.
}{}

\noindent\textbf{Likelihood-ratio versus clipped-sum tests.} For $N=200$ and $\varepsilon=0.5$, the full-vector likelihood-ratio test gains $2.20$, $1.14$, and $0.094$ percentage points of power over the clipped-sum test for $10$, $20$, and $50$ equal-sized centers, respectively (Figure~\ref{fig:release-saturation}(b)). In these three designs, our implementations took comparable time to calibrate the two tests and compute their power. With $N=1024$ observations divided among $16$ centers of size $64$ and $\varepsilon=0.125$, the likelihood-ratio test raises power from $0.5419$ to $0.6219$, a gain of $8.00$ percentage points. Recall that $q_i=n_i\varepsilon_i^2$ determines the observation clipping threshold that maximizes linear local efficacy (Theorem~\ref{tr:thm:clipping}). The 50- and 16-center designs both have $q_i=1$ and use $k_i=k^\star(1)$ because the increase from $n_i = 4$ to $n_i = 64$ observations per center exactly offsets the fourfold decrease in the privacy budget ($\varepsilon_i$), keeping $q_i=n_i\varepsilon_i^2 = 1$ fixed. The analyst clips the privatized statistics at $\pm a_i$, where $a_i/b_i=n_i\varepsilon_i/2$. Thus, the upper endpoint $a_i$ is one Laplace noise scale $b_i$ in the 50-center design and four in the 16-center design. In the latter, increasing $T_i$ from $a_i/2$ to $a_i$ doubles its contribution to the clipped sum while barely changing its contribution to the joint log-likelihood ratio.

\noindent\textbf{Accuracy of asymptotic power formulas.} 
%The local-power expressions closely approximate the evaluated finite-sample powers (Appendix~\ref{sec:finite-power-checks}). 
%For the designs in Figure~\ref{fig:partition-power}(a) and (b), the local asymptotic power formulas in Theorem~\ref{tr:thm:power} closely approximate the numerically computed finite-sample powers of the raw-sum and full-vector likelihood-ratio tests (Appendix~\ref{sec:finite-power-checks}).
%Post-noise clipping improves the sum test (Figure~\ref{fig:release-saturation}), but 
%The threshold optimizing linear local power need not maximize finite-sample likelihood-ratio power (Figure~\ref{fig:clipping-power}).
%We compare the local asymptotic power formulas in Theorem~\ref{tr:thm:power} with numerically computed finite-sample powers in Appendix~\ref{sec:finite-power-checks} and show that the local asymptotic power formulas closely approximate the finite-sample powers of the raw-sum and full-vector likelihood-ratio tests. 
In Appendix~\ref{sec:finite-power-checks}, we show numerically that the local asymptotic power formulas in Theorem~\ref{tr:thm:power} closely approximate the finite-sample powers of the raw-sum and full-vector likelihood-ratio tests in Figure~\ref{fig:partition-power}(a) and (b). Across the balanced designs in Figure~\ref{fig:partition-power}(a), the maximum absolute error is below $0.50$ percentage points for the raw-sum test and $0.35$ percentage points for the full-vector likelihood-ratio test. For every design in panel (b), the absolute error is below $0.16$ percentage points for both tests.

\noindent\textbf{Observation clipping and power.} In our experiments, the observation clipping thresholds that maximize linear local efficacy and finite-sample likelihood-ratio power can differ substantially, yet the full-vector likelihood-ratio test has nearly the same power at both thresholds. For $m=50$ and $\varepsilon=0.5$, the power curve is nearly flat around its maximum (Figure~\ref{fig:criteria}(b)). Moving from $k^\star(1)\simeq0.08900$, which maximizes linear local efficacy, to $k\simeq0.19147$, which numerically maximizes finite-sample power, more than
doubles the threshold but raises power by only $0.0428$ percentage points. Across the $15$ balanced designs in Figure~\ref{fig:clipping-power}, the largest
power gain from numerically optimizing $k$ instead of using $k^\star(q_i)$ is $0.0963$ percentage points. In five of these designs, the fixed threshold $k=0.25$ yields slightly higher power than $k^\star(q_i)$. Since the Gaussian means under the two hypotheses differ by $\Delta=0.2$, clipping each observation at $k=0.25$ is equivalent to clipping its log-likelihood contribution at $c=\Delta k=0.05$ (dashed curves in
Figure~\ref{fig:clipping-power}). In all $15$ designs, $k^\star(q_i)$ also retains at least $99.5\%$ of the numerically maximized Fisher information in the privatized statistics at $\theta=0$.

\subsection{Bernoulli mean estimation}
\label{sec:estimation-experiments}

To quantify the cost of separate privatization, we compare the minimum worst-case MSE $R_C$ of a linear unbiased combination of privatized center means with the worst-case MSE $R_P$ of the privatized pooled mean. For fixed $N$ and a common record-level privacy budget $\varepsilon$, dividing the sample equally among $m$ centers leaves the sampling variance unchanged but multiplies
the privacy noise variance by $m$ relative to pooling (Figure~\ref{fig:partition-power}(c)). With $m$ also fixed, unequal center sizes reduce this cost because larger centers release more precise means and receive greater weight (panel (d)). As $\varepsilon\to0$ with center sizes held fixed, privacy noise dominates sampling variation even in the pooled mean. The MSE inflation factor $R_C/R_P$ then approaches $1/H$, where $H=\sum_i(n_i/N)^2$ (Theorem~\ref{tr:thm:mse}). This limit equals $m$ for equal sizes and decreases as observations become more concentrated.

%Figure~\ref{fig:heterogeneous-weights} compares weights on the same privatized means. It includes the minimum-weight component of \citet{li2024federated} and its variance-scaled version, alongside inverse-variance, sample-size, and equal weights. The variance-scaled rule stays near the optimum, consistent with the $9/8$ bound.
\begin{figure}[t]\centering
%\includegraphics[width=\textwidth]{figures/fig2_mse.pdf}
%\caption{\TrCaptionMSE}\label{fig:partition-MSE}
\includegraphics[width=\linewidth]{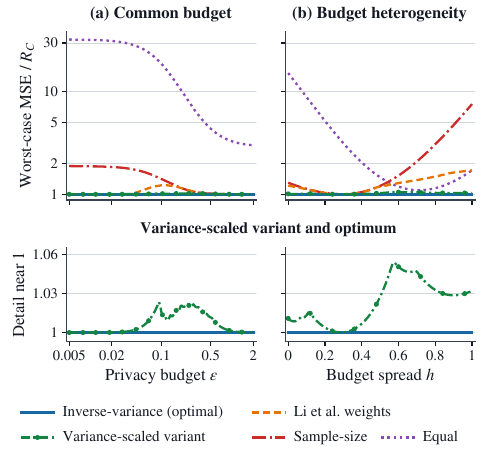}
\caption{\TrCaptionWeights}\label{fig:heterogeneous-weights}
\end{figure}

\noindent\textbf{Weighting rules and privacy budgets.} %As discussed in Subsection~\ref{sec:data-sharing-logistics}, data-sharing agreements may give equal influence to each participating center or observation. 
How much accuracy do we lose by departing from the optimal inverse-variance weights (Subsection~\ref{sec:data-sharing-logistics})? %Figure~\ref{fig:heterogeneous-weights} compares four alternative weighting rules with the optimum established in Theorem~\ref{tr:thm:mse}, using the same privatized center means.
%How much accuracy do we lose if a data-sharing agreement gives equal influence to each center or to each observation (Section~\ref{tr:sec:estimation})?
%Figure~\ref{fig:heterogeneous-weights} compares five weighting rules on the same privatized means, using optimal inverse-variance weighting as the benchmark (Theorem~\ref{tr:thm:mse}). %In panel (b), the budgets are equal at $h=0$. As the budget spread $h$ increases to $1$, larger centers receive smaller budgets while the geometric mean remains fixed. 
%In panel (b), we examine how the weighting rules perform when larger centers face more stringent privacy requirements, potentially offsetting the precision gains from their larger samples. %Starting from equal privacy budgets at $h=0$, we progressively decrease the budgets of larger centers and increase those of smaller centers as $h$ approaches $1$, keeping the geometric mean fixed. 
%As the budget spread $h$ increases from $0$ to $1$, we move from equal budgets to smaller budgets for larger centers and larger budgets for smaller centers, keeping the geometric mean fixed. 
Figure~\ref{fig:heterogeneous-weights} compares five weighting rules on the same privatized means. In panel (a), centers receive a common privacy budget. In panel (b), larger centers receive smaller privacy budgets as the budget spread $h$ increases. At $h=1$, equal weighting yields a worst-case MSE of $1.718R_C$. Sample-size weighting gives the most influence to the center with the largest privacy noise variance, raising the worst-case MSE to $7.602R_C$. 

In the same design, the averaging weights of \citet[Eq.~(8)]{li2024federated}, adapted to center-specific budgets, yield a worst-case MSE of $1.713R_C$, barely improving on equal weighting. Our variance-scaled variant reduces the excess MSE above $R_C$ from $71.3\%$ to $3.2\%$ by accounting for the factor $8$ that determines when privacy noise dominates sampling variation (Section~\ref{tr:sec:estimation}). %For any center sizes and positive budgets, the variant's worst-case MSE before projection is at most $(9/8)R_C$, or $12.5\%$ above the optimum (Proposition~\ref{tr:prop:minweights}). 
Our variance-scaled variant ignores the smaller variance component at each center, and %Its MSE ratio dips toward one when the omitted fractions of total variance are similar across centers and rises when they differ substantially. 
its efficiency depends on how much the relative importance of sampling variation, $1/(4n_i)$, and privacy noise, $2/(n_i^2\varepsilon_i^2)$, differs across centers. Ignoring the smaller variance preserves the optimal weights if its share of total variance is the same at every center. In (a), this share rises to $1/2$ at $\varepsilon=\sqrt{8/n_i}$ and then falls. Larger centers reach this point first. In both panels, the MSE ratio dips toward one when these shares are similar and peaks when they differ sharply.%In both panels, the MSE ratio peaks when this share is nearly half at some centers but is small at others. 

To examine the opposite assignment, we reverse the ordering of the privacy budgets at $h=1$. Assigning larger budgets to larger centers reduces $R_C$ from $0.000689$ to $0.000105$, while leaving the worst-case MSE under sample-size weighting unchanged, as predicted by Theorem~\ref{tr:thm:assignment} (Appendix~\ref{sec:matched-design}, Table~\ref{tab:assignments}).

\noindent\textbf{Projection onto $[0,1]$.} Although the true Bernoulli success probability $\theta$ lies in $[0,1]$, privacy noise can push the weighted estimate outside this interval. Projecting the estimate onto $[0,1]$ can only bring it closer to $\theta$ or leave it unchanged, so its squared error cannot increase. %Since projection is nonlinear, the $9/8$ guarantee in Proposition~\ref{tr:prop:minweights} applies only before projection. 
By Proposition~\ref{tr:prop:minweights}, the worst-case MSE of our variance-scaled variant after projection is therefore still at most
$(9/8)R_C$, where $R_C$ is the minimum worst-case MSE before projection. Projection makes the estimator nonlinear and can
introduce bias, so the MSE formula in Theorem~\ref{tr:thm:mse} no longer applies. Consequently, Proposition~\ref{tr:prop:minweights} does not establish the same relative guarantee
when both estimates are projected. 

We compare the five rules in Figure~\ref{fig:heterogeneous-weights}(b) after projection at eight values of $\theta$ from $0$ to $1/2$. For each budget spread $h\in\{0,0.5,1\}$, inverse-variance weighting has the smallest maximum MSE on this grid. At $h=1$ and $\theta=1/2$, the MSE of our variance-scaled variant is about $3.2\%$ higher. 
%At $h=0.5$, however, the variant has lower MSE than inverse-variance weighting at the four grid points with $\theta\le 0.1$ and higher MSE at the other four, both before and after projection. 
The weighting rule with the smallest maximum MSE need not have the smallest MSE at every value of $\theta$. At $h=0.5$, our variance-scaled variant outperforms inverse-variance weighting at the four
evaluated probabilities with $\theta\le 0.1$, while inverse-variance weighting performs better at the remaining four. This ordering holds both before and after projection. At this budget spread, $n_i\varepsilon_i^2<8$ for every center, so the variant weights centers inversely to their privacy noise variances. This favors the variant near $\theta=0$, where sampling variation vanishes.

% A controlled reassignment of fixed budgets in Appendix~\ref{sec:matched-design} shows why sample-size weights cannot exploit beneficial assignment, and  absolute MSEs accompany the deliberately extreme examples there.

% When outcome proportions differ across centers, changing the weights can change the proportion we estimate. We treat each of the four cohorts in the UCI Heart Disease dataset~\citep{janosi1989heart} as a center. Our target is the pooled proportion of positive cases, $509/920$. At a common privacy budget $\varepsilon=0.1$, we compare the estimates
% before projection, holding the records fixed and
% varying only the independent Laplace noise.
% Sample-size weighting gives each record equal weight
% and yields an unbiased estimate with a root mean
% squared error (RMSE) of $3.07$ percentage points.
% The inverse-variance weights in
% Theorem~\ref{tr:thm:mse} reduce the standard deviation
% of the noise to $2.93$ percentage points but give
% the two smaller cohorts less weight than their
% shares of the sample. These cohorts have the highest
% proportions of positive cases, so the estimate is
% biased downward by $4.19$ percentage points and
% the RMSE rises to $5.12$ percentage points.

\noindent\textbf{Application to heart disease data.} We next apply the weighting rules to aggregate counts from the four cohorts in the UCI Heart Disease dataset~\citep{janosi1989heart}. Treating each cohort as a center, we ask how accurately we can estimate the pooled empirical proportion of positive cases, $509/920$, from the four privatized cohort proportions. At a common privacy budget $\varepsilon=0.1$, we compare the estimates before projection, holding the records fixed and varying only the independent Laplace noise. Sample-size weighting gives each record equal weight and yields an unbiased estimate with a root mean squared error (RMSE) of $3.07$ percentage points. The inverse-variance weights in Theorem~\ref{tr:thm:mse} reduce the standard deviation of the privacy noise to $2.93$ percentage
points but give the two smaller cohorts less weight than their shares of the sample. Since these cohorts have the highest observed proportions of positive cases, the resulting estimate has a bias of $-4.19$ percentage points relative to the pooled empirical proportion, raising the RMSE to $5.12$ percentage points. %Thus, reducing the variance of the privacy noise can come at the cost of less accurately representing the pooled sample.
This example illustrates the importance of choosing weights according to the estimation target. While inverse-variance weighting minimizes the worst-case MSE for a common Bernoulli success probability (Theorem~\ref{tr:thm:mse}), sample-size weighting preserves each cohort's contribution to the pooled empirical proportion.
%For a common Bernoulli mean, inverse-variance weighting minimizes worst-case MSE among fixed linear unbiased combinations of the privatized center means. For the pooled empirical proportion, sample-size weighting avoids bias by preserving each cohort's share of the sample.
%\section{Conclusion \& future directions}
\section{Concluding Remarks}\label{sec:conclusion}
Separate privatization makes inference depend on center sizes and privacy budgets as well as total sample size. %For testing, optimal bounded contributions for linear local power are clipped, but the likelihood-ratio test extracts additional power from the resulting privatized distributions. 
For Gaussian mean testing, our rule clips individual observations at a threshold that increases with the center's sample size and privacy budget. Each center adds Laplace noise to the sum of its clipped observations. As the number of independent centers grows with fixed proportions of each sample size and privacy budget pair, these thresholds and equal weights on the privatized statistics maximize local asymptotic power among the weighted-sum tests we study.

The analyst can then clip each privatized statistic to its noiseless range. How far the statistic falls beyond either boundary affects the raw sum but leaves the joint likelihood ratio unchanged. With at least three centers, the full-vector
likelihood-ratio test has strictly greater finite-sample power than any test of the same size $\alpha\in(0,1)$ based on a positive-weight sum of the original privatized statistics. %Our numerical comparisons leave open how to choose the centers' release mechanisms through joint finite-sample optimization of clipping and likelihood-ratio tests to maximize this power.
Our numerical comparisons of observation clipping thresholds leave open how to choose the centers' release mechanisms jointly to maximize the finite-sample power of the full-vector likelihood-ratio test. 

%For estimation, exact MSE comparisons show how data allocation and budget assignment affect precision and why sample-size weights can miss gains from that assignment.
For a common Bernoulli mean, matching larger record-level privacy budgets to larger centers minimizes worst-case MSE under inverse-variance weighting. Under sample-size weighting, reassigning the same budgets leaves this error unchanged. 
%The variance-scaled minimum rule provides a close, explicit comparator to exact variance weighting. 
% Before projection, the worst-case MSE of our
% variance-scaled variant is at most $9/8$ of optimum using inverse-variance weighting. 
% Before projection, the worst-case MSE of our variance-scaled variant is at most $9/8$ times the minimum attained by inverse-variance weighting.
Before projection, our variance-scaled variant keeps the worst-case MSE below $9/8$ times the minimum attained by inverse-variance weighting. The bound is sharp even for two centers.
%Extending the analysis to unknown nuisance parameters and joint finite-sample optimization of clipping and likelihood-ratio power are natural next questions.

In the UCI Heart Disease example (Section~\ref{sec:estimation-experiments}), sample-size weighting estimates the pooled empirical proportion of positive cases without bias. Inverse-variance weighting reduces the variance of the privacy noise but biases the estimate downward because the two cohorts with
the highest observed proportions receive less weight than their shares of the sample. Before optimizing precision for a population mean, we must specify each center's share of the target population. If success probabilities differ across centers, departing from those shares can introduce bias (Remark~\ref{tr:rem:target}).

Extending the analysis to models with unknown nuisance parameters remains an open question. %Small hospitals may serve patient groups poorly represented elsewhere. When treatment effects vary across hospitals, this raises a fairness question for private data collection~\citep{ko2025fairness}. How should we assign privacy budgets and weight hospital estimates to improve overall precision while preserving accuracy for these groups? 
A further direction is to relax the assumption of identically distributed observations across centers and study the resulting bias--variance trade-off. Hospitals may differ in patient demographics, baseline risks, and treatment effects, as well as sample sizes and privacy budgets. Combining their data can reduce variance while introducing bias relative to a specified target population. %Small hospitals may also provide information about minority populations poorly represented elsewhere, so weighting centers to improve overall precision may compromise accuracy for these groups. 
%Finally, understanding how privacy protection interacts with these differences would connect our analysis to fairness in socio-demographic data collection \citep{ko2025fairness}. 
Small hospitals may also serve patient groups poorly represented elsewhere. When treatment effects vary across hospitals, this raises a fairness question for private data collection~\citep{ko2025fairness}. How should we assign privacy budgets and weight hospital estimates to improve overall precision while preserving accuracy for these groups? 
Further extensions include survival analysis with censored outcomes, genetic association testing, and sequential inference for epidemiological surveillance and clinical trials with rolling recruitment \citep{papachristou2025dpinference}.

\noindent \textbf{Code and data availability.}
See our \href{https://github.com/aminrahimian/opt-dp-inference-data-partitions}{GitHub repository}
for code, data, and instructions.
\label{tr:end-paper}
%\clearpage
%\section*{AI Use Statement}
% Generative AI tools were used to assist with literature searches, mathematical
% derivations and proof checking, numerical-code development, 
% and drafting and revision of the text. Responsibility for the accuracy,
% attribution, and reproducibility of the submitted material rests with the authors.

\noindent \textbf{AI use statement.} Generative AI tools (GPT-6.3 Astra and Claude Opus 5.5) were used to assist with mathematical derivations and proof checking, coding, analyzing data, refining sentence structure, improving clarity, and ensuring conciseness in the manuscript. After using these tools, the authors reviewed and edited the content as needed.  Full responsibility for the content, accuracy, attribution, and reproducibility of the published article rests with the authors. 
\bibliography{references}
\IfPackageLoadedWithOptionsTF{aistats2027}{preprint}{}{%
\clearpage
\section*{Checklist}\label{sec:reproducibility-checklist}

\begin{enumerate}

  \item For all models and algorithms presented, check if you include:
  \begin{enumerate}
    \item A clear description of the mathematical setting, assumptions, algorithm, and/or model. [Yes]%% Section~\ref{tr:sec:model} defines the observations, adjacency relation, privacy mechanisms, and inference objectives; Sections~\ref{tr:sec:testing}--\ref{tr:sec:estimation} state the results.
    \item An analysis of the properties and complexity (time, space, sample size) of any algorithm. [Yes]%% Sections~\ref{tr:sec:testing}--\ref{tr:sec:estimation} analyze power and risk as functions of sample sizes and privacy budgets. Appendix~\ref{sec:software} also states the cost of constructing the releases and linear estimates.
    \item (Optional) Anonymized source code, with specification of all dependencies, including external libraries. [Yes]%% The anonymized code supplement includes the source files, execution instructions, and dependency specifications.
  \end{enumerate}

  \item For any theoretical claim, check if you include:
  \begin{enumerate}
    \item Statements of the full set of assumptions of all theoretical results. [Yes]%% Assumptions are stated in Section~\ref{tr:sec:model}, each result, and the corresponding appendix statements.
    \item Complete proofs of all theoretical results. [Yes]%% Appendix~\ref{tr:app:mainproofs} gives the proofs of the five main theorems; the other theory appendices prove the supporting results and extensions.
    \item Clear explanations of any assumptions. [Yes]%% The model and theorem statements distinguish one-observation and whole-center protection, fixed mechanisms, and the asymptotic regimes.
  \end{enumerate}

  \item For all figures and tables that present empirical results, check if you include:
  \begin{enumerate}
    \item The code, data, and instructions needed to reproduce the main experimental results (either in the supplemental material or as a URL). [Yes]% The supplement contains the numerical data, source code, and commands for regenerating the figures, tables, and numerical calculations.
    \item All the training details (e.g., data splits, hyperparameters, how they were chosen). [Not Applicable]% No model training or data splitting is used. Simulation designs, clipping choices, numerical resolutions, and seeds are specified in Appendix~\ref{sec:experiment-details}.
    \item A clear definition of the specific measure or statistics and error bars (e.g., with respect to the random seed after running experiments multiple times). [Yes]%% Section~\ref{sec:experiments}, the captions, and Appendix~\ref{sec:experiment-details} define power, MSE, design variation, and pointwise Monte Carlo intervals.
    \item A description of the computing infrastructure used. (e.g., type of GPUs, internal cluster, or cloud provider). [No]%% Appendix~\ref{sec:software} records the CPU-based verification environment; the hardware used for the archived Monte Carlo runs was not recorded.
  \end{enumerate}

  \item If you are using existing assets (e.g., code, data, models) or curating/releasing new assets, check if you include:
  \begin{enumerate}
    \item Citations of the creator If your work uses existing assets. [Yes]%% The text cites the sources of the statistical comparisons. The supplement identifies and credits the external software dependencies.
    \item The license information of the assets, if applicable. [No]%% Upstream dependency information is provided in the supplement, but no explicit reuse license is specified for the new code and synthetic data.
    \item New assets either in the supplemental material or as a URL, if applicable. [Yes]%% The source code and synthetic numerical data are included in the supplement.
    \item Information about consent from data providers/curators. [Not Applicable]%% All observations are generated from the specified probability models; there are no external data providers or curators.
    \item Discussion of sensible content if applicable, e.g., personally identifiable information or offensive content. [Not Applicable]%% No personal records, identifying information, or offensive content are used.
  \end{enumerate}

  \item If you used crowdsourcing or conducted research with human subjects, check if you include:
  \begin{enumerate}
    \item The full text of instructions given to participants and screenshots. [Not Applicable]%% There are no human participants or crowdsourcing tasks.
    \item Descriptions of potential participant risks, with links to Institutional Review Board (IRB) approvals if applicable. [Not Applicable]%% No research with human subjects was conducted.
    \item The estimated hourly wage paid to participants and the total amount spent on participant compensation. [Not Applicable]%% No participants were recruited or compensated.
  \end{enumerate}

\end{enumerate}

}
\clearpage
\onecolumn
\appendix
\section{Additional related work}\label{app:additional-related-work}

\subsection{The statistics available for combined inference}\label{rw:available-statistics}
Our comparison depends on both the protected change in the data and the statistics available to the analyst. Under the sensitivity-based guarantee of \citet{dwork2006calibrating}, an observation may be protected either before or after combination with other observations. %The one-observation endpoint is related to the local-privacy models of \citet{kasiviswanathan2011learn,duchi2018}; the intermediate arrangement is related to \citet{lowy2023private,li2024federated}. 
When each center holds one observation, our setting is closely related to the local privacy models of \citet{kasiviswanathan2011learn,duchi2018}. Allowing each center to combine several observations before privatization connects our setting to the models of \citet{lowy2023private,li2024federated}.

%Our model uses independent, single-round privatization at centers. Networked inference addresses an additional question: \citet{papachristou2025dpestimation,papachristou2025dpinference} analyze private estimation and inference through repeated exchanges among neighboring participants. Our analysis instead fixes the partition and examines the test or estimator formed from the privatized center statistics. 
% In our model, each center sends the analyst a single privatized statistic. In the networked settings studied
% by \citet{papachristou2025dpestimation,papachristou2025dpinference}, neighboring participants exchange information repeatedly.
In the networked settings studied by
\citet{papachristou2025dpestimation,papachristou2025dpinference}, participants repeatedly exchange information with their
neighbors to refine their estimates or update their
beliefs about competing hypotheses. In our model, each
center sends the analyst a single privatized statistic
based on its own observations. We ask how much the
analyst can gain in testing power or estimation accuracy
by combining the same releases in different ways. 
Variance-based combination of private treatment-effect estimates \citep{koga2024multisite} and secure aggregation for private experiment analysis \citep{chen2024experiment} provide related applications.

%Secure aggregation allows distributed observations to contribute to a disclosed aggregate while concealing the individual summands \citep{bonawitz2017secureaggregation}. 
A center may be authorized to release its own privatized statistic even when the centers lack permission to pool records with a trusted organization or to compute a total
jointly. When joint computation is feasible, secure
aggregation can hide each center's contribution from the
analyst~\citep{bonawitz2017secureaggregation}; however, releasing the exact total can still violate record-level differential privacy. 
\citet{kairouz2021discretegaussian} combine distributed noise generation with secure aggregation so that the server observes only the noisy sum. %Those procedures change both the analyst's observations and the privacy accounting. In our model, the analyst observes the full vector of separately privatized statistics before any further combination. Similarly, \citet{federatedtests} establish an advantage from shared randomness in nonparametric private testing. Their comparison concerns the stated signal class and protocol resources. Conditional on a public random seed, independently randomized center statistics can still have a product likelihood.
 In our model, the privacy guarantee must cover the full vector of releases observed by the analyst.

% \citet{federatedtests} show that shared randomness can
% reduce the signal strength needed for detection in
% private nonparametric testing. %Suppose a public random seed drawn independently of the data determines the clipping thresholds. If, for each fixed seed, the center  draw noise independently and the mechanism at each center $i$ satisfies $\varepsilon_i$-differential privacy, the argument in Section~\ref{tr:sec:model} applies even when the analyst knows the seed.
% %Conditional on the seed, independence across centers lets us factor the joint likelihood and add the variances of the weighted center estimates. Coordinated noise can invalidate both calculations. For example, if two centers add the same Laplace noise with opposite signs to their counts, adding the releases reveals the exact total.
% In one of their tests, the centers use the same random
% rotation to spread the signal across coordinates and
% draw their privacy noise independently. Our model requires no shared randomness. The privacy
% argument in Section~\ref{tr:sec:model} also applies if
% the centers share a public random seed independent of
% the data, provided that for every fixed seed the centers
% draw noise independently and each center's mechanism
% satisfies its stated privacy guarantee.

\citet{federatedtests} show that shared randomness can reduce the signal strength needed for detection in private nonparametric testing. When centers report privatized summaries of only a subset of coordinates, they can miss a signal concentrated in the omitted coordinates. In one of their tests, the centers first apply the same random rotation to their observations. The rotation mixes the original coordinates, so even a signal confined to one coordinate can contribute to every reported coordinate. Because the rotation is common to all centers, each reported coordinate corresponds to the same linear combination at every center. The analyst can therefore average the corresponding summaries across centers to reduce the variance due to independent privacy noise.

Our Gaussian mean test requires no shared randomness. Each observation is scalar, and the clipping threshold $k_i=k^\star(n_i\varepsilon_i^2)$ that maximizes linear local efficacy depends only on the public sample size and privacy budget at center $i$. The privacy argument in Section~\ref{tr:sec:model} also applies if the centers share a public random seed independent of the data, provided that for each fixed seed the centers draw their noise independently and each center's mechanism satisfies its stated privacy guarantee.

Independence across centers lets us factor the joint likelihood and add the variances of the weighted center estimates. With a shared public seed, these calculations apply conditional on the seed. Coordinated noise can invalidate both calculations and compromise privacy. For example, if two centers add the same Laplace noise with opposite signs to their counts, summing the releases reveals the exact total.

\subsection{Clipping, robustness, and the choice of a statistical criterion}\label{rw:robustness}
%Clipping predates private inference. 
Clipping predates private inference and has long been used in robust statistics to limit the influence of extreme observations. \citet{huber1964robust} studies robust location estimation, \citet{huber1965robust} constructs robust probability-ratio tests, and \citet{hampel1974influence} analyzes local robustness through influence functions. \citet{dwork2009robust} use robust estimators to construct private procedures, and \citet{avellamedina2021privacy} develops private parametric estimation and testing from bounded-influence estimators. \citet{li2022robust} explicitly impose both contamination and local-privacy constraints. \citet{zhao2024userlevelhuber} construct a central user-level mean estimator by minimizing a weighted sum of Huber losses of participant means and then adding Gaussian noise calibrated by smooth sensitivity. Their weights and Huber thresholds adapt to unequal sample sizes. This differs from choosing bounded functions applied separately to each observation before summation and adding Laplace noise separately at each center. Our model assumes Gaussian observations. The change of parameters
$\eta=8/(8+n_i\varepsilon_i^2)$ equates our threshold equation with
Huber's and gives an associated optimal-value identity. The Fisher
information in that identity belongs to Huber's least-favorable
comparison density; the information in our privatized center statistic
is computed separately.

The optimization over bounded contributions is also related to bounded-transmission detection. \citet[Section~III-D]{dasarathan2014bounded} formulate and optimize a deflection criterion under a Gaussian multiple-access channel model. Their observation transformations are constrained by transmission requirements, whereas our Laplace noise scale is determined by the range of the function applied to each observation. In both settings, a mean--variance criterion must be distinguished from a rejection probability; \citet{picinbono1995deflection} studies the limitations of deflection as a detection criterion. %We establish the power interpretation in the repeated-center asymptotic experiment described below.
Theorem~\ref{tr:thm:power} shows why maximizing linear local efficacy maximizes the limiting power of the weighted-sum test in the following experiment.

%To compare the ability to detect small effects, our asymptotic experiment repeats a prescribed collection of center configurations using new independent observations. Each configuration fixes the sample size $n_i$, budget $\varepsilon_i$, and normalized observation transformation. Repeating all $m$ configurations $r$ times gives $rm$ centers and $rN$ observations, with $q_i=n_i\varepsilon_i^2$ unchanged. 
We consider $r$ independent groups of $m$ centers each. The $i$th center in each group has sample size $n_i$, privacy budget $\varepsilon_i$, and observation clipping threshold $k_i$. Each center contributes new independent observations and draws independent Laplace noise. As $r$ increases, the $rm$ centers contribute $rN$ observations in total, while the proportion of centers with each combination $(n_i,\varepsilon_i,k_i)$ stays fixed. For fixed $h>0$, the hypotheses are
\[
H_{0,r}:\theta=-\frac{h}{2\sqrt r},
\qquad H_{1,r}:\theta=\frac{h}{2\sqrt r}.
\]
Their mean difference is $h/\sqrt r$. We choose this shrinking difference to compare detection of smaller effects as more centers contribute data. %; it is not an assumption that an effect changes during a clinical study. 
For consistent tests, keeping the effect fixed would instead give limiting power one, concealing differences in the number of centers needed to detect it.

For one group, fix the mechanisms that produce the
rescaled statistics $\widetilde T_i$. In~\eqref{tr:eq:Jlin},
$J$ is the maximum linear local efficacy over the weights, and $I$ is the Fisher information in the full vector of rescaled statistics at $\theta=0$. The derivative $d_i$ measures how the expectation of $\widetilde T_i$ changes with the population mean at $\theta=0$. Replacement sensitivity measures the largest change in a statistic when one observation is replaced. It equals $2k_i$ for $\sum_j\psi_{k_i}(X_{ij})$ and $2c_i$ for $S_i$ in~\eqref{tr:eq:mechanism}. %Lowering $k_i$ reduces both the scale of the Laplace noise and the derivative $d_i$, making the expected privatized statistic less responsive to changes in the population mean. The optimal clipping threshold balances these effects to maximize linear local efficacy.
Center $i$ contributes $J_i(k_i)=d_i^2/s_i^2$ to $J$, where $s_i^2=\trVar_0(\widetilde T_i)$ accounts for both sampling variation and privacy noise. At a fixed privacy budget, lowering $k_i$ reduces the scale of the Laplace noise but also reduces $d_i$. The threshold $k^\star(q_i)$ maximizes this ratio.

The proof of Theorem~\ref{tr:thm:power} uses a standard likelihood expansion \citep{vandervaart1998asymptotic}. By~\eqref{tr:eq:power-limits}, the optimally weighted-sum test has Pitman asymptotic relative efficiency $J/I$ with respect to the full-vector likelihood-ratio test. Fix the significance level and use the same mean difference $h/\sqrt r$ for both tests. The weighted-sum test with $s$ groups matches the limiting power of the likelihood-ratio test with $r$ groups when $sJ/(rI)\to 1$. Since each group has the same design, the weighted-sum test requires asymptotically $I/J$ times as many centers and observations.

%The central, Gaussian-private procedures of \citet{chen2026nearoptimal} use data-driven clipping. Their Proposition~12 addresses a different comparison: the two hypotheses and a nontrivial interval for clipping each observation's log-likelihood ratio remain fixed as the sample size grows, and the additive-noise law is independent of sample size. Under their nonconstancy assumptions on the clipped tails, they obtain strictly smaller Bahadur efficiency than the nonprivate likelihood-ratio test. In their Definition~1 and Proposition~2, this efficiency measures asymptotic sample requirements as the type-II error tends to zero under a fixed alternative. %It is not a comparison of limiting powers under shrinking mean differences.

The fixed-alternative criterion in \citet{chen2026nearoptimal} asks how many observations are needed to make the probability of missing the alternative tend to zero (Bahadur efficiency; their Definition~1 and Proposition~2). Their procedures pool observations before privatization and use data-driven clipping under Gaussian differential privacy. Their Proposition~12 considers a fixed pair of hypotheses, a fixed nontrivial interval for clipping each observation's log-likelihood ratio, and additive noise whose law is independent of sample size. Under their nonconstancy assumptions on the clipped tails, tests based on these clipped observations have strictly smaller efficiency than the nonprivate likelihood-ratio test. %The two results concern different asymptotic experiments and comparison classes.

In our Gaussian model, the clipping interval that \citet{chen2026nearoptimal} hold fixed in Proposition~12 corresponds to $[-\Delta k_i,\Delta k_i]$. Its width depends on both the observation clipping threshold $k_i$ and the mean difference $\Delta$. For fixed $\Delta>0$ and $\varepsilon_i>0$, increasing $n_i$ widens this interval because the threshold $k^\star(n_i\varepsilon_i^2)$ that maximizes linear local efficacy grows without bound. The probability of clipping an observation at center $i$ therefore tends to zero.

In Theorem~\ref{tr:thm:power}, the sample grows by
adding independent centers while keeping center sizes
and privacy budgets fixed. The interval shrinks as
$\Delta_r=h/\sqrt r$ tends to zero, but $\Delta_r X_{ij}$
is clipped exactly when $|X_{ij}|>k_i$. Under either
hypothesis, the probability of clipping therefore
approaches $2\Phi(-k_i)>0$. %Thus, even at the threshold that maximizes local asymptotic power among private weighted-sum tests, a positive fraction of observations continues to be clipped. 
Thus, even at the thresholds $k_i=k^\star(q_i)$ that maximize local asymptotic power in Theorem~\ref{tr:thm:power}, a positive fraction of observations continues to be clipped.

%\subsection{The local endpoint and loss from linear combination}

\subsection{Relative efficiency of weighted-sum tests as privacy budgets shrink}\label{rw:local-endpoint} 
%\citet{steinberger2023efficiency} characterizes efficiency in locally private experiments. 
%For a Gaussian mean with a known reference location, \citet{kalinin2025efficient} show that randomized response applied to the centered sign maximizes Fisher information for $\varepsilon\leq1.04$; their estimation procedure also addresses the unknown location. This optimizes the privatization mechanism, whereas our likelihood-ratio comparison conditions on the specified mechanisms that clip each observation's log-likelihood-ratio contribution, sum within each center, and add Laplace noise. %With one observation per center, the mechanism clips that observation's contribution and adds Laplace noise; the resulting statistic is continuous and locally private.
For Gaussian observations with unit variance, \citet{kalinin2025efficient} characterize the maximum Fisher information about the mean under local differential privacy for $\varepsilon\leq1.04$. Fisher information measures how well the release distinguishes nearby values of the mean. At $\theta=0$, the midpoint between our two hypothesized means, a mechanism attaining this maximum reports whether the observation is positive and reverses the answer with probability $1/(1+e^\varepsilon)$. %When $m=N$, each center holds one observation, clips its log-likelihood contribution, and adds Laplace noise. The resulting continuous release satisfies local differential privacy. We fix this mechanism and ask how much efficiency we lose by using only the sum of the releases to detect small differences in the Gaussian mean.

With one observation per center ($m=N$), their binary
releases provide a benchmark for the continuous releases in~\eqref{tr:eq:mechanism}. %For a common privacy budget $\varepsilon$ and observation clipping threshold $k_i=k^\star(\varepsilon^2)$, both mechanisms yield Fisher information asymptotic to $\varepsilon^2/(2\pi)$ per observation as $\varepsilon\to0$. 
For a common privacy budget $\varepsilon$, we set the observation clipping threshold in our mechanism to $k_i=k^\star(\varepsilon^2)$. As $\varepsilon\to0$, both mechanisms yield Fisher information asymptotic to $\varepsilon^2/(2\pi)$ per observation. 
The linear local efficacy of the raw-sum test based on our releases, however, is asymptotic to half that value, $\varepsilon^2/(4\pi)$ per observation (Lemma~\ref{tr:lem:FI}).

The same factor of two arises in the classical comparison of linear and locally optimal tests for small location shifts \citep{miller1972detectors}. %Consider i.i.d. observations from a regular location family with noise variance $\sigma^2$ and Fisher information for location $I_{\mathrm{loc}}$ per observation. The sample mean has linear local efficacy $1/\sigma^2$ per observation, so its Pitman efficiency relative to the likelihood-ratio test is $1/(\sigma^2 I_{\mathrm{loc}})$. 
Consider i.i.d. observations with variance $\sigma^2$ from a regular location family $f_\theta(x)=f(x-\theta)$. The location score $\partial_\theta\log f_\theta(x)$ measures how rapidly the log likelihood of an observation $x$ changes as the distribution shifts. Its expected square is the Fisher information $I_{\mathrm{loc}}$ about $\theta$ in one observation. The expected sample mean shifts by the same amount as $\theta$, so its linear local efficacy per observation is $1/\sigma^2$. The Pitman efficiency of the sample-mean test relative to the likelihood-ratio test is thus $1/(\sigma^2 I_{\mathrm{loc}})$.

%For Gaussian noise, the location score is proportional to the centered observation, and the efficiency is one. For Laplace noise, the score depends only on the sign of the centered observation. A large positive deviation therefore contributes more to the sample mean than a small positive deviation, although both contribute equally to the score. For Laplace noise of scale $b$, $\sigma^2=2b^2$ and $I_{\mathrm{loc}}=1/b^2$, giving a relative efficiency of $1/2$. Thus, under Laplace noise, the sample-mean test requires asymptotically twice as many observations as the likelihood-ratio test to achieve the same power at a given significance level.
For Gaussian noise, the location score $(x-\theta)/\sigma^2$ is proportional to the deviation from the mean, so the sample-mean test has relative efficiency one. For Laplace noise of scale $b$, the score is $1/b$ when $x>\theta$ and $-1/b$ when $x<\theta$. Doubling a positive deviation therefore doubles its contribution to the centered sum without changing its contribution to the score. Since $\sigma^2=2b^2$ and $I_{\mathrm{loc}}=1/b^2$, the relative efficiency is $1/2$. At the same significance level and for the same shrinking shift, the sample-mean test needs asymptotically twice as many observations to match the limiting power of the likelihood-ratio test.

%In our model, each center adds Laplace noise to a random sum of clipped contributions. For fixed $n_i$, the noise scale $2c_i/\varepsilon_i$ grows relative to the half-width $n_ic_i$ of the noiseless range as $\varepsilon_i\to0$. Most releases then fall outside their noiseless ranges. Moving a release farther into the same tail changes the sum but leaves the likelihood ratio unchanged (Theorem~\ref{tr:thm:strict}).
In our model, each center adds Laplace noise to a random sum of clipped contributions. For fixed $n_i$, the noise scale $2c_i/\varepsilon_i$ grows relative to the half-width $n_ic_i$ of the noiseless range as $\varepsilon_i\to0$. Most releases then fall outside their noiseless ranges. Moving a release farther into the same tail changes the raw sum but leaves the likelihood ratio unchanged (Theorem~\ref{tr:thm:strict}).

% % The same factor of two arises even when centers hold
% % multiple observations. Consider $r$ independent groups
% % of centers with fixed sample sizes $n_i$,
% % privacy budgets $\varepsilon_{i,r}=\tau_r e_i$ for fixed
% % $e_i>0$, and thresholds $k_{i,r}=k^\star(n_i\varepsilon_{i,r}^2)$.
% % Let $J_r$ and $I_r$ denote the linear local efficacy
% % and Fisher information per group. As $\tau_r\to0$
% % and $r\tau_r^2\to\infty$, Proposition~\ref{tr:prop:shrinking}
% % shows that the Pitman efficiency $J_r/I_r$ of the
% % optimally weighted-sum test relative to the full-vector
% % likelihood-ratio test tends to $1/2$.
% Proposition~\ref{tr:prop:shrinking} extends the comparison to centers with multiple observations. %It considers $r$ independent groups of centers with fixed sample sizes $n_i$, privacy budgets $\varepsilon_{i,r}=\tau_r e_i$ for fixed $e_i>0$, and observation clipping thresholds $k_{i,r}=k^\star(n_i\varepsilon_{i,r}^2)$. 
% It considers $r$ independent groups of centers with fixed sample sizes $n_i$. As $r$ increases, the privacy budgets $\varepsilon_{i,r}=\tau_r e_i$ shrink at a common rate $\tau_r\to0$, while the fixed constants $e_i>0$ preserve the relative differences in privacy budgets across centers. The observation clipping thresholds adjust accordingly, $k_{i,r}=k^\star(n_i\varepsilon_{i,r}^2)$. 
% Let  $J_r$ and $I_r$ denote the linear local efficacy and Fisher
% information per group. As $\tau_r\to0$ and $r\tau_r^2\to\infty$, the Pitman efficiency $J_r/I_r$ of the optimally weighted-sum test relative to the full-vector likelihood-ratio test tends to $1/2$.
Proposition~\ref{tr:prop:shrinking} extends the comparison to $r$ independent groups of centers with fixed sample sizes $n_i$. The privacy budgets $\varepsilon_{i,r}=\tau_r e_i$ shrink as $\tau_r\to0$, while the fixed constants $e_i>0$ preserve the ratios of privacy budgets across centers. Each center uses the observation clipping threshold $k_{i,r}=k^\star(n_i\varepsilon_{i,r}^2)$.

The Fisher information $I_r$ per group is asymptotically proportional to $\tau_r^2$. Thus, $r\tau_r^2\to\infty$ ensures that the total information $rI_r$ grows without bound even as each group becomes less informative. This allows the tests to detect progressively smaller mean differences at a fixed significance level and limiting power. Writing $J_r$ for the linear local efficacy per group, the proposition shows that the Pitman efficiency $J_r/I_r$ of the optimally weighted-sum test relative to the full-vector likelihood-ratio test tends to $1/2$.

%Our stronger-privacy calculation further separates linear combination from the information in the privatized statistics. In the one-observation case, the statistic obtained by clipping that observation's contribution at the selected threshold and adding Laplace noise has linear efficacy asymptotic to $\varepsilon^2/(4\pi)$, while its Fisher information is asymptotic to $\varepsilon^2/(2\pi)$. The latter agrees to leading order with the centered-sign benchmark. More generally, our simultaneous limit fixes the per-center sample sizes, takes $\varepsilon_{i,r}=\tau_r e_i$ with $\tau_r\to0$ and $r\tau_r^2\to\infty$, and repeats each center configuration $r$ times using new independent observations. Proposition~\ref{tr:prop:shrinking} gives $J_r/I_r\to1/2$, the local asymptotic relative efficiency of the linear test against the likelihood-ratio test in this simultaneous limit. %It is not a ratio of finite-sample powers or a claim about splitting a fixed total sample.

\subsection{Combining study summaries, decisions, and privatized statistics}\label{rw:combination}
Summary-based inference need not lose precision even without access to individual observations. \citet{lin2010relativeefficiency} identify conditions under which likelihood-based study summaries retain the asymptotic efficiency of individual-data analysis. For hypothesis testing in a many-normal-means model, \citet{vuursteen2023combined} quantify the cost of combining independent real-valued study summaries instead of pooling observations. Their analysis considers a restricted class of combination rules without imposing differential privacy.  %study independent real-valued summaries of separate studies, under restrictions on the combination function.
Their framework includes sums of test statistics and combinations of $p$-values and other evidence measures, not only counts of binary decisions. For example, if $P_i$ denotes the $p$-value from study $i$, Fisher's method uses
\[
-2\sum_{i=1}^{m}\log P_i,
\] %For example, their discussion of Fisher's method uses
% \[
% -2\sum_{i=1}^{m}\log p_i,
% \]
which is compared with a $\chi^2_{2m}$ critical value when the null $p$-values are independent and uniform. Smaller $p$-values contribute more to the sum, so several studies can jointly provide statistically significant evidence against the null hypothesis even when none does so individually.
In the Test of Tests, \citet[Algorithm~1]{kazan2023test} partition the data into $m$ disjoint subsets and count how many nonprivate tests reject at level $\alpha_{\mathrm{sub}}$. If $P_i^{\mathrm{sub}}$ is the $p$-value from subset $i$, the rejection count is
\[
A=\sum_{i=1}^{m}\mathbf{1}\{P_i^{\mathrm{sub}}<\alpha_{\mathrm{sub}}\}.
\]
They use the private binomial test of \citet{awan2018ump,awan2020binomial} to release a noisy count and its associated $p$-value for the overall test at level $\alpha$. Their privacy guarantee does not cover disclosing the individual subset decisions. 
%The distinction between privatizing a combined count and combining separately privatized statistics matters when the analyst can observe each center's message.
In our model, the analyst observes each center's message, so each message must, itself, satisfy record-level differential privacy. 
%The privacy guarantee of the Test of Tests would not cover sending the individual unprivatized subset decisions to the analyst. 
%The privacy guarantee of the Test of Tests would not cover disclosing to the analyst which subsets rejected the null hypothesis. In our Gaussian testing model, each center's message must, itself, satisfy record-level differential privacy. From the same releases $T_i$, the analyst computes the raw sum $\sum_i T_i$, the clipped sum $\sum_i\psi_{n_ic_i}(T_i)$, or the joint log-likelihood ratio $\sum_i\ell_i(T_i)$ (Section~\ref{tr:sec:model}).

Even when centers report only privatized testing decisions, counting rejections can discard information. In Figure~\ref{fig:binary-sufficiency}, each center tests a Gaussian mean and privatizes its binary decision using randomized response \citep{warner1965randomized}. Differences in sample sizes and privacy budgets can make a reported rejection more informative at one center than at
another. The likelihood-ratio rule of \citet{chair1986optimal} accounts for these differences. %Corollary~\ref{tr:cor:binary} characterizes exactly when the rejection count retains all the information in the privatized decisions.
For these independent privatized decisions, Corollary~\ref{tr:cor:binary} shows that the rejection count is sufficient exactly when a reported rejection contributes the same increment to the log-likelihood ratio at every center (e.g., if all centers have identical sample sizes and privacy budgets and conduct the same test). 

The distinction between privatizing a combined statistic and combining separately privatized statistics also arises in tests based on continuous measures of evidence. For our symmetric Gaussian hypotheses, the centrally private Laplace test of
\citet{canonne2019structure} clips each observation's log-likelihood contribution to $[-\varepsilon,\varepsilon]$ before adding noise to the pooled sum. In our main Gaussian testing problem, each center adds noise to its own sum of clipped contributions. From the same releases $T_i$, the analyst computes
the raw sum $\sum_i T_i$, the clipped sum
$\sum_i\psi_{n_ic_i}(T_i)$, or the joint
log-likelihood ratio $\sum_i\ell_i(T_i)$ and the analyst makes the testing decision accordingly 
(Section~\ref{tr:sec:model}). 
% Since each center must add noise separately, a clipping threshold designed for pooled observations may be less effective when observations are distributed across centers. To examine this effect, we compare 
To see how the choice of clipping threshold
affects power, we compare their threshold $c=\varepsilon$ with our threshold $c_i=\Delta k^\star(n_i\varepsilon^2)$ in Figure~\ref{fig:clipping-power}. For both choices, the centers add noise separately and we calibrate the full-vector likelihood-ratio test to size $0.05$. Our threshold yields higher power in all $15$ balanced designs, with gains ranging from $1.71$ to $40.46$ percentage points. For each number of centers shown, the gain increases with the privacy budget.

\noindent\textbf{Minimum detectable signal strength.}
%\citet{federatedtests} study an unknown function rather than our scalar Gaussian mean. Their null is $f=0$, and their alternatives belong to a specified smoothness class with $\|f\|_{L_2}\geq\rho$. The separation rate describes the scale of the smallest signal magnitude $\rho$ for which testing can control type-I error and worst-case type-II error over that class. They establish achievable and impossible regimes under the stated center-level privacy and protocol constraints, up to logarithmic factors. Their minimax comparison ranges over alternative signals and admissible procedures. Our main comparisons instead fix two Gaussian distributions and compute the powers of specified private tests at a common significance level. Our local-power theorem characterizes limiting power under shrinking scalar mean differences in the stated repeated-center experiment.
\citet{federatedtests} study the detection of an unknown function $f$. Their null hypothesis is $f=0$, and their alternatives belong to a specified smoothness class with $\|f\|_{L_2}\geq\rho$. The separation rate describes the scale of the smallest signal magnitude $\rho$ for which a test can control both the type-I error and the worst-case type-II error over that class. Each center's message must satisfy $(\varepsilon,\delta)$-differential privacy under the replacement of one observation for every fixed realization of any shared randomness. They characterize the minimax separation rate up to logarithmic factors for protocols with and without
shared randomness. In our Gaussian testing problem, the difference $\Delta_r$ between the two means plays the role of
signal strength. For $r$ independent groups of centers with the same fixed design, the optimally weighted-sum test and the full-vector likelihood-ratio test can both detect mean differences of order $r^{-1/2}$ (Theorem~\ref{tr:thm:power}). At the same significance level, however, the weighted-sum test requires a mean difference $\sqrt{I/J}$ times as large to attain the same limiting power as the likelihood-ratio test. This factor exceeds one because $J<I$ (Lemma~\ref{tr:lem:FI}).

% Two tests can detect mean differences of the same
% asymptotic order and yet have different limiting
% powers. In our Gaussian model, consider $r$ independent groups of centers with the same fixed design and a mean difference $\Delta_r=h/\sqrt r$ for fixed $h>0$. At the same significance level, the full-vector likelihood-ratio test has strictly greater limiting power than the optimally weighted-sum test, even though both use the same privatized center statistics (Theorem~\ref{tr:thm:power} and Lemma~\ref{tr:lem:FI}). 

% In our Gaussian model, we compare the powers of specified private tests for two given means at a common significance level. Theorem~\ref{tr:thm:power} gives the limiting powers of the optimally weighted-sum and full-vector likelihood-ratio tests as the number of independent centers grows and the difference between the means shrinks.
% A separation rate alone does not quantify how much power a test loses by reducing a vector of privatized statistics to a weighted sum. In our Gaussian model, let $r$ denote the number of independent groups of centers with the same fixed design. For mean differences $\Delta_r=h/\sqrt r$ with $h>0$, both the optimally weighted-sum test and the full-vector likelihood-ratio test have limiting power above their common significance level. The full-vector test has strictly greater limiting
% power even though both tests use the same privatized
% center statistics (Theorem~\ref{tr:thm:power} and
% Lemma~\ref{tr:lem:FI}).

\subsection{Existing estimation rates and the comparison of weights}\label{rw:weights}
%Individual-specific privacy requirements predate our center-specific budgets \citep{jorgensen2015personalized,alaggan2017heterogeneous}.
Individuals contributing to the same statistical analysis
may have different privacy requirements \citep{jorgensen2015personalized,alaggan2017heterogeneous}. %They appear in %both local and central estimation problems 
%estimation under both local and central differential privacy 
In mean estimation under both local and central differential privacy, these differences affect how much weight to assign to each individual's observation \citep{fallah2024optimal,aliakbarpour2026heterogeneous,chaudhuri2025heterogeneous}. %For multiple observations per center, \citet[Theorem~2 and Table~2]{li2024federated} provide unequal-size bounds and a balanced-center comparison across the three privacy settings. Their result bounds expected absolute error; our formula gives exact worst-case MSE for the specified Bernoulli--Laplace linear estimator. 
%For centers with potentially different means and sample sizes, \citet[Theorem~2]{li2024federated} give a minimax lower bound on the expected absolute error of estimating a target mean. Their Table~2 compares estimation rates under central, federated, and local differential privacy for equally sized centers with a common mean. 

When centers contribute multiple observations, their sample sizes also affect the precision of their privatized means. Under a common privacy budget, \citet[Theorem~2]{li2024federated} allow centers to differ in sample size and population mean and derive a minimax lower bound on the expected absolute error of estimating a target mean. Their Table~2 compares estimation rates under central, federated, and local
differential privacy for equally sized centers with a common mean. We also assume a common mean, the Bernoulli success probability $\theta$, but allow both the sample size $n_i$ and the record-level privacy budget $\varepsilon_i$ to vary across centers. Under inverse-variance weighting, a larger center can therefore receive less weight than a smaller one if its privacy budget is sufficiently small. 
%Likewise, the functional and nonparametric results of \citet{cai2024functional,cai2024hetero} allow heterogeneous sample sizes and privacy constraints, but involve different parameter classes and losses. %Our separate rate calculation for independent single-round Bernoulli mechanisms is supporting context for this established sampling-versus-privacy trade-off.
\citet{cai2024functional,cai2024hetero} also allow sample sizes and privacy budgets to vary across centers. They study how these differences affect the minimax rates for estimating a mean function from repeated measurements and a regression function from noisy responses, respectively. Under user-level differential privacy, \citet{cummings2022heterogeneous} estimate the population mean of user-specific Bernoulli success probabilities. For our common-mean model,  Proposition~\ref{tr:prop:minimax} gives the minimax MSE rate when centers independently privatize their observations under pure record-level differential privacy.

The averaging component in \citet[Equation~(8)]{li2024federated} uses weights proportional to $\min\{n_i,n_i^2\varepsilon^2\}$ on the selected centers. We use their averaging weights on the same privatized Bernoulli means as the other rules, restricting the comparison to the weighting step. We adapt the weights to heterogeneous budgets by replacing the common budget with each center's $\varepsilon_i$. 

For observations in $[0,1]$ with known population variance $\sigma^2$, \citet[Section~2]{ferrando2021combining} weight separately Laplace-privatized group means in proportion to $(\sigma^2/n_i+2/(n_i^2\varepsilon_i^2))^{-1}$. In our Bernoulli model, the unknown variance $\theta(1-\theta)$ attains its maximum $1/4$ at
$\theta=1/2$ for every center. Since the releases are independent, this same $\theta$ maximizes the MSE of every fixed linear unbiased combination. Substituting $\sigma^2=1/4$ therefore gives the optimal weights $w_i^\star$ in Theorem~\ref{tr:thm:mse}, proportional to
% The exact inverse-variance weights in our model are proportional to
\[
v_i^{-1} = \left(\frac{1}{4n_i}+\frac{2}{n_i^2\varepsilon_i^2}\right)^{-1}
=\frac{4n_i^2\varepsilon_i^2}{n_i\varepsilon_i^2+8}.
\]
%These weights have the same order as the minimum expression. Our additional variance-scaled comparison uses $\min\{n_i,n_i^2\varepsilon_i^2/8\}$ and is within a factor $9/8$ of the exact minimum MSE in this model (Proposition~\ref{tr:prop:minweights}). %This shows why a large improvement over equal or sample-size weighting is not evidence of the same improvement over a close privacy-adjusted procedure. It also distinguishes exact finite-constant comparisons from a new minimax rate.
%The comparison isolates the finite-constant gain from exact inverse-variance weighting within the specified model.
The unnormalized Li et al. weights have the same order as these inverse-variance weights. Our variance-scaled variant uses weights proportional to $\min\{n_i,n_i^2\varepsilon_i^2/8\}$ %and has worst-case MSE at most $(9/8)R_C$ before projection (Proposition~\ref{tr:prop:minweights}). 
and has worst-case MSE below $(9/8)R_C$ before projection. The factor $9/8$ is sharp (Proposition~\ref{tr:prop:minweights}). 
Comparing the three rules on the same privatized means isolates the effect of the weighting constants on MSE.

Our exact MSE comparisons fix the Laplace mechanism. For a real-valued query of given sensitivity, \citet{geng2016optimal} derive a staircase distribution that minimizes expected squared noise among additive mechanisms satisfying $\varepsilon$-differential privacy for all shifts up to that sensitivity.

\subsection{Changing center sizes, protecting whole datasets, and adding new centers}\label{rw:partitions}
The prior rate comparisons already establish a statistical cost of separate privatization \citep{li2024federated,cai2024hetero}; \citet{papachristou2025dpinference} also discuss organizational versus hospital-level aggregation in multicenter clinical studies. %We examine explicit changes to the design: splitting a fixed set of observations among more centers, changing the balance of center sizes, and reassigning a fixed set of privacy budgets. Our common-budget MSE comparison identifies the privacy-dominated multiplier $[\sum_i(n_i/N)^2]^{-1}$ for the specified linear estimators. The limit requires privacy noise to dominate even in the matched central comparator. The exact ordering results for center sizes and budget assignment concern optimized linear efficacy and linear MSE; the corresponding finite-sample likelihood-ratio-power comparisons remain numerical.
Under record-level adjacency and a common privacy budget $\varepsilon$, Theorem~\ref{tr:thm:mse} gives the exact MSE inflation factor $R_C/R_P$ relative to pooling. As $N\varepsilon^2\to0$ with sample shares fixed, privacy noise dominates sampling variation even in the pooled mean, and $R_C/R_P$ approaches $1/H$, where $H=\sum_i(n_i/N)^2$.

Splitting a center while retaining its privacy budget at both new centers strictly increases $R_C$ and decreases the maximum linear local efficacy $J^\star$. For given center sizes and privacy budgets, assigning larger budgets to larger centers minimizes
$R_C$ and maximizes $J^\star$ (Theorem~\ref{tr:thm:assignment}). We also provide numerical comparisons of finite-sample likelihood-ratio power.

Protecting the replacement of an entire center dataset is a different requirement. With centers viewed as the protected participants, the separately privatized setting is related to the user-level local-privacy problem of \citet{kent2026userlevel}, whereas a pooled mechanism protecting the same groups is instead related to central user-level privacy \citep{levy2021userlevel}. %Our extension compares specified fixed-range Laplace mechanisms with matched sensitivities, not unrestricted user-level minimax risks. 
%Our extension compares fixed linear unbiased estimators under specified fixed-range Laplace mechanisms with matched sensitivities. 
We compare fixed linear unbiased estimators under the same center-level privacy guarantee. For $m$ equally sized centers, we calibrate Laplace noise to sensitivity $1$ for each center mean and $1/m$ for the pooled mean. 
%At fixed $N$, $m$, and a common privacy budget, balanced center sizes minimize the minimum worst-case MSE over fixed linear unbiased combinations of these whole-center-protected means, whereas they maximize that optimized MSE under one-observation protection. The reversal follows from the concavity, rather than convexity, of each center's inverse-variance contribution as a function of its size; privatization occurs separately at centers in both comparisons. 
For fixed $N$, $m$, and a common privacy budget, balancing center sizes maximizes the minimum worst-case MSE under record-level adjacency and minimizes it under center-level adjacency (Theorem~\ref{tr:thm:assignment} and Proposition~\ref{tr:prop:whole}). Each center's contribution to estimation precision is convex in its sample size under record-level adjacency and concave under center-level adjacency. 
%Finally, adding a new independent center leaves the existing statistics available and lowers the optimized linear MSE. %A compulsory weighting rule can increase its own MSE, but this is not a strategic-participation result. The incentive and payment choices studied by \citet{fallah2024optimal} are outside that calculation.
%A compulsory weighting rule can increase its own MSE.
%Adding a center can increase the combined estimator's MSE when its statistic must receive a prescribed weight. If the weights can be chosen freely, assigning zero weight to the additional center preserves the original estimator's MSE. \citet{fallah2024optimal} study incentive and payment choices in a strategic-participation model.

Adding an independent center lets the analyst retain the original estimate by assigning the new center zero weight. Reoptimizing the weights strictly lowers the
worst-case MSE. If the data-sharing agreement among centers requires equal or sample-size weighting, adding a center can increase the worst-case MSE relative to using the same rule before it joined (Proposition~\ref{tr:prop:joining}).

\citet{fallah2024optimal} study how payments can induce users to report their privacy costs truthfully. \citet{liu2026cournot} study how privacy noise and a platform's own demand signal affect competing firms' incentives to share information. We take participation and the agreed privacy budgets as given when evaluating the effect of adding a center.

\clearpage
 \section{Clipping identities and sufficient statistics}
\label{tr:app:details}
The following identities and regularity statements are used in the main proofs. Throughout the appendices, we write $A(k)=\trP(|Z|\le k)=2\Phi(k)-1$ for the probability that a standard normal random variable $Z\sim N(0,1)$ belongs to $[-k,k]$ and $B(k)=\trVar(\psi_k(Z))=\trE[\psi_k(Z)^2]$ for the variance of a standard Gaussian observation clipped to $[-k,k]$.

\begin{trlemma}[Derivatives, bounds, and the sharp comparison constant]
\label{tr:lem:rho}
For the root $k=k^\star(q)$ in \eqref{tr:eq:root},
\begin{align}
 k'(q)&=\frac{4k^2}{q^2\phi(k)},&
 \rho'(q)&=\frac{8k^2}{q^2},&
 \left(\frac{\rho(q)}q\right)'&=-\frac{B(k)}{q^2}.\label{tr:eq:rho-derivatives}
\end{align}
In particular,
\begin{equation}
 \frac{q}{4\pi(1+q/8)}\le\rho(q)\le
 \min\{1,q/(4\pi)\}.\label{tr:eq:rho-bounds}
\end{equation}
The largest constant $c$ such that $\rho(q)\ge c\min\{1,q\}$ for all
$q>0$ is $c=\rho(1)\approx0.0709218724$, attained at exactly $q=1$.
As $q\downarrow0$,
\[
 k^\star(q)=q/(4\sqrt{2\pi})+O(q^2),\qquad
 \rho(q)=q/(4\pi)+O(q^2).
\]
As $q\to\infty$, $k^\star(q)\to\infty$ and $\rho(q)\to1$.
\end{trlemma}

\begin{proof}
For $k>0$, let $g(k)=2\phi(k)/k-2\Phi(-k)$. Implicit differentiation of $g(k)=8/q$, using
$g'(k)=-2\phi(k)/k^2$, gives the first derivative. Since
$\rho(q)=A(k)$ and $A'=2\phi$, it gives the second. At the root,
$\rho-B=8k^2/q=q\rho'$, proving the third identity. The limit
$k^\star(q)\to0$ and $g(k)=2\phi(0)/k-1+O(k)$ give the
small-$q$ expansions; monotonicity and the range of $g$ give the other limits.
For the lower bound in \eqref{tr:eq:rho-bounds}, take $u(z)=\trsgn(z)$ in Theorem~\ref{tr:thm:clipping}: its squared mean derivative is
$2/\pi$, its variance is one, and its half-range is one. For the upper
bound, $\rho\le1$ and the decrease of $\rho/q$ from $1/(4\pi)$ suffice.
On $q\le1$, $\rho(q)/\min(1,q)=\rho(q)/q$ strictly decreases;
on $q\ge1$ it equals $\rho(q)$ and strictly increases. This proves the
sharp-constant assertion without reliance on a numerical grid.
\end{proof}

\noindent\textbf{A sign test with a known null median.}
When the null median $\theta_0$ is known, we can calibrate a sign test without knowing the population variance. In Section~\ref{tr:sec:model}, $\theta_0=-\Delta/2$. Center $i$ sums $\trsgn(X_{ij}-\theta_0)$ over its observations, with $\trsgn(0)=0$. Replacing one observation changes this sum by at most $2$, so the center adds independent noise $\xi_i\sim\trLap(2/\varepsilon_i)$. Under the null, independent continuous observations with median $\theta_0$ are equally likely to fall on either side of it. The release therefore has the same distribution as
\[
 2K_i-n_i+\xi_i,\qquad K_i\sim\operatorname{Bin}(n_i,1/2).
\]
For fixed nonnegative weights, not all zero, we reject when the weighted sum of the releases exceeds its $(1-\alpha)$ quantile under these independent null distributions.

The sign rule approximates optimal clipping when $q=n_i\varepsilon_i^2$ is small, since $k^\star(q)\to0$
as $q\downarrow0$ and $\psi_k(x)/k\to\trsgn(x)$ as $k\downarrow0$. For local shifts from $\theta_0$ in the unit-variance Gaussian model, we apply~\eqref{tr:eq:linear-efficacy-bound} to $X_{ij}-\theta_0$ at mean zero. The privatized sum of signs has linear local efficacy $(2/\pi)/(1+8/q)$ per observation. Its ratio to the optimum $\rho(q)$ is
\[
 \frac{2/\pi}{(1+8/q)\rho(q)}.
\]
This ratio is nonincreasing in $q$. Indeed, for $k=k^\star(q)$, \eqref{tr:eq:rho-derivatives} gives
\[
 \frac{d}{dq}\left[(1+8/q)\rho(q)\right]
 =\frac{8}{q^2}\{k^2-B(k)\}\ge0,
\]
since $|\psi_k(Z)|\le k$. Evaluating the ratio at $q=1$ and $q=5$ using~\eqref{tr:eq:root} shows that the privatized sum of signs retains at least $99.7\%$ of the optimal linear local efficacy for $0<q\le1$ and at least $96.7\%$ for $0<q\le5$.

\begin{trlemma}[A symmetric score distribution]\label{tr:lem:general-score}
Let $P_\theta$ be a regular scalar model at $\theta_0$, differentiable in
quadratic mean, with score $V=\partial_\theta\log p_\theta(X)|_{\theta_0}$.
Assume $V$ has a symmetric, nondegenerate distribution and $\trE V^2<\infty$.
For a bounded measurable contribution $u(X)$, let
$a_u=(\sup u-\inf u)/2$ and assume $a_u>0$. With $q=n\varepsilon^2>0$, the maximum of
\[
 \frac{\{\trE[Vu(X)]\}^2}{\trVar(u(X))+8a_u^2/q}
\]
is attained by $u(X)=\psi_k(V)$, up to nonzero affine rescaling and null-set changes that do not enlarge the range. The unique $k>0$ solves
\begin{equation}
 \trE(|V|-k)_+=8k/q,\label{tr:eq:score-root}
\end{equation}
and the optimal value is $\trE[V\psi_k(V)]$.
The noise added after summation has scale $2a_u/\varepsilon$.
\end{trlemma}
\begin{proof}
%Conditional projection $\bar u(V)=\trE[u(X)\mid V]$ preserves the numerator, reduces variance, and does not enlarge the range. Taking its odd part under the symmetric law has the same properties. 
Let $\bar u(v)=\trE[u(X)\mid V=v]$ and $u_o(v)=[\bar u(v)-\bar u(-v)]/2$. Conditioning on $V$ and then taking the odd part preserve $\trE[Vu(X)]$ by iterated expectation and symmetry. Neither step increases the variance or the half-range. Let $B_V=\trE\psi_k(V)^2$.
The left side of \eqref{tr:eq:score-root} is continuous and nonincreasing
from $\trE|V|>0$, while its right side increases strictly from zero to
infinity. Its root is positive and below the essential upper bound of
$|V|$ (if finite). Thus $B_V>0$ and there is positive tail probability.
For the odd part $u_o$, $|u_o|\le a_u$ and
\[
 |\trE[Vu(X)]|
 \le\sqrt{B_V\trVar(u(X))}+a_u\trE(|V|-k)_+
 \le\sqrt{(B_V+8k^2/q)(\trVar(u(X))+8a_u^2/q)}.
\]
At the root, $B_V+8k^2/q=\trE[V\psi_k(V)]$, giving the bound and
attainment. Equality in conditional projection, removal of the centered
even part, and both Cauchy--Schwarz inequalities gives precisely the stated maximizing functions. %Differentiability in quadratic mean gives the mean derivative $\trE[Vu(X)]$ for every bounded $u$.
For fixed $u$, differentiability in quadratic mean gives
$\left.\partial_\theta\trE_\theta[u(X)]\right|_{\theta=\theta_0}
=\trE[Vu(X)]$.
\end{proof}
% The clipping rule therefore depends on the distribution of the derivative
% score at the reference parameter. Gaussian location yields the closed-form
% root and probability interpretation in Theorem~\ref{tr:thm:clipping}.
In the unit-variance Gaussian location model, $V=X-\theta_0\sim N(0,1)$ under $P_{\theta_0}$. Thus~\eqref{tr:eq:score-root} reduces to $g(k)=8/q$, where $g(k)=2\phi(k)/k-2\Phi(-k)$. Its unique positive root $k^\star(q)$ gives the optimal value $\rho(q)=\trP(|Z|\le k^\star(q))$. 

\begin{trproposition}[Huber's threshold and optimal-value correspondence]
\label{tr:prop:huber}
Put $\eta=8/(8+q)$ and $k=k^\star(q)$. The density
\begin{equation}
 f_\eta(z)=(1-\eta)\begin{cases}
 \phi(z),&|z|\le k,\\
 \phi(k)e^{-k(|z|-k)},&|z|>k
 \end{cases}\label{tr:eq:huber-density}
\end{equation}
is Huber's normal-core, exponential-tail comparison density
\citep{huber1964robust}. Its location Fisher information satisfies
\begin{equation}
 \mathcal I(f_\eta)=(1-\eta)\rho(q).\label{tr:eq:huber-value}
\end{equation}
%This information concerns the location family generated by $f_\eta$, not that of a privatized center statistic. Neither the equation nor the value identity supplies a contamination-robustness guarantee for the private test.
This identity relates the location Fisher information of $f_\eta$ to the optimal linear criterion in the Gaussian model.
\end{trproposition}

\begin{proof}
The integral of \eqref{tr:eq:huber-density} is
$(1-\eta)[A(k)+2\phi(k)/k]$. It equals one exactly when
$g(k)=\eta/(1-\eta)=8/q$. The location score of this density is
$\psi_k(z)$. Consequently its Fisher information is
\[
 (1-\eta)\left\{\int_{-k}^k z^2\phi(z)\,dz+2k\phi(k)\right\}
 =(1-\eta)A(k).
\]
The substitution above relates Huber's classical threshold equation
to our privacy parameter and linear criterion.
\end{proof}

\noindent\textbf{Gaussian populations with different means and variances.} Suppose $X_{ij}\sim N(\mu_i+\beta_i\theta,\sigma_i^2)$, where $\mu_i,\beta_i,\sigma_i$ are public, $\sigma_i>0$ and at least one $\beta_i\ne0$. Center $i$ computes $Y_{ij}=(X_{ij}-\mu_i)/\sigma_i\sim N((\beta_i/\sigma_i)\theta,1)$ and releases $\widetilde T_i=\sum_j\psi_{k_i}(Y_{ij})+\trLap(2k_i/\varepsilon_i)$. At $\theta=0$, the chain rule gives $d_i=(\beta_i/\sigma_i)n_i A(k_i)$, while $s_i^2$ is unchanged from Section~\ref{tr:sec:model}. Since $J_i(k_i)=(\beta_i/\sigma_i)^2 n_i E(k_i;q_i)$, Theorem~\ref{tr:thm:clipping} gives the same optimal thresholds $k_i=k^\star(q_i)$ in standardized units. The optimal weights and
maximum linear local efficacy are then
\[
 w_i=\frac{d_i}{s_i^2}=\frac{\beta_i}{\sigma_i},
 \qquad J^\star=\sum_i\left(\frac{\beta_i}{\sigma_i}\right)^2 n_i\rho(q_i).
\]

Omit centers with $\beta_i=0$. For $\beta_i<0$, reversing the sign of
$\widetilde T_i$ is equivalent in distribution to using $-Y_{ij}$. The weights $|\beta_i|/\sigma_i$ and Gaussian mean shifts $\Delta|\beta_i|/\sigma_i$ are then positive, so the strict power loss
in Theorem~\ref{tr:thm:strict} applies if at least three centers remain. Unknown baselines or variances require external information or
additional private estimation.

\begin{trlemma}[Neyman--Pearson comparison and compression]
\label{tr:lem:NP}
Let $P_0,P_1$ have a strictly positive likelihood ratio
$L=dP_1/dP_0$, and let $V$ be any statistic. Then
\[
 \frac{dP_1^V}{dP_0^V}(V)=\trE_0[L\mid V].
\]
In this lemma and the next two results, subscripts $0$ and $1$ on probabilities and expectations refer to the null and alternative
hypotheses, respectively. In the Gaussian test of Section~\ref{tr:sec:model}, the null is $\theta=-\Delta/2$, while linear local efficacy is evaluated at the midpoint $\theta=0$. At a fixed size the likelihood-ratio test of the original observation has
at least the power of every test based on $V$. Equality of the optimal
power functions at every size is equivalent to $L$ being $V$-measurable,
i.e. to sufficiency for this binary experiment. These are standard
Neyman--Pearson and experiment-comparison facts
\citep{neyman1933efficient,blackwell1953equivalent}.
\end{trlemma}

\begin{proof}
For every bounded measurable $u$,
$\trE_1u(V)=\trE_0[Lu(V)]=\trE_0[\trE_0(L\mid V)u(V)]$,
which proves the density-ratio formula. The usual threshold test
$\varphi^*=\trone\{L>t\}+\gamma\trone\{L=t\}$ has
\[
 \trE_1(\varphi^*-\varphi)
 =\trE_0[(L-t)(\varphi^*-\varphi)]
   +t\trE_0(\varphi^*-\varphi)\ge0
\]
for every test of no greater size. Sufficiency gives equality of the
optimal power functions by using the same threshold rule based on $V$.
Conversely, the upper power function determines, by its supporting lines,
$\trE_0(L-t)_+$ for every $t\ge0$. Equality after compression therefore
gives equality in conditional Jensen for $(x-t)_+$ at every rational
$t$. A nondegenerate conditional distribution of $L$ crosses some rational
threshold and makes one of these inequalities strict. Thus equality for
all $t$ forces $L=\trE_0(L\mid V)$ almost surely.
\end{proof}

\begin{trlemma}[When a linear sum is sufficient]
\label{tr:lem:affine}
Suppose $m\ge2$, the $T_i$ are independent, their densities under each
hypothesis are strictly positive on intervals $\mathcal T_i$ with nonempty interior
and zero off their closures, and $\ell_i$ is continuous on $\mathcal T_i$.
For nonzero fixed $w_i$, $\sum_iw_iT_i$ is sufficient for the binary
experiment if and only if
\[
 \ell_i(t)=\gamma w_i t+\delta_i\quad (t\in \mathcal T_i)
\]
for a common $\gamma$ and constants $\delta_i$. Endpoints carrying no probability
need not be included. This is the continuous Pexider functional-equation
criterion \citep{aczel1989functional}.

% For $C_i=\trclip(T_i,-a_i,a_i)$ in
% Theorem~\ref{tr:thm:strict}, the analogous criterion holds on the closed
% intervals: the continuous interior likelihood ratios must be affine with
% the same coefficients, and their endpoint values must agree. The endpoint
% atoms are included in this assertion. At $m=1$, a nonzero linear sum is
% always sufficient and no affine condition is necessary.
For $C_i=\psi_{a_i}(T_i)$ in Theorem~\ref{tr:thm:strict}, $\sum_i w_i C_i$ is sufficient if and only if $\ell_i(t)=\gamma w_i t+\delta_i$ for $-a_i<t<a_i$ at every center and the log-likelihood ratio at each endpoint equals the corresponding interior limit
\[
 \log\frac{\trP_1(C_i=e)}{\trP_0(C_i=e)}
 =\gamma w_i e+\delta_i,\qquad e\in\{-a_i,a_i\}.
\]
For $m=1$, any nonzero multiple of $T_1$ or $C_1$ is sufficient
without an affine condition.
\end{trlemma}

\begin{proof}
Sufficiency is equivalent to
$\sum_i\ell_i(t_i)=h(\sum_iw_it_i)$ almost everywhere on the product
of the intervals. Change variables $x_i=w_it_i$ and write
$u_i(x_i)=\ell_i(x_i/w_i)$. Here is a distributional proof of the
functional-equation step in the continuous setting used in this paper.
On every relatively compact open rectangle the sum of the $u_i$ is bounded.
The density of its sum coordinate, under uniform measure on a smaller
rectangle, is positive on the interior of the corresponding sum interval.
It follows that $h$ is locally integrable there. Differentiating the
identity in two distinct coordinates, in the sense of distributions,
gives $h''(\sum x_i)=0$, because a sum of one-coordinate functions has
zero mixed derivative. Thus $h''=0$ on that sum interval. 
%Every interior point of the full sum interval belongs to such a rectangle. 
These sum intervals cover the interior of the full sum interval. 
Overlaps and connectedness give one affine function $h(s)=\gamma s+\delta$. Fixing all but one
coordinate almost everywhere gives $u_i(x)=\gamma x+\delta_i$ almost everywhere;
continuity extends the equality throughout the interval. The reverse
implication follows by summation. This proof requires $m\ge2$.

For the clipped variables the event that all coordinates lie in their
interiors has a positive product density. Necessity of the interior
affine condition follows from the same argument. The Laplace convolution
makes each original likelihood ratio continuous. Furthermore,
\[
 \trP_h(T_i\ge a_i)=b_i f_{hi}^T(a_i),\qquad
 \trP_h(T_i\le-a_i)=b_i f_{hi}^T(-a_i).
\]
The likelihood ratios of the two atoms therefore equal the limiting
interior likelihood ratios. Continuity extends the affine condition to
those atoms. Conversely, an affine condition valid for both the interior
and the atoms makes the full mixed-distribution likelihood ratio a
function of the sum. The argument thus includes both the continuous component and the endpoint atoms.
\end{proof}

\begin{trcorollary}[Privatized binary decisions]
\label{tr:cor:binary}
% If independent decisions $B_i$ have probabilities $p_{hi}\in(0,1)$
% under hypothesis $h$, their log-likelihood ratio is
% \[
%  \sum_i\log\frac{1-p_{1i}}{1-p_{0i}}+
%  \sum_i\beta_iB_i,
%  \quad
%  \beta_i=\log\frac{p_{1i}(1-p_{0i})}{p_{0i}(1-p_{1i})}.
% \]
% Their count is sufficient exactly when all $\beta_i$ are equal (the
% condition is vacuous for one coordinate). This is the usual independent
% binary-decision combination \citep{chair1986optimal}. 
Let $B_i$ be independent binary decisions with $p_{hi}=\trP_h(B_i=1)\in(0,1)$ for $h\in\{0,1\}$. Their joint log-likelihood ratio is
\[
 \sum_i\log\frac{1-p_{1i}}{1-p_{0i}}+
 \sum_i\lambda_iB_i,
 \quad
 \lambda_i=\log\frac{p_{1i}(1-p_{0i})}{p_{0i}(1-p_{1i})}.
\]
The likelihood-ratio test weights each decision by its log-odds increment $\lambda_i$ \citep{chair1986optimal}. The count $\sum_i B_i$ is sufficient if and only if these increments are equal across centers. This condition is vacuous for $m=1$. Randomized response \citep{warner1965randomized} provides a binary-output mechanism for privatizing these decisions.
\end{trcorollary}

\begin{proof}
Factor the product Bernoulli likelihoods. Sufficiency of a count is
immediate for common $\lambda_i$. Necessity follows by comparing two
positive-probability vectors with exactly one positive decision, in
coordinates $i$ and $j$. The common-coefficient condition includes uninformative coordinates,
for which $\lambda_i=0$. The strict probability
assumption avoids deterministic-coordinate qualifications.
\end{proof}

\begin{trlemma}[Linear efficacy versus Fisher information]
\label{tr:lem:FI}
In the Gaussian model of Section~\ref{tr:sec:model}, for fixed $n_i\ge1$, $k_i>0$ and $\varepsilon_i>0$, the quantities in~\eqref{tr:eq:Jlin} satisfy $0<J_i(k_i)<I_i(k_i)\le n_i$ at $\theta=0$. Consequently, $J(\mathbf k)<I(\mathbf k)\le N$. For a single center, write $n=n_i$, $\varepsilon=\varepsilon_i$ and $k=k_i$. As $\varepsilon\downarrow0$ with $n$ fixed and $k=k^\star(n\varepsilon^2)$,
\begin{equation}
 J_i(k)\sim\frac{n^2\varepsilon^2}{4\pi},
 \qquad
 I_i(k)\sim\frac{n^2\varepsilon^2}{2\pi}.
 \label{tr:eq:FI-small-eps}
\end{equation}
Both quantities tend to zero.
\end{trlemma}

\begin{proof}
With the mechanism fixed, differentiating the release density at $\theta=0$ and dividing by that density gives the conditional expectation of the Gaussian sample score,
\[
 \dot\ell_{0i}(\widetilde T_i)
 =\trE_0\!\left[\sum_j X_{ij}\,\middle|\,\widetilde T_i\right].
\]
By conditional Jensen's inequality, the release score's second moment
$I_i(k_i)$ is at most $\trE_0[(\sum_j X_{ij})^2]=n_i$.
Differentiating the mean gives $d_i=\trCov_0(\widetilde T_i,\dot\ell_{0i}(\widetilde T_i))$. Cauchy--Schwarz yields $J_i(k_i)=d_i^2/s_i^2\le I_i(k_i)$. Since $d_i>0$, equality would require the score to be a nonzero
multiple of the centered release. This is impossible because the score
is constant on each Laplace tail beyond $[-n_i k_i,n_i k_i]$, while
the release has positive density on all of $\trR$. Summing over centers proves the first claim.

For the limit, suppress the center index and write
$V=\varepsilon\widetilde T/(2k)=D+W$, where $D=(\varepsilon/(2k))\sum_j\psi_k(X_j)$ and $W\sim\trLap(1)$ is independent of the observations. Then $|D|\le a=n\varepsilon/2$. With $Q=\sum_j X_j$, the mean derivative of $V$ at zero is
\[
 d_V=\trE_0[QD]=\frac{n\varepsilon A(k)}{2k}
 \sim\frac{n\varepsilon}{\sqrt{2\pi}},
\]
since $k\to0$ and $A(k)/k\to2\phi(0)$.

Let $p(v)=e^{-|v|}/2$, $f_\theta(v)=\trE_\theta[p(v-D)]$ and
$\dot f_0(v)=\left.\partial_\theta f_\theta(v)\right|_{\theta=0}$.
For $|v|>a$, put $s=\trsgn(v)$. Then $p(v-D)=p(v)e^{sD}$, so
\[
 f_0(v)=p(v)\trE_0[e^{sD}]=p(v)\{1+O(\varepsilon^2)\},
 \qquad
 \dot f_0(v)=p(v)\trE_0[Qe^{sD}]=p(v)\{s d_V+O(\varepsilon^2)\}.
\]
The expansions are uniform since $|D|\le a$ and $\trE_0D=\trE_0Q=0$.
Thus the score $\dot f_0(v)/f_0(v)$ is $s d_V+O(\varepsilon^2)$ on the tails.

For $|v|\le a$, the bound $e^{-a}\le p(v-D)/p(v)\le e^a$ gives
$f_0(v)\ge e^{-a}p(v)$ and
\[
 |\dot f_0(v)|=|\trE_0[Q\{p(v-D)-p(v)\}]|
 \le p(v)(e^a-1)\trE_0|Q|.
\]
Hence the score is $O(\varepsilon)$ on this interval.
Its probability is $O(\varepsilon)$ since $f_0\le1/2$, so it contributes
$O(\varepsilon^3)$ to Fisher information.
The tails have total probability $1-O(\varepsilon)$ and contribute
$d_V^2(1+o(1))$. Since the rescaling is independent of $\theta$,
$V$ and $\widetilde T$ have the same Fisher information, so $I_i(k)\sim d_V^2$. Finally, $\trVar_0(V)=2+O(\varepsilon^2)$, so
$J_i(k)=d_V^2/\trVar_0(V)\sim d_V^2/2$.
\end{proof}

\IfPackageLoadedWithOptionsTF{aistats2027}{preprint}{%
\begin{trproposition}[Replacing tail values by conditional means]
\label{tr:prop:tail-means}
Under the assumptions of Theorem~\ref{tr:thm:strict}, define
\[
g_i(t)=
\begin{cases}
t, & |t|<a_i,\\
\trsgn(t)(a_i+b_i), & |t|\ge a_i.
\end{cases}
\]
For every $\theta$, $g_i(T_i)=\trE_\theta[T_i\mid C_i]$
almost surely and
\[
\trVar_\theta(g_i(T_i))
=\trVar_\theta(T_i)-b_i^2\trP_\theta(|T_i|\ge a_i).
\]
In the Gaussian setting of Theorem~\ref{tr:thm:power},
the upper-tail test based on
$\sum_{a=1}^r\sum_{i=1}^m g_i(T_{ai})$
has strictly greater local asymptotic power than
the raw-sum test at the same size $\alpha$ and
observation clipping thresholds.
\end{trproposition}

\begin{proof}
On $\{|C_i|<a_i\}$, we have $T_i=C_i$.
Given $S_i$, the memoryless property of each Laplace
tail implies that, conditional on $C_i=a_i$ or on
$C_i=-a_i$, the excess $|T_i|-a_i$ is exponential
with mean $b_i$. This law is independent of $S_i$.
Thus the conditional variance is $b_i^2$ on either
tail and zero in the interior. The two identities
follow by conditioning on $C_i$.

For one group, put $G=\sum_i g_i(T_i)/\Delta_r$.
Since $a_i/\Delta_r=n_i k_i$ and
$b_i/\Delta_r=2k_i/\varepsilon_i$, $G$ is a fixed
bounded function of the rescaled releases.
Its mean equals that of $\sum_i\widetilde T_i$ for
every $\theta$, so its mean derivative at zero is
$\sum_i d_i>0$. By independence and the variance
identity, $0<\trVar_0(G)<\sum_i s_i^2$.

For both group statistics, the difference in means
between the alternative and the null is
$\Delta_r\sum_i d_i+o(\Delta_r)$, and the variances
converge to their values at zero by continuity.
Applying the central limit argument in the proof of
Theorem~\ref{tr:thm:power} to each test at size $\alpha$
gives the following comparison of limiting powers
\[
\Phi\left(\frac{h\sum_i d_i}{\sqrt{\trVar_0(G)}}-z_{1-\alpha}\right)
>
\Phi\left(\frac{h\sum_i d_i}{\sqrt{\sum_i s_i^2}}-z_{1-\alpha}\right).\qedhere
\]
\end{proof}
}{}%
 \section{Proofs of the main results}\label{tr:app:mainproofs}
\subsection{Proof of Theorem~\ref{tr:thm:clipping}}
\begin{proof}
% Write $\psi_k(z)=\trclip(z,-k,k)$. Symmetry gives
% $\trE\psi_k(Z)=0$, Gaussian differentiation gives
% $\partial_\theta\trE_\theta\psi_k(X)|_0
% =\trE[Z\psi_k(Z)]=A(k)$, and integration by parts gives
Under record-level adjacency, the sensitivity of $\sum_j u(X_j)$ is
$2a_u$, so the Laplace noise has scale $2a_u/\varepsilon$. For $X_j\sim N(\theta,1)$ and fixed $u$, Gaussian differentiation
and independence give
\[
 \left.\partial_\theta\trE_\theta[\widetilde T_u]\right|_{\theta=0}
 =n\trE[Zu(Z)],\qquad
 \trVar_0(\widetilde T_u)=n\trVar(u(Z))+\frac{8a_u^2}{\varepsilon^2}.
\]
These identities give the equality in~\eqref{tr:eq:linear-efficacy-bound}. For $u=\psi_k$, symmetry gives $\trE\psi_k(Z)=0$ and integration by parts gives $\trE[Z\psi_k(Z)]=A(k)$. Splitting the second moment according to whether $|Z|\le k$ gives
\[
 \trE\psi_k(Z)^2=2\int_0^kz^2\phi(z)\,dz+2k^2\Phi(-k)=B(k).
\]
These facts and the Laplace variance $8k_i^2/\varepsilon_i^2$ prove
the displayed expressions for $d_i,s_i^2$ in the model. Independence and
Cauchy--Schwarz give
\[
 \frac{(\sum_iw_id_i)^2}{\sum_iw_i^2s_i^2}
 \le\sum_i\frac{d_i^2}{s_i^2},
\]
%with equality exactly for $w_i$ proportional to $d_i/s_i^2$.
with equality for a nonzero weight vector exactly when $w_i=c\,d_i/s_i^2$ for a common $c\ne0$. The mean derivative of the weighted sum is then $\sum_i w_i d_i=c\sum_i d_i^2/s_i^2$. For an upper-tail test, we choose $c>0$ so that this derivative is positive.

For completeness, the root exists uniquely because
$g'(k)=-2\phi(k)/k^2<0$, $g(0+)=\infty$, and $g(\infty)=0$.
Let $D(k;q)=B(k)+8k^2/q$. %Direct differentiation, using $A'=2\phi$ and $B'=4k\Phi(-k)$, gives
Differentiating $E(k;q)$ with respect to $k$ at fixed $q$, using $A'=2\phi$ and $B'=4k\Phi(-k)$, gives
\[
 \partial_k E(k;q)=
 \frac{2A(k)\{A(k)-2k\phi(k)\}k}{D(k;q)^2}
 \{g(k)-8/q\}.
\]
Since $A(k)-2k\phi(k)=2\int_0^k[\phi(z)-\phi(k)]\,dz>0$,
the root is the unique maximizer within the clipped family. At the root,
$8k^2/q=2k\phi(k)-2k^2\Phi(-k)$, hence $D=A$.

We next optimize over bounded functions applied separately to each observation before summation.
Let $a=a_u>0$. Replace $u$ by its odd part
$u_o(z)=[u(z)-u(-z)]/2$. Under the symmetric Gaussian reference law,
\[
 |u_o|\le a,\quad \trE[Zu_o(Z)]=\trE[Zu(Z)],\quad
 \trE u_o(Z)^2\le\trVar(u(Z)).
\]
The last inequality follows by the orthogonality of the odd part and the centered even part in $L^2(\phi)$. At $k=k^\star(q)$,
\[
 \trE|Z-\psi_k(Z)|=2\{\phi(k)-k\Phi(-k)\}=8k/q.
\]
Consequently, with $V_u=\trVar(u(Z))$,
\begin{align*}
 |\trE[Zu(Z)]|
 &\le |\trE[\psi_k(Z)u_o(Z)]|
       +a\trE|Z-\psi_k(Z)|\\
 &\le \sqrt{B(k)V_u}+8ka/q\\
 &\le\sqrt{\{B(k)+8k^2/q\}\{V_u+8a^2/q\}}.
\end{align*}
The last step is a two-dimensional Cauchy--Schwarz inequality.
% Since the first factor in braces is $A(k)$, no bounded function has
% larger normalized efficacy. The choice $u=\psi_k$ attains equality;
% affine rescaling does not change the criterion when the actual range
% is used for privacy calibration. Conversely, equality forces the centered even part of $u$ to vanish and equality in both Cauchy--Schwarz inequalities.
% Because $B(k)>0$, the latter imply $h_o=t\psi_k$ almost surely for
% a nonzero constant $t$, with $a_h=|t|k$. Thus these affine shapes,
% up to null-set changes that do not enlarge the range, are the only maximizers.

% Summing the individually attainable bounds gives
% $J^\star=\sum_i n_i A(k_i^\star)$.
% At the canonical scale $d_i=s_i^2=n_iA(k_i^\star)$, so the optimal
% coefficients are equal. Strict increase in $q$ follows from
% Lemma~\ref{tr:lem:rho}. Sensitivity is the full range $2a_h$ under
% one-observation replacement, which explains the specified Laplace scale.
Since $B(k)+8k^2/q=A(k)=\rho(q)$, squaring gives the bound in~\eqref{tr:eq:linear-efficacy-bound}. The choice $u=\psi_k$ attains equality. Every maximizer must have an almost surely constant even part and attain equality in both Cauchy--Schwarz inequalities. Since $B(k)>0$, this requires $u_o=t\psi_k$ almost surely and $a_u=|t|k$ for some $t\ne0$. Conversely, every nonzero affine rescaling of $\psi_k$ attains the bound, as do null-set changes that do not enlarge its range.

At $k_i=k^\star(q_i)$, we have $d_i=s_i^2=n_i\rho(q_i)$, so equal
positive weights on $\widetilde T_i$ attain $J^\star=\sum_i n_i\rho(q_i)$. The same weights apply to $T_i=\Delta\widetilde T_i$ because $\Delta>0$ is common to all centers. If center $i$ multiplies $\psi_{k_i}$ by $t_i\ne0$ and adds a constant, the noise scale changes by a factor of $|t_i|$. The mean derivative of the privatized sum is then $t_i d_i$ and its variance is $t_i^2s_i^2$. Thus the optimal weights for the upper-tail test are $w_i=c/t_i$ with a common $c>0$. Lemma~\ref{tr:lem:rho} shows that both $k^\star(q)$ and $\rho(q)$ increase strictly with $q$.

\end{proof}

\subsection{Proof of Theorem~\ref{tr:thm:strict}}
\begin{proof}
%First suppose $a_i>0$. Substitution of the Laplace density gives
Since $|S_i|\le a_i$, substituting the Laplace density gives

\begin{align*}
 f_{\theta i}^T(t)&=\frac{e^{-t/b_i}}{2b_i}
                       \trE_\theta e^{S_i/b_i},&&t\ge a_i,\\
 f_{\theta i}^T(t)&=\frac{e^{t/b_i}}{2b_i}
                       \trE_\theta e^{-S_i/b_i},&&t\le-a_i.
\end{align*}
% Integrating either tail shows that conditional on $T_i\ge a_i$,
% $T_i-a_i$ is exponential with mean $b_i$, independently of $\theta$.
% The lower-tail overshoot has the same property. In the interior,
% $T_i=C_i$. These three cases define a Markov kernel recovering the law
% of $T_i$ from that of $C_i$ for every parameter value. Thus the bounded statistic is sufficient for the entire parameter family.
% The likelihood-ratio identity follows either from the tail formulas or
% from the reverse kernel. Independence gives the product reconstruction
% for all centers. We assume $a_i>0$ in the statement to avoid an artificial
% ambiguity between two coincident endpoints.

% For the power comparison write $\kappa_i=\ell_i^+-\ell_i^->0$,
% $L=\sum_i\ell_i^-$, and  $K=\sum_i \kappa_i$. Choose $j$ attaining
% the smallest $\kappa_i$. Two mixed-tail events are
On each tail the factor depending on $t$ cancels in the likelihood ratio, so $\ell_i(T_i)=\ell_i(C_i)$. If $|C_i|<a_i$, then $T_i=C_i$. Given $C_i=s a_i$ for $s\in\{-1,1\}$, the tail formulas show that $sT_i-a_i$ is exponential with mean $b_i$ for every $\theta$. Thus we can keep the interior values and replace each endpoint $s a_i$ by $s(a_i+E_i)$ using independent exponential draws $E_i$ with means $b_i$. This reproduces the conditional law of the releases given the clipped vector without recovering the realized excesses. Since this law is independent of $\theta$, the clipped vector is sufficient for the entire family.

For the power comparison, subscripts $0$ and $1$ refer to $H_0$ and $H_1$, respectively. Write $\Lambda=\sum_i\ell_i(T_i)$ for the joint log-likelihood ratio. Set $\kappa_i=\ell_i^+-\ell_i^->0$, $L_-=\sum_i\ell_i^-$ and $K=\sum_i\kappa_i$. Choose $j$ with $\kappa_j=\min_i\kappa_i$ and consider the events
\[
 A=\{T_j>a_j,\ T_i<-a_i\ (i\ne j)\},\qquad
 B=\{T_j<-a_j,\ T_i>a_i\ (i\ne j)\}.
\]
% On them the total log-likelihood ratios equal
% $u=L+\kappa_j$ and $v=L+K-\kappa_j$, respectively. Since $m\ge3$ and all
% increments are positive, $K\ge m \kappa_j>2\kappa_j$, so $u<v$.

% Let $V=\sum_iw_iT_i$ with all $w_i>0$. On either mixed-tail event,
% $V$ ranges over the entire real line: one can increase a positive-tail
% coordinate and decrease a negative-tail coordinate without leaving the
% event. More precisely, the convolution of the restrictions to these
% open half-lines has a positive density at every finite $V$. The original
% joint density is positive everywhere because it is a product of Laplace
% convolutions. Hence $\trP_0(A\mid V)>0$ and
% $\trP_0(B\mid V)>0$ for almost every $V$.

% Suppose a $V$-measurable test $p(V)$ has the power of a size-$\alpha$
% full likelihood-ratio test. Since the original likelihood ratio is
% strictly positive and bounded away from zero and infinity, the
% Neyman--Pearson equality conditions require size exactly $\alpha$ and
% $p(V)=0$ when $\Lambda<c$, $p(V)=1$ when $\Lambda>c$, for a finite
% log-critical value $c$; randomization is possible only on $\Lambda=c$.
% If $c>u$, event $A$ forces $p(V)=0$ for almost every $V$, contradicting
% $\alpha>0$. If $c\le u$, then $v>c$ and event $B$ forces $p(V)=1$
% for almost every $V$, contradicting $\alpha<1$. This proves strictness
% at every nontrivial size, including sizes requiring boundary randomization.
On $A$ and $B$, $\Lambda$ equals $u=L_-+\kappa_j$ and $v=L_-+K-\kappa_j$, respectively. Since $m\ge3$ and $\kappa_j>0$, $K\ge m\kappa_j>2\kappa_j$, so $u<v$.

Let $V=\sum_i w_iT_i$ with all $w_i>0$. Under $H_0$, each $T_i$ has positive density on $\trR$. Conditioning on $A$ or $B$ preserves independence since each event restricts the coordinates separately. One summand has positive density on an upper half-line and another on a lower half-line. Their sum has positive density on $\trR$, as does $V$. Hence, $\trP_0(A\mid V)>0$ and $\trP_0(B\mid V)>0$ almost surely.

Fix $0<\alpha<1$ and let $\tau_\alpha$ be the critical value of $\Lambda$ for the size-$\alpha$ full-vector likelihood-ratio test. Suppose a test with rejection probability $p(V)\in[0,1]$ and $\trE_0[p(V)]\le\alpha$ has the same power. By the proof of Lemma~\ref{tr:lem:NP} with $t=e^{\tau_\alpha}>0$, equality requires $\trE_0[p(V)]=\alpha$ and, almost surely, $p(V)=0$ when $\Lambda<\tau_\alpha$ and $p(V)=1$ when $\Lambda>\tau_\alpha$. If $\tau_\alpha>u$, then $p(V)=0$ on $A$. Since $\trP_0(A\mid V)>0$ almost surely, this forces $p(V)=0$ almost surely, contradicting $\alpha>0$. If $\tau_\alpha\le u$, then $v>\tau_\alpha$ and $B$ similarly forces $p(V)=1$ almost surely, contradicting $\alpha<1$. Thus, every test based on $V$ of size at most $\alpha$ has strictly lower power, even when the full-vector test randomizes at the cutoff.

In the Gaussian construction, couple the observations under $H_1$ to
those under $H_0$ by adding $\Delta>0$. The sum of clipped contributions
is nondecreasing under this coupling and strictly increases with positive
probability. Thus $\trE_1e^{S_i/b_i}>\trE_0e^{S_i/b_i}$ while
$\trE_1e^{-S_i/b_i}<\trE_0e^{-S_i/b_i}$. In particular
$\ell_i^+>0>\ell_i^-$, which verifies the strict tail-increment
assumption. The proof above does not use symmetry or monotonicity of the
interior likelihood ratio.
\end{proof}

\subsection{Proof of Theorem~\ref{tr:thm:power}}
\label{tr:app:powerproof}
We verify a joint central limit theorem and a likelihood expansion, then
apply the likelihood-ratio change of measure underlying local asymptotic normality
\citep[Chapters 6--7]{vandervaart1998asymptotic}.

\begin{proof}
Consider one of the $r$ independent groups of $m$ centers in Theorem~\ref{tr:thm:power}. Different centers may have identical design parameters. To prove the optimality claim, allow each center $i$ to use a fixed bounded function $u_i$ with half-range $a_{u_i}>0$ as in Theorem~\ref{tr:thm:clipping}. In each group, write $\widetilde T_i=\sum_j u_i(X_{ij})+\xi_i$, where $\xi_i\sim\trLap(2a_{u_i}/\varepsilon_i)$ independently across centers and independently of the observations. At the midpoint $\theta=0$, the mean of $\widetilde T_i$, its mean derivative and its variance are
\[
 \mu_i=n_i\trE[u_i(Z)],\qquad d_i=n_i\trE[Zu_i(Z)],\qquad
 s_i^2=n_i\trVar(u_i(Z))+8a_{u_i}^2/\varepsilon_i^2.
\]
Subtracting the fixed $\mu_i$ preserves the mean derivative, variance and covariance with the score. For $u_i=\psi_{k_i}$, oddness gives $\mu_i=0$.

Let $P_\theta$ and $f_\theta$ denote the law and density of the centered vector $(\widetilde T_i-\mu_i)_{i=1}^m$ in one group. This translation preserves likelihood ratios. Write $p$ for the joint density of the noise vector. Since $|u_i(x)-\trE[u_i(Z)]|\le 2a_{u_i}$, the shift of each Laplace density conditional on the data is at most $n_i\varepsilon_i$ in units of its scale. Thus the conditional density of the centered vector divided by $p$ lies between $e^{-B}$ and $e^B$ for $B=\sum_i n_i\varepsilon_i$. The same bounds hold for $f_\theta/p$.

For $j=1,2,3$, the $j$th derivative of the Gaussian input density is that density times a degree-$j$ polynomial in $\sum_{i,l}(X_{il}-\theta)$. On compact $\theta$-intervals these derivatives have an integrable envelope. Differentiating under the integral therefore gives uniform bounds on $(\partial_\theta^j f_\theta)/p$ and hence on the first three derivatives of $\log f_\theta$. Write $s=\left.\partial_\theta\log f_\theta\right|_0$ for the group score, with $\trE_0s=0$ and Fisher information $I_u=\trE_0s^2$. Since $\int f_\theta(v)\,dv=1$ for every $\theta$, differentiating twice with respect to $\theta$ under the integral gives
\[
0=\int \left.\partial_\theta^2 f_\theta(v)\right|_{\theta=0}\,dv
=\trE_0\!\left[
\left.\partial_\theta^2\log f_\theta\right|_0+s^2
\right].
\]
Thus $\trE_0[\left.\partial_\theta^2\log f_\theta\right|_0]=-I_u$. For $t=z/\sqrt r$, Taylor's formula, the law of large numbers, and the bounded third derivative imply
\begin{equation}
 \log\frac{dP_t^{\otimes r}}{dP_0^{\otimes r}}
 =\frac{z}{\sqrt r}\sum_{a=1}^r s_a-\frac{z^2I_u}{2}+o_{P_0}(1).
 \label{tr:eq:LAN-fixed}
\end{equation}
For any fixed nonzero weight vector $\mathbf w$ used in each group, set
\[
 W_{\mathbf w}=\sum_i w_i(\widetilde T_i-\mu_i),\qquad
 D_{\mathbf w}=\sum_i w_i d_i,\qquad S_{\mathbf w}^2=\sum_i w_i^2s_i^2.
\]
To test with the uncentered sum over $r$ groups, add $r\sum_i w_i\mu_i$ to the critical value of the centered sum. At $\theta=0$, $W_{\mathbf w}$ has mean zero and variance $S_{\mathbf w}^2$. Differentiating its mean gives $\trCov_0(W_{\mathbf w},s)=D_{\mathbf w}$.

Under $P_0^{\otimes r}$, the joint central limit theorem gives a centered normal limit for $r^{-1/2}\sum_a(W_{\mathbf w,a},s_a)$, where $a$ indexes groups. The exponential of the limiting log-likelihood ratio in~\eqref{tr:eq:LAN-fixed} has mean one. Hence the local laws are contiguous to the midpoint law. Under $\theta=z/\sqrt r$, the change of measure shifts the limiting mean to $(zD_{\mathbf w},zI_u)$ without changing the covariance matrix. Thus $\sum_a W_{\mathbf w,a}/(\sqrt r S_{\mathbf w})$ converges in
distribution to $N(zD_{\mathbf w}/S_{\mathbf w},1)$. Taking $z=-h/2$ under the null and $z=h/2$ under the alternative gives limiting upper-tail power
$\Phi(hD_{\mathbf w}/S_{\mathbf w}-z_{1-\alpha})$.

By Cauchy--Schwarz, $D_{\mathbf w}/S_{\mathbf w}\le
(\sum_i d_i^2/s_i^2)^{1/2}$. If some $d_i\ne0$, equality holds for $w_i=d_i/s_i^2$, giving $W=\sum_i(d_i/s_i^2)(\widetilde T_i-\mu_i)$.
If $D_{\mathbf w}=0$, the limiting power is $\alpha$. This holds for every nonzero $\mathbf w$ when all $d_i=0$. By Theorem~\ref{tr:thm:clipping}, optimal clipping and equal positive weights attain the largest possible shift.

For $u_i=\psi_{k_i}$, we have $\sum_i d_i^2/s_i^2=J$ and $I_u=I$, giving the first limit in~\eqref{tr:eq:power-limits} for the optimal weights. Subtracting the expansions in~\eqref{tr:eq:LAN-fixed} at $z=h/2$ and $z=-h/2$ gives the log-likelihood ratio $h r^{-1/2}\sum_a s_a+o_{P_0}(1)$. By contiguity the remainder vanishes in probability under both hypotheses. The limiting normal laws have mean $-h^2I/2$ under the null and $h^2I/2$ under the alternative, both with variance $h^2I$. This gives the second limit. For both tests, continuity and strict increase of the limiting distribution functions justify convergence of the calibrated quantiles. Lemma~\ref{tr:lem:FI} gives $J<I$.
\end{proof}

\subsection{Proof of Theorem~\ref{tr:thm:mse}}
\begin{proof}
% For fixed weights summing to one the estimator is unbiased. Independence
% gives
For fixed weights satisfying $\sum_i w_i=1$, the estimator $\widehat\theta=\sum_i w_iY_i$ is unbiased. Independence of the privatized means in~\eqref{tr:eq:mean} gives
\[
 \trE_\theta(\widehat\theta-\theta)^2
 =\theta(1-\theta)\sum_i w_i^2/n_i+
      2\sum_i w_i^2/(n_i^2\varepsilon_i^2).
\]
Every term containing the parameter is maximized simultaneously at
$\theta=1/2$. This proves $R(\mathbf w)=\sum_iw_i^2v_i$.
The inequality
$1=(\sum_iw_i)^2\le(\sum_iw_i^2v_i)(\sum_iv_i^{-1})$
gives the unique minimizing weights and the minimum risk.

With common budget, $v_i^{-1}=4n_i^2\varepsilon^2/(n_i\varepsilon^2+8)$.
Substitute $n_i=Np_i$ and the stated pooled risk to obtain the exact
formula for $r_E$. Since $p_i\le1$, its formula gives $r_E\ge H$
and $r_E\le(1+q_P/8)H$. Also
$(1+q_P/8)p_i^2/(1+p_iq_P/8)\le p_i$ termwise, proving $r_E\le1$.
For $r_L$, monotonicity of $\rho$ yields $r_L\le1$, while decrease
of $\rho(q)/q$ gives $\rho(p_iq_P)\ge p_i\rho(q_P)$, hence
$r_L\ge H$. Finally \eqref{tr:eq:rho-bounds} gives
\[
 \frac{\rho(p_iq_P)}{\rho(q_P)}
 \le p_i(1+q_P/8),
\]
% which proves the common refined upper bound. Dividing by $H>0$ gives
% the relative convergence; reciprocating gives the MSE-inflation bound.
% For equal sizes, substitute $n_i=N/m$ and $w_i=1/m$. The endpoint
% mechanisms and three exact risks then follow directly from the
% replacement sensitivities $1/N,1/n_i,1$.
which proves the refined upper bound for $r_L$. For fixed shares $p_i$, the bounds imply that both $r_E$ and $r_L$ converge to $H$ as $q_P\to0$. Since $H>0$, the MSE inflation factor $R_C/R_P=1/r_E$ converges to its upper bound $1/H$.

Under the common budget $\varepsilon$, suppose $m\mid N$ and $n_i=N/m$ for every $i$. All $v_i$ are equal, so $w_i^\star=1/m$ and
\[
 R_C=\frac{1}{m^2}\sum_i v_i
     =\frac{1}{4N}+\frac{2m}{N^2\varepsilon^2}.
\]
For $m=1$, this gives the pooled risk $R_P$. For $m=N$, each observation is privatized separately, giving $R_C=1/(4N)+2/(N\varepsilon^2)$.
\end{proof}

\subsection{Proof of Theorem~\ref{tr:thm:assignment}}
\begin{proof}
Write $q=n\lambda$. The derivative identity in Lemma~\ref{tr:lem:rho} gives
\[
 2\rho'(q)+q\rho''(q)=\frac{16k^\star(q)(k^\star)'(q)}q>0.
\]
Consequently
\[
 \partial_n^2F_L=\lambda\{2\rho'+q\rho''\}>0,
 \qquad
 \partial_n\partial_\lambda F_L=n\{2\rho'+q\rho''\}>0.
\]
Its first derivatives are $\rho+q\rho'$ and $n^2\rho'$, both
positive. For estimation, direct differentiation gives
\[
 \partial_n^2F_E=\frac{512\lambda}{(n\lambda+8)^3}>0,
 \qquad
 \partial_n\partial_\lambda F_E=\frac{512n}{(n\lambda+8)^3}>0,
\]
and the first derivatives are positive as well.

%Each function is continuous at $n=0$ with value zero and is strictly
% convex for $n>0$. For $x,y>0$, strict convexity on $[0,x+y]$
% gives $F(x,\lambda)+F(y,\lambda)<F(x+y,\lambda)$; this proves the splitting comparison.
% Jensen's inequality gives the fixed-$N,m$ equal-size minimum. For
% integers, exchanging one observation between two sizes differing by at
% least two strictly lowers the sum when moving it from the larger to the
% smaller, proving the stated integer characterization. The reverse
% transfer raises the criterion. 
Each $F\in\{F_L,F_E\}$ extends continuously to $n=0$ with $F(0,\lambda)=0$.
For $x,y>0$, strict convexity gives $F(x,\lambda)+F(y,\lambda)<F(x+y,\lambda)$. Thus, splitting a center into two nonempty centers, each with the original privacy budget, strictly decreases both $J^\star$ and the
estimation precision $\mathcal V$. Consequently, $R_C=1/\mathcal V$ increases.

For fixed $N,m$ and a common budget, Jensen's inequality shows that equal sizes minimize $\sum_i F(n_i,\lambda)$ when $m\mid N$. More generally, if two integer sizes satisfy $x\ge y+2$, strict convexity gives
\[
 F(x-1,\lambda)+F(y+1,\lambda)<F(x,\lambda)+F(y,\lambda).
\]
Moving one observation from the larger center to the smaller one decreases both sums. Repeating this step yields sizes $\lfloor N/m\rfloor$ or $\lceil N/m\rceil$, which minimize $J^\star$ and $\mathcal V$ and maximize $R_C$. For budgets $\lambda_2>\lambda_1$ and sizes $n_2>n_1$,
\[
 F(n_2,\lambda_2)+F(n_1,\lambda_1)-F(n_2,\lambda_1)-F(n_1,\lambda_2)
 =\int_{n_1}^{n_2}\int_{\lambda_1}^{\lambda_2}F_{n\lambda}(u,v)\,dv\,du>0.
\]
Successive swaps establish the largest and smallest budget assignments;
this is the usual increasing-differences argument
\citep{topkis1998supermodularity}.

For sample-size weights, simplify
\[
 \sum_i\frac{n_i^2}{N^2}v_i
 =\frac1{4N}+\frac2{N^2}\sum_i\varepsilon_i^{-2}.
\]
The numerator of $R_{\rm size}/R_C$ is unchanged
under every permutation, whereas its denominator is the reciprocal of
$\sum_iF_E(n_i,\varepsilon_i^2)$. The relative loss is therefore largest
at the same-order assignment and smallest at the opposite-order assignment.

\end{proof}

 \section{Weighting rules, additional centers, and stronger protection}
\label{tr:app:extensions}
\begin{trproposition}[Estimation risk for the optimum weights and a variance-scaled variant]
\label{tr:prop:minweights}
For the Bernoulli--Laplace means, every fixed weight vector summing to one
satisfies
\begin{equation}
 R(\mathbf w)=R_C+\sum_i v_i(w_i-w_i^\star)^2,
 \quad R_C=(\sum_i v_i^{-1})^{-1}.\label{tr:eq:excess-risk}
\end{equation}
Equal weights are optimal exactly when all $v_i$ are equal. Sample-size
weights are optimal exactly when all $n_i\varepsilon_i^2$ are equal.
% The minimum weights
% \[
%  u_i=\min\{n_i,n_i^2\varepsilon_i^2\},\qquad
%  w_i^{\min}=u_i/\sum_j u_j
% \]
% are a heterogeneous-budget adaptation of the common-budget weighting
% component in \citet[Eq.~(8)]{li2024federated}.
% Our comparison applies their averaging weights to the specified
% privatized means and is restricted to this weighting step.
% For the variance-scaled minimum rule
We adapt the averaging weights of \citet[Eq.~(8)]{li2024federated} to center-specific privacy budgets by setting
\[
 u_i=\min\{n_i,n_i^2\varepsilon_i^2\},\qquad
 w_i=u_i/\sum_j u_j.
\]
We apply these weights to the same privatized means as the other rules. For our variance-scaled variant
\[
 u_i^{(8)}=\min\{n_i,n_i^2\varepsilon_i^2/8\},\qquad
 w_i^{(8)}=u_i^{(8)}/\sum_j u_j^{(8)},
\]
% one has the uniform fixed-mechanism bound
% \begin{equation}
%  1\le R(\mathbf w^{(8)})/R_C\le9/8.\label{tr:eq:nine-eighths}
% \end{equation}
% The bound holds uniformly over the given sizes and positive budgets.
the worst-case MSE before projection satisfies
\begin{equation}
 1\le R(\mathbf w^{(8)})/R_C<9/8.\label{tr:eq:nine-eighths}
\end{equation}
The bound is sharp. Even for two centers with one observation each,
the supremum of this ratio over finite positive privacy budgets is $9/8$.
\end{trproposition}

\begin{proof}
Since $v_i w_i^\star=R_C$ and $\sum_i(w_i-w_i^\star)=0$, expanding the
quadratic risk about $\mathbf w^\star$ proves \eqref{tr:eq:excess-risk}.
The equality conditions follow from uniqueness of the minimizing weights:
for sample-size weights, $n_iv_i=1/4+2/(n_i\varepsilon_i^2)$ must
be constant. The formula \eqref{tr:eq:size-invariance} gives their risk
under any budget assignment.

% Write $a_i=4n_i$, $b_i=n_i^2\varepsilon_i^2/2$, and
% $p_i=a_ib_i/(a_i+b_i)=v_i^{-1}$ in this proof only.
% Then $4u_i^{(8)}=\min(a_i,b_i)=r_ip_i$ with $1\le r_i\le2$.
% Let $\trE_p$ denote expectation under probabilities
% $p_i/\sum_jp_j$. A direct substitution gives
% \[
%  R(\mathbf w^{(8)})/R_C=
%  \frac{\trE_p r^2}{(\trE_p r)^2}.
% \]
% For $1\le r\le2$, $(r-1)(r-2)\le0$, so
% $\trE_p r^2\le3\mu-2$ with $\mu=\trE_p r\in[1,2]$.
% The maximum of $(3\mu-2)/\mu^2$ on this interval is $9/8$,
% at $\mu=4/3$. The lower bound is Jensen's inequality.
Since $4u_i^{(8)}$ is the reciprocal of the larger variance component in~\eqref{tr:eq:mean}, $r_i=4v_i u_i^{(8)}$ is the sum of the two components divided by their maximum. Both are positive, so $1<r_i\le2$.
With $\mu=\sum_i w_i^\star r_i$, we have $w_i^{(8)}=w_i^\star r_i/\mu$.
Using $v_iw_i^\star=R_C$ and $r_i^2\le3r_i-2$ gives
\[
 \frac{R(\mathbf w^{(8)})}{R_C}
 =\frac{\sum_i w_i^\star r_i^2}{\mu^2}
 \le\frac{3\mu-2}{\mu^2}
 =\frac98-\frac{(3\mu-4)^2}{8\mu^2}.
\]
Attaining $9/8$ would require $\mu=4/3$ and $r_i\in\{1,2\}$ for every $i$.
Since $r_i>1$, this would give $\mu=2$. The lower bound follows
from~\eqref{tr:eq:excess-risk}.

To show sharpness, take $m=2$, $n_1=n_2=1$ and $\varepsilon_1^2=8$.
For $\varepsilon_2^2\ge8$, both $u_i^{(8)}$ equal one, giving equal
weights. As $\varepsilon_2\to\infty$, $v_1=1/2$ and
$v_2=1/4+2/\varepsilon_2^2\to1/4$. Thus
$R(\mathbf w^{(8)})=(v_1+v_2)/4\to3/16$ and
$R_C=v_1v_2/(v_1+v_2)\to1/6$, so the ratio approaches $9/8$.
\end{proof}

\begin{trproposition}[Adding a center under different weighting rules]
\label{tr:prop:joining}
% Let existing independent means have variances $v_i$ at the common
% worst-case parameter. Define
% $\mathcal V=\sum_i v_i^{-1}$,
% $S_v=\sum_i v_i$, and $S_{n^2v}=\sum_i n_i^2v_i$.
% A new independent center with
% $v_0=1/(4n_0)+2/(n_0^2\varepsilon_0^2)$ gives
For the original $m$ centers with $N$ observations, let $\mathcal V=\sum_i v_i^{-1}$, $S_v=\sum_i v_i$, and $S_{n^2v}=\sum_i n_i^2v_i$. A new center contributes $n_0$ additional independent observations from the same Bernoulli population. All original releases remain available and unchanged. With $v_0=1/(4n_0)+2/(n_0^2\varepsilon_0^2)$, the minimum worst-case MSEs over fixed weights summing to one satisfy
\[
 \frac{R_{\rm new}^{\rm lin}}{R_{\rm old}^{\rm lin}}
 =\frac{\mathcal V}{\mathcal V+v_0^{-1}}<1.
\]
%Compulsory equal weighting increases its own MSE exactly when
Under equal weighting, the worst-case MSE is higher
after the center joins if and only if
\[
 v_0>S_v(2m+1)/m^2.
\]
%Compulsory sample-size weighting increases its own MSE exactly when
Under sample-size weighting, the worst-case MSE is
higher after the center joins if and only if
\[
 n_0^2v_0>S_{n^2v}\frac{(N+n_0)^2-N^2}{N^2}.
\]
For general optimal inference with existing data and mechanisms unchanged,
additional optional data cannot worsen the achievable risk or power,
because they can be ignored \citep{blackwell1953equivalent}.
\end{trproposition}

\begin{proof}
For optimal linear weights, add $v_0^{-1}$ to $\mathcal V$.
The old and new equal-weight risks are $S_v/m^2$ and
$(S_v+v_0)/(m+1)^2$; rearranging their strict comparison gives the
first boundary. The sample-size-weight risks are
$S_{n^2v}/N^2$ and $(S_{n^2v}+n_0^2v_0)/(N+n_0)^2$; rearranging
gives the second. In a general decision problem, every old rule remains feasible after
adding data because it can ignore the new coordinate. The two strict
boundaries quantify the effects of imposing the specified weights
while holding the existing data and mechanisms fixed.
\end{proof}

\begin{trproposition}[Replacement of an entire center dataset]
\label{tr:prop:whole}
%Consider the stronger guarantee protecting arbitrary replacement of all observations at one center, with a common budget $\varepsilon$. For the specified mean-plus-Laplace mechanisms the separately privatized mean at center $i$ uses scale $1/\varepsilon$, with
Under center-level adjacency with a common budget $\varepsilon$, each center adds independent Laplace noise of scale $1/\varepsilon$ to its sample mean. The maximum variance of center $i$'s release is
\[
 v_i^{\rm whole}=\frac1{4n_i}+\frac2{\varepsilon^2}.
\]
The minimum worst-case mean-squared error among fixed linear unbiased
combinations of these privatized center means is $(\sum_i1/v_i^{\rm whole})^{-1}$. %Its precision contribution $4n\varepsilon^2/(\varepsilon^2+8n)$ is strictly concave in $n$. Therefore, for fixed $N,m$ and common budget, balanced sizes minimize this risk, reversing the size-allocation conclusion under one-observation protection. For balanced $n_i=N/m$,
A center of size $n$ contributes $F(n)=4n\varepsilon^2/(\varepsilon^2+8n)$ to total precision. Since $F$ is strictly concave, for fixed $N$ and $m$ this risk is minimized when center sizes differ by at most one. These allocations maximize the corresponding risk under record-level adjacency (Theorem~\ref{tr:thm:assignment}). If $m\mid N$ and $n_i=N/m$ for all $i$, the risks for separate releases and a single privatized pooled mean under center-level adjacency are
\begin{equation}
 R_{{\rm whole},{\rm sep}}=\frac1{4N}+\frac2{m\varepsilon^2},
 \qquad
 R_{{\rm whole},{\rm pooled}}=\frac1{4N}+\frac2{m^2\varepsilon^2}.
 \label{tr:eq:whole-risks}
\end{equation}
% The central comparator protects replacement of the same original center dataset. If $N>1$, the separate risk exceeds the constant estimator's worst-case MSE $1/4$ exactly when $m<8N/\{(N-1)\varepsilon^2\}$; for $N=1$ it always exceeds $1/4$ at a finite budget. These formulas optimize fixed linear unbiased combinations of the specified releases. 
For these equal sizes and $N>1$, the separate risk exceeds the worst-case MSE $1/4$ of the constant estimator $1/2$ exactly when $m<8N/\{(N-1)\varepsilon^2\}$. For $N=1$ it exceeds $1/4$ at every finite budget. For minimax analysis of user-level local privacy,
see \citet{kent2026userlevel}.
\end{trproposition}

\begin{proof}
Replacing an entire center changes its bounded mean by at most one.
Laplace calibration gives the noise variance $2/\varepsilon^2$.
The same simultaneous worst-case parameter $\theta=1/2$ and quadratic
minimization as before give the exact linear risk. 
% Differentiating its precision contribution twice gives $-64\varepsilon^4/(\varepsilon^2+8n)^3<0$, so Jensen's inequality proves the balanced-size optimum. The pooled mean changes by at most $n_i/N$ when center $i$ is replaced, hence by $1/m$ in the balanced case. This yields the two noise terms in \eqref{tr:eq:whole-risks}.
Since $F''(n)=-64\varepsilon^4/(\varepsilon^2+8n)^3<0$, for integers
$x\ge y+2$ we have $F(x-1)+F(y+1)>F(x)+F(y)$. Moving one observation from the larger center to the smaller one thus increases total precision. Repeating this step yields sizes differing by at most one.

The pooled mean $\bar X=\sum_i(n_i/N)\bar X_i$ weights all observations equally. Replacing center $i$ changes $\bar X$ by at most $n_i/N$, attained by replacing an all-zero dataset at that center with all ones. Thus, the sensitivity is $\max_i(n_i/N)$. For equal sizes it is $1/m$, and the optimal weights are $1/m$. Averaging the releases gives noise variance $2/(m\varepsilon^2)$, whereas privatizing $\bar X$ once gives $2/(m^2\varepsilon^2)$. Adding the common worst-case sampling variance $1/(4N)$ gives~\eqref{tr:eq:whole-risks}. Solving $1/(4N)+2/(m\varepsilon^2)>1/4$ gives the stated threshold. The constant estimate $1/2$ is private with no noise and has worst-case MSE $1/4$, providing an upper bound on the risk achievable when biased estimators are allowed. When $m$ varies at fixed $N$, the protected group itself changes. %For unequal sizes, a pooled unweighted mean under this common-budget guarantee has sensitivity $\max_i n_i/N$, not $1/m$.
\end{proof}

\begin{trremark}[Different success probabilities across centers]
\label{tr:rem:target} 
We return to record-level adjacency and the privatized means $Y_i$ in~\eqref{tr:eq:mean}. Suppose the observations are independent with $X_{ij}\sim\trBer(\theta_i)$. Let $a_i\ge0$ be center $i$'s prespecified share of the target population, with $\sum_i a_i=1$. Our target is $\theta_a=\sum_i a_i\theta_i$. If the target population has the same center shares as the sample, then $a_i=n_i/N$.

For fixed weights summing to one, the bias of $\widehat\theta_{\mathbf w}=\sum_i w_iY_i$ is $\sum_i(w_i-a_i)\theta_i$. This bias vanishes for every vector of success probabilities if and only if $w_i=a_i$ for every $i$. To see necessity, set $\theta_i=1$ and all other probabilities to zero.

Since $\sum_i(w_i-a_i)=0$, the bias equals $\sum_i(w_i-a_i)(\theta_i-\theta_0)$ for any $\theta_0$. If $|\theta_i-\theta_0|\le\delta$ for all $i$, its magnitude is at most $\delta\|\mathbf w-\mathbf a\|_1$. Independence and $\trVar(Y_i)\le v_i$ therefore give
\[
 \trE[(\widehat\theta_{\mathbf w}-\theta_a)^2]
 \le \sum_i w_i^2v_i+\delta^2\|\mathbf w-\mathbf a\|_1^2.
\]
The inverse-variance weights in Theorem~\ref{tr:thm:mse} minimize the variance bound, while the target shares eliminate bias.

In the UCI Heart Disease example (Section~\ref{sec:estimation-experiments}), we hold the records fixed. Averaging only over the privacy noise gives bias $\sum_i(w_i-n_i/N)\bar X_i$ relative to the pooled empirical proportion.
\end{trremark}

\section{Minimax risk when centers independently privatize their observations once}
\label{tr:app:minimax}
Related effective-sample-size expressions and central--center-level--local
comparisons appear in \citet{li2024federated}; heterogeneous
privacy constraints are studied by
\citet{cai2024functional,cai2024hetero,aliakbarpour2026heterogeneous}.
We give explicit bounds for squared error in the pure-DP Bernoulli model.

\begin{trlemma}[Fisher-information contraction for a private Bernoulli center]
\label{tr:lem:contraction}
Let $X\sim\trBer(\theta)^{\otimes n}$, and let $M$ be an arbitrary
pure $\varepsilon$-DP mechanism under one-observation replacement.
For $\theta\in[1/4,3/4]$, the Fisher information of its output obeys
\[
 \mathcal I_M(\theta)\le
 \min\left\{\frac{n}{\theta(1-\theta)},
                 16n^2\tanh^2(\varepsilon/2)\right\}
 \le16\min\{n,n^2\varepsilon^2\}.
\]
\end{trlemma}

\begin{proof}
There are finitely many input vectors. Use their summed output measures
as a dominating measure, and denote each conditional density by $q_x$.
The pure-DP condition gives $q_x\le e^\varepsilon q_{x'}$ almost
everywhere for adjacent inputs. Differentiate the Bernoulli product
mixture to obtain
\[
 p_\theta'=
 \sum_{j=1}^n\trE_{X_{-j}}[q_{(X_{-j},1)}-q_{(X_{-j},0)}].
\]
For nonnegative $a,b$ whose ratio is between $e^{-\varepsilon}$ and
$e^\varepsilon$, $|a-b|\le\tanh(\varepsilon/2)(a+b)$.
For $\theta\in[1/4,3/4]$,
$a+b\le4\{\theta a+(1-\theta)b\}$. Thus
$|p_\theta'|\le4n\tanh(\varepsilon/2)p_\theta$, giving the second
information bound. The output score is the conditional expectation of
the input score, whose variance is $n/\{\theta(1-\theta)\}$;
conditional Jensen gives the first. Finally use
$1/\{\theta(1-\theta)\}\le16/3$ and
$\tanh(\varepsilon/2)\le\varepsilon/2$.
\end{proof}

\begin{trproposition}[Pure-DP Bernoulli minimax rate when centers independently privatize their observations once]
\label{tr:prop:minimax}
Let $R^*(\mathcal P)$ be the infimum, over arbitrary mechanisms by which
each center independently privatizes its observations once under its
respective pure-DP budget and over all estimators of their joint outputs,
of worst-case squared error over
$\theta\in[0,1]$. With
$\Gamma(\mathcal P)=\sum_i\min\{n_i,n_i^2\varepsilon_i^2\}$,
\begin{equation}
 \frac{1}{16\pi^2\{1+\Gamma(\mathcal P)\}}
 \le R^*(\mathcal P)
 \le\frac{9/2}{1+\Gamma(\mathcal P)}.
 \label{tr:eq:minimax-rate}
\end{equation}
Also
$\rho(1)\Gamma(\mathcal P)\le J^\star(\mathcal P)
\le\Gamma(\mathcal P)$.
The estimation bound allows arbitrary mechanisms and estimators within
the stated protocol. The Gaussian bound concerns optimized linear efficacy
for statistics formed by applying bounded functions separately to each
observation, summing within each center, and adding Laplace noise
calibrated to each function's range.
\end{trproposition}

\begin{proof}
For the lower bound, use the smooth prior
$\pi(\theta)=4\sin^2(2\pi(\theta-1/4))$ on $(1/4,3/4)$.
It integrates to one, vanishes at the endpoints, and its prior information
is $\int(\pi')^2/\pi=16\pi^2$. Independence of the center outputs and
Lemma~\ref{tr:lem:contraction} give total information at most $16\Gamma$.
Here is the van Trees argument explicitly
\citep{gill1995vantrees}. The joint score of parameter and outputs is
$S=\partial_\theta\log p_\theta(Y)+\pi'/\pi$ and has squared
expectation at most $16\Gamma+16\pi^2$. Integration by parts, with
vanishing prior boundary terms, gives
$\trE[(\widehat\theta-\theta)S]=1$ for any finite-risk estimator
(after projection into $[0,1]$ if needed). Cauchy--Schwarz therefore
gives Bayes risk at least $1/(16\Gamma+16\pi^2)$, which is at least
the lower bound in \eqref{tr:eq:minimax-rate}. Worst-case risk is no
smaller than Bayes risk.

For the upper bound, use the actual mean-plus-Laplace mechanism and the
optimal fixed linear weights, then project the estimate into $[0,1]$.
Projection cannot increase squared error. Since
\[
 v_i^{-1}=\frac{4n_iq_i}{q_i+8}
 \ge\frac49\min\{n_i,n_iq_i\},
\]
the resulting risk is at most $9/(4\Gamma)$. The alternative constant
estimator has risk at most $1/4$. If $\Gamma\ge1$, the first bound is
at most $(9/2)/(1+\Gamma)$; if $\Gamma<1$, the constant bound is
smaller than that expression. The Gaussian efficacy comparison follows
from Lemma~\ref{tr:lem:rho}, term by term. %Neither the lower-bound proof nor the upper-bound construction assumes that an unbounded Gaussian mean has finite replacement sensitivity.

\end{proof}

\begin{trcorollary}[Balanced rates under the same protected unit]
\label{tr:cor:rates}
%For common $\varepsilon$ and balanced sizes,
For a common budget $\varepsilon$, $m\mid N$, and $n_i=N/m$ for all $i$,
\[
 \Gamma_m=\min\{N,N^2\varepsilon^2/m\}.
\]
The cases $m=1$ and $m=N$ give respectively the central and local
endpoints of the one-shot architecture. The minimax rate is
$(1+\Gamma_m)^{-1}$ within that architecture. 
\end{trcorollary}
\begin{proof}
Substitute $n_i=N/m$ into the sum defining $\Gamma$ and apply
Proposition~\ref{tr:prop:minimax}.
\end{proof}

 \section{Local power with shrinking privacy budgets}\label{tr:app:shrinking}
\begin{trproposition}[Simultaneous stronger-privacy limit]\label{tr:prop:shrinking}
Fix positive integers $n_i$ and constants $e_i>0$, for finitely many indices $i$.
Let $\varepsilon_{i,r}=\tau_r e_i$, $\tau_r\downarrow0$,
$k_{i,r}=k^\star(n_i\tau_r^2e_i^2)$, and $r\tau_r^2\to\infty$.
For each $i$, observe $r$ independent centers with sample size $n_i$,
privacy budget $\varepsilon_{i,r}$, and clipping threshold $k_{i,r}$,
each contributing new observations.
For the efficacy $J_r$ and Fisher information $I_r$ of a collection with one center for each $i$,
\begin{equation}
 J_r\sim\frac{\tau_r^2}{4\pi}\sum_i n_i^2e_i^2,
 \qquad I_r/J_r\longrightarrow2.\label{tr:eq:factor-two}
\end{equation}
Under $\theta=\pm h/(2\sqrt{rI_r})$, $h>0$, the size-$\alpha$ sum-test and
likelihood-ratio-test powers tend to $\Phi(h/\sqrt2-z_{1-\alpha})$ and
$\Phi(h-z_{1-\alpha})$, respectively.
\end{trproposition}
The two criteria vanish for a fixed collection of centers, while repetition
makes total information diverge. The relative efficiency $1/2$ describes
this simultaneous limit.%, not the ratio of two finite-sample powers.
\begin{proof}
\textit{Uniform likelihood expansion for shrinking budgets.}
%Let $\tau=\tau_r$. For a collection with one center for each $i$, normalize each statistic as in the proof of Theorem~\ref{tr:thm:power}, now with $k_i=k^\star(n_i\tau^2e_i^2)$. Its noise-free part satisfies $|D_i|\le n_i\tau e_i/2$.
Let $\tau=\tau_r$, $k_i=k^\star(n_i\tau^2e_i^2)$ and
$b_i^\circ=2k_i/(\tau e_i)$. As in the proof of Lemma~\ref{tr:lem:FI}, normalize each release $\widetilde T_i$ by dividing it by $b_i^\circ$. The noise-free part of the normalized release has magnitude at most $n_i\tau e_i/2$, and its noise has density $p(v)=e^{-|v|}/2$. 
Let $p_m(\mathbf v)=\prod_i p(v_i)$ and $f_{\theta,\tau}$ be the
joint density of the normalized statistics. Constants below depend only
on the finitely many fixed $n_i,e_i$ and a compact parameter interval.
The kernel ratio to $p_m$ lies in $[e^{-C\tau},e^{C\tau}]$.
The input Gaussian derivative polynomial has zero expectation for every
positive derivative order. Subtracting $p_m$ inside the derivative
integral therefore yields, for $s=1,2$,
\begin{equation}
 e^{-C\tau}\le f_{\theta,\tau}/p_m\le e^{C\tau},
 \qquad
 |\partial_\theta^s f_{\theta,\tau}|/p_m\le C_s\tau.
 \label{tr:eq:uniform-density}
\end{equation}
Thus the reference score $s_\tau$ is uniformly $O(\tau)$.
Lemma~\ref{tr:lem:FI} and independence give
$I_r\sim2J_r\sim\tau^2\sum_i n_i^2e_i^2/(2\pi)$.

For $t=z/\sqrt{rI_r}$, the hypothesis $r\tau^2\to\infty$ implies
$t\to0$. Taylor-expand the density ratio, retaining its centered
remainder:
\[
 f_{t,\tau}/f_{0,\tau}=1+t s_\tau+u_{t,\tau},
 \quad |u_{t,\tau}|\le C\tau t^2,
 \quad \trE_0u_{t,\tau}=0.
\]
For $r$ independent product observations,
\[
 \trVar_0\Big(\sum_a u_{t,\tau,a}\Big)
 \le C r\tau^2t^4=O((r\tau^2)^{-1})\longrightarrow0.
\]
The sum of the $t^2s_\tau^2$ terms equals $z^2+o_{P_0}(1)$,
since its variance is bounded by $Cr t^4\tau^4=O(r^{-1})$.
The cross terms involving $u$ in the quadratic expansion are bounded by
$Cr\tau^2|t|^3=O((\sqrt r\tau)^{-1})$, and the squares of $u$
by $Cr\tau^2t^4$, both tending to zero. The cubic remainder of
$\log(1+t s+u)$ sums to at most
$Cr\tau^3|t|^3=O(r^{-1/2})$. We obtain
\begin{equation}
 \log\frac{dP_{t,\tau}^{\otimes r}}{dP_{0,\tau}^{\otimes r}}
 =\frac{z}{\sqrt{rI_r}}\sum_{a=1}^r s_{\tau,a}
  -\frac{z^2}{2}+o_{P_0}(1).
 \label{tr:eq:LAN-shrinking}
\end{equation}
Centering the density remainder is essential: a crude deterministic bound
on third log derivatives would unnecessarily impose a stronger growth
condition. This density-ratio expansion establishes the likelihood expansion
needed for the change of measure below.

At the canonical optimum the linear statistic for a collection with one center for each $i$ is
$W_r=\sum_i\widetilde T_i$, with variance and mean derivative $J_r$.
% Here $b_i^\circ=O(\tau)$ and each clipped sum is $O(\tau^2)$; therefore the moments of $W_r/\tau$ of every fixed order are uniformly bounded. The normalized score $s_\tau/\tau$ is uniformly bounded by \eqref{tr:eq:uniform-density}. A joint triangular-array central limit theorem follows, with variances one and correlation $\sqrt{J_r/I_r}\to1/\sqrt2$ after normalizing by $J_r,I_r$. The same normal likelihood-ratio change of measure applied to \eqref{tr:eq:LAN-shrinking}, at $z=\pm h/2$, gives limiting means $\mp h\sqrt{J_r/I_r}/2$ for the linear statistic and $\mp h/2$ for the normalized score. Calibrating the null quantile proves the two simultaneous-limit power formulas.
Here $b_i^\circ=O(\tau)$ and each noiseless sum of clipped observations is $O(\tau^2)$. Thus, the moments of $W_r/\tau$ of every fixed order are uniformly bounded. The normalized score $s_\tau/\tau$ is uniformly bounded by \eqref{tr:eq:uniform-density}.

At $\theta=0$, the joint triangular-array central limit theorem gives a centered bivariate normal limit for $(\sum_{a=1}^r W_{r,a}/\sqrt{rJ_r}, \sum_{a=1}^r s_{\tau,a}/\sqrt{rI_r})$, where $a$ indexes groups. The limiting variances are one and the correlation is $\lim_{r\to\infty}\sqrt{J_r/I_r}=1/\sqrt2$. By~\eqref{tr:eq:LAN-shrinking}, the limiting means are $(-h/(2\sqrt2),-h/2)$ under the null ($z=-h/2$) and $(h/(2\sqrt2),h/2)$ under the alternative ($z=h/2$), with unchanged covariance. Calibrating at the null quantiles gives the stated powers.
\end{proof}

\section{Experimental designs and numerical evaluation}\label{sec:experiment-details}
\subsection{Comparisons and calibration}\label{sec:numerics}
The data models, privacy guarantees, and statistics are defined in
Section~\ref{tr:sec:model}. All design parameters are public and fixed before
sampling. Parameter sweeps compare alternative statistical experiments. The threshold
$k_i=k^\star(n_i\varepsilon_i^2)$ follows Theorem~\ref{tr:thm:clipping};
Theorem~\ref{tr:thm:power} gives its linear-test local-power interpretation.
At finite separation, the likelihood-ratio and sum tests are calibrated
separately under their respective null distributions.

Write $\pi_P,\pi_V,\pi_\Sigma$ for the powers of the test based on a
privatized pooled statistic, the likelihood-ratio test of the separately
privatized center statistics, and the test based on summing those same
center statistics, respectively.
Then
\begin{equation}
 \pi_P-\pi_\Sigma=(\pi_P-\pi_V)+(\pi_V-\pi_\Sigma).
 \label{eq:power-decomposition}
\end{equation}
The second term is nonnegative by the Neyman--Pearson lemma for fixed
mechanisms. %The first compares the specified central-private and center-statistic experiments; its sign depends on the chosen mechanisms.  
The first compares testing power when observations are pooled before
privatization with testing power when each center separately privatizes
its statistic and the resulting statistics are used jointly.
Which procedure has higher power depends on the specified privacy
mechanisms. The likelihood-ratio statistic is $\Lambda(\mathbf T)=\sum_i\ell_i(T_i)$;
additional comparisons use $\sum_i\psi_{n_i c_i}(T_i)$.

\noindent\textbf{Balanced and unequal sizes.}
Figure~\ref{fig:partition-power}(a) uses $N=200$, $\Delta=0.2$,
$\varepsilon_i=0.5$, and $m\in\{1,2,4,5,10,20,25,50,100,200\}$.
At $m=1$ all coincident tests share one calculation. At $m=N$ each
observation is privatized separately. The nonprivate Gaussian power is
$\Phi(0.2\sqrt{200}-z_{.95})=0.881709$; the power of the test based on a
pooled statistic privatized once is $0.764019$.
Figure~\ref{fig:partition-power}(b) keeps $N=200,m=10,\varepsilon=0.5$
and uses five centers of size $20+j$ and five of size $20-j$,
$j=0,2,\ldots,18$. Thresholds adjust to these sizes. The central comparator
uses the same pooled sample size and budget throughout.

\noindent\textbf{Privacy-budget assignment.}
Figure~\ref{fig:budget-alignment} uses five centers of size $32$ and five
of size $8$. For $h\in\{0,1/8,\ldots,1\}$, five budgets equal
$0.5\,2^h$ and five equal $0.5\,2^{-h}$. A paired comparison assigns the
larger budgets to either the larger or the smaller centers, preserving
both multisets. Across $h$, the budgets have a fixed geometric mean and a varying
arithmetic mean. Each curve uses the likelihood-ratio test
of its specified continuous privatized statistics.

\noindent\textbf{Clipping choices.}
Figure~\ref{fig:clipping-power} crosses $m\in\{1,5,10,20,50\}$ with
common budgets $0.25,0.5,1$, retaining $N=200,\Delta=0.2$.
It compares $c_i=0.2 k^\star(n_i\varepsilon_i^2)$ with $c=0.05$,
$c=0.40$, and the symmetric clipping choice $c=\varepsilon$
from \citet{canonne2019structure}. For the last comparator, we use their clipping choice in our
likelihood-ratio test, with its own calibrated decision threshold.
The likelihood-ratio test is recalibrated at size $0.05$ for every choice.
The fixed $c=0.05$ exceeds the selected rule's power in five of fifteen
configurations. At $m=50,\varepsilon=0.5$, a separate grid of $95$
log-spaced thresholds in $[0.004,2]$, augmented by $k^\star(1)$ and
$0.2$, followed by bounded local refinement, selects $k\simeq0.19147$.
Its power is $0.222054$, compared with $0.221626$ at $k^\star(1)$.
This evaluates threshold sensitivity of the likelihood-ratio test;
Theorem~\ref{tr:thm:clipping} optimizes the linear criterion.

For the separate comparison across all 15 designs in Section~\ref{sec:testing-experiments}, we optimize Fisher information at $\theta=0$ and finite-sample likelihood-ratio power separately. For each objective, we start with 24 logarithmically spaced thresholds from $k^\star/4$ to $\max\{8k^\star,3\}$ and refine the best bracket by bounded optimization. We recalibrate the test at each threshold used to evaluate power. The repository's \texttt{extensions/results/} directory also reports the $N=1024$ comparison and median calibration and power evaluation times from 24 paired runs on one CPU thread. 

\subsection{Continuous densities, discrete convolutions, and simulation}
For the numerical normalization $U_i=T_i/c_i$,
\[
 U_i=\sum_j\psi_1(X_{ij}/k_i)+\trLap(2/\varepsilon_i).
\]
One bounded contribution is rounded to $M_g+1$ points on $[-1,1]$
using Gaussian-bin probabilities, including the clipping atoms.
A zero-padded fast Fourier transform computes its convolution power.
The Laplace convolution is evaluated continuously by exponential recurrences
for the density and cumulative distribution. Extreme cumulative tails below
$10^{-14}$ per side are trimmed to control Fourier roundoff.

For likelihood-ratio testing, each center's transformed distribution is
represented on a common grid with $Q_g+1$ points; tail atoms use probabilities
from the continuous center distribution. Discrete convolution followed by
boundary randomization gives size $0.05$ in the discretized experiment.
The numerical implementation inverts the monotone likelihood-ratio curves
for these Gaussian configurations; monotonicity is checked on the evaluated
grid. The strict-power theorem itself does not require monotonicity of the
interior likelihood ratio. Critical values are interpolated for independent
continuous-data evaluation. For the sum test, Gaussian-bin masses are
linearly deposited on a common grid in units of $T_i/\Delta=k_iU_i$;
independent Laplace noises are included through their exact characteristic
functions. Summing $U_i$ instead would change the test under unequal thresholds.

The resolutions are $(M_g,Q_g)=(512,8192),(1024,16384),(2048,32768)$.
Final changes in power are below $9.8\times10^{-8}$ for the balanced
comparison, $1.4\times10^{-7}$ for the unequal-size and budget-assignment
comparisons, and $1.3\times10^{-6}$ for the clipping-choice comparison.
These refinement differences provide empirical convergence diagnostics
for the evaluated grids.

Independent simulation uses $10^6$ replicates per hypothesis at balanced
$m\in\{10,20,25,50\}$ and $500{,}000$ per hypothesis for four heterogeneous
designs: equal sizes, the largest displayed size imbalance, and both extreme
budget assignments. Simulations do not select critical values.
%Reported Monte Carlo intervals have pointwise half-width $1.96\sqrt{\widehat p(1-\widehat p)/R}$ and exclude discretization error. The balanced null rejection rates range from $0.049774$ to $0.050381$; one alternative sum-test estimate at $m=20$ differs from the convolution value by approximately $2.9$ standard errors. 
For $R$ replicates, the Monte Carlo standard error is $\operatorname{SE}(\widehat p) =\sqrt{\widehat p(1-\widehat p)/R}$. It excludes discretization error. We report the signed discrepancy $(\widehat p-p_{\rm numerical})/
\operatorname{SE}(\widehat p)$. 
All outcomes are reported. The balanced and mean-estimation simulations use base seed $20261003$
with offsets $1000$ and $2000$; random designs use offset $800$.
Heterogeneous testing seeds start at $20264003$; individual case and
hypothesis offsets are stored with the numerical data.

\subsection{Evaluating the local-power expressions at finite sample sizes}\label{sec:finite-power-checks}

At reference location zero, compute $J$ from the analytic moments and $I$
from the full privatized density and its derivative, keeping thresholds
fixed. Evaluate $\Phi(\Delta\sqrt J-z_{.95})$ and
$\Phi(\Delta\sqrt I-z_{.95})$ at $\Delta=0.2$ for each design in panels (a) and (b) of Figure~\ref{fig:partition-power}. Density grids at $M_g=2048$ and $4096$
give a largest change in total Fisher information below $8.1\times10^{-6}$.
%Table~\ref{tab:approximation} reports maximum absolute differences from the numerically calibrated powers. The unequal-size sum-test maximum is $0.00153149$, so the rounded comparison uses $0.0016$. The repeated-center asymptotic theorem motivates these expressions; their finite-design errors are assessed numerically here.
Table~\ref{tab:approximation} reports maximum absolute differences from the
numerically calibrated powers. The balanced sum-test and likelihood-ratio
errors are below $0.0050$ and $0.0035$, respectively, and both errors are
below $0.0016$ on the unequal-size path. The unequal-size sum-test maximum
is $0.00153149$. The ratio $I/J$ of Fisher information to optimized linear
local efficacy increases from $1.004$ to $1.723$ between the central and
local endpoints. The repeated-center asymptotic theorem motivates these
expressions; their finite-design errors are assessed numerically here.

\subsection{Mean estimation and comparison of weights}\label{sec:weighting-components}
The exact risk and optimal weights are given in Theorem~\ref{tr:thm:mse}.
Figure~\ref{fig:partition-power}(c) uses $N=1000$, $\varepsilon=0.5$,
and each positive integer divisor $m$ of $N$. Part (d) fixes $m=10$,
uses sizes $(100+9j,100-j,\ldots,100-j)$ for $j=0,\ldots,99$, and
common budgets $0.005,0.05,0.5$. The plotted MSE ratio is $R_C/R_P$.

Figure~\ref{fig:heterogeneous-weights} fixes sizes
$(30,45,70,100,150,220,320,450,650,900)$, totaling $2935$.
In part (a) every center has the budget shown on the axis. In both panels, inverse-variance, sample-size, and equal weighting use $u_i=v_i^{-1}$, $u_i=n_i$, and $u_i=1$, respectively, with $w_i=u_i/\sum_j u_j$. 
% The minimum weights use $u_i=\min\{n_i,n_i^2\varepsilon^2\}$,
% the averaging component in \citet[Eq.~(8)]{li2024federated},
% applied to the same privatized means as all other rules. Their private
% truncation and source-selection steps are not used here.
% The variance-scaled minimum weights use
% $u_i^{(8)}=\min\{n_i,n_i^2\varepsilon_i^2/8\}$.
% Proposition~\ref{tr:prop:minweights} gives the $9/8$ bound for this latter rule.
For the Li et al. weights in panel (a), we use $u_i=\min\{n_i,n_i^2\varepsilon^2\}$ from the averaging step of \citet[Eq.~(8)]{li2024federated}. We omit their private truncation and source-selection steps so that all rules use the same privatized means. Our variance-scaled variant uses
$u_i^{(8)}=\min\{n_i,n_i^2\varepsilon_i^2/8\}$ and Proposition~\ref{tr:prop:minweights} gives the $9/8$
bound for this variant. 

Part (b) uses $\varepsilon_i(h)=g(\varepsilon_i^\star/g)^h$ for
$0\le h\le1$, where $\varepsilon^\star=(1.5,1,0.7,0.4,0.2,0.1,
0.05,0.025,0.015,0.008)$ and $g=0.1288359471$ is its geometric mean.
% Substituting separate $\varepsilon_i$ into the common-budget minimum rule
% is explicitly a heterogeneous-budget adaptation. At $h=1$, the MSE ratios
% of the unscaled minimum and variance-scaled minimum rules are $1.713$ and
% $1.032$, respectively. 
In panel (b), we adapt the Li et al. weights by replacing $\varepsilon$ with $\varepsilon_i(h)$. At $h=1$, the ratios of worst-case MSE to $R_C$ are $1.713$ for the Li et al. weights and $1.032$ for our variance-scaled variant. 
All displayed risks are analytic; $200{,}000$
independent Bernoulli--Laplace samples at $\theta=1/2$ check the equal,
sample-size, and inverse-variance formulas.

\noindent\textbf{Matched assignments and extreme examples.}\phantomsection\label{sec:matched-design}
Keep these same multisets of sizes and budgets and permute the budget
assignments. Theorem~\ref{tr:thm:assignment} identifies the opposite and
same orderings as the extrema of the optimal linear MSE. The sample-size
MSE is invariant to assignment, explaining its different relative losses
in Table~\ref{tab:assignments}. Equal weighting assigns substantial weight to a small center with a
very small privacy budget. In the same-order example, its MSE exceeds
the risk $1/4$ of the constant estimator $1/2$, illustrating the cost
of equal weighting in this extreme design.
Our variance-scaled variant remains close to the optimum in both
assignments. A seeded sample of $20{,}000$ permutations provides a numerical check
of the ordering proved in Theorem~\ref{tr:thm:assignment}.

\noindent\textbf{Projection.} For Figure~\ref{fig:heterogeneous-weights}(b), we project the final weighted estimate onto $[0,1]$ at $h\in\{0,0.5,1\}$ and
$\theta\in\{0,0.02,0.05,0.1,0.2,0.3,0.4,0.5\}$. We compute the projected MSE by numerically inverting the characteristic function of the weighted sum of the privatized center means. Symmetry gives the same risk at $1-\theta$. The repository's \texttt{estimation/results/} directory reports the risks before and after projection and the simulation checks.

\noindent\textbf{Random design sensitivity.}
For each $\varrho\in\{-0.8,0,0.8\}$ generate $500$ independent
20-center designs from independent standard normals $Z_i,W_i$, with $U_i^\circ=\Phi(Z_i)$ and $V_i^\circ=\Phi(\varrho Z_i+
\sqrt{1-\varrho^2}W_i)$, followed by
$n_i=\operatorname{round}(10\,100^{U_i^\circ})$ and
$\varepsilon_i=0.01\,200^{V_i^\circ}$. Each MSE is computed analytically conditional on the design. Figure~\ref{fig:random-configurations} shows variation across the synthetic designs. The broad ranges support a design-sensitivity analysis.

\noindent\textbf{UCI Heart Disease cohorts.}
For the four processed files in Section~\ref{sec:estimation-experiments}, we count a record as positive if \emph{num} exceeds zero. All outcomes are observed, and we retain records
with missing covariates. The observed proportions are $139/303$ (Cleveland), $106/294$ (Hungary), $115/123$ (Switzerland), and $149/200$ (VA Long Beach). With the records fixed and $\varepsilon=0.1$, the bias before projection relative to $509/920$ is $\sum_i w_i\bar X_i-509/920$, and the noise variance is $2\sum_i w_i^2/(n_i^2\varepsilon^2)$. We share only aggregate counts and derived results for these cohorts.

\subsection{Additional centers and stronger protection}
Figure~\ref{fig:risk-joining} uses the ten-center base configuration above
and adds new independent observations at a center with
$n_0\in[10,1000]$ and $\varepsilon_0\in[0.005,2]$ on logarithmic grids.
%Proposition~\ref{tr:prop:joining} gives the exact boundaries for compulsory
%equal and sample-size weighting and the decrease in optimal risk.
Proposition~\ref{tr:prop:joining} quantifies the decrease in worst-case MSE when we reoptimize the weights. It also gives the conditions under which adding a center increases the worst-case MSE under equal or sample-size weighting. 
All existing observations and mechanisms remain available.

Figure~\ref{fig:whole-center-extension} instead protects replacement of a
complete center dataset. It evaluates Proposition~\ref{tr:prop:whole} at
$N=1000$, common $\varepsilon=0.5$, and equal sizes $n_i=N/m$ with $m\mid N$, including the matched pooled comparator and the constant estimator $1/2$.
The protected group changes with the partition, so this is separate from
the main one-observation comparisons.

\subsection{Binary decisions}
Figure~\ref{fig:binary-sufficiency} illustrates Corollary~\ref{tr:cor:binary}
with Gaussian means $0$ or $0.32$. Each center forms a local level-$0.10$
upper-tail $z$-test decision and applies randomized response
\citep{warner1965randomized}, preserving it with probability
$a_i=e^{\varepsilon_i}/(1+e^{\varepsilon_i})$. Thus
\[
 p_{0i}=1-a_i+(2a_i-1)0.1,\quad
 p_{1i}=1-a_i+(2a_i-1)\Phi(0.32\sqrt{n_i}-z_{.9}).
\]
Five centers have $(n_i,\varepsilon_i)=(115+j,0.4\,2^{j/65})$
and five have $(115-j,0.4\,2^{-j/65})$, $j=0,\ldots,65$.
This mechanism protects replacement of a complete center dataset.
Enumeration of all $2^{10}$ vectors and boundary randomization give size
$0.05$ exactly. Common independent Bernoulli distributions make the count
sufficient at $j=0$. The independent decision combination is the
Chair--Varshney rule \citep{chair1986optimal}; local decision thresholds
and privacy mechanisms are fixed. It is distinct from the full
Test of Tests construction \citep{kazan2023test}.

%\subsection{Software and computing environment}\label{sec:software}
\subsection{Code, data, and computing environment}
\label{sec:software}
Code and data are available at
\mbox{\url{https://github.com/aminrahimian/opt-dp-inference-data-partitions}}. The numerical implementation is CPU-based and uses Python, NumPy, SciPy, pandas, and Matplotlib; PyMuPDF supports PDF inspection and export. The numerical verification environment uses Python~3.13.5,
NumPy~2.3.5, SciPy~1.17.0, pandas~2.2.3, Matplotlib~3.10.8, and PyMuPDF~1.26.7 on x86-64 Linux with an Intel Xeon Platinum~8573C CPU. No GPU is required. %The supplement records these dependencies and the execution commands. 
The repository records these dependencies and the execution commands. Hardware information for the archived Monte Carlo runs is unavailable.

For fixed clipping thresholds, constructing all center releases requires
one pass through the $N$ observations, hence $O(N)$ scalar operations.
Each center can accumulate its sum using $O(1)$ additional storage.
The $m$ releases require $O(m)$ storage at the analyst; computing the
inverse-variance weights and the resulting linear estimate requires
$O(m)$ operations. Numerical likelihood calibration additionally depends
on the convolution grids specified above.

\section{Numerical verification}\label{sec:verification}
\begin{table}[htbp]\centering
\caption{Maximum absolute differences between local-power expressions and numerically calibrated powers in panels (a) and (b)
of Figure~\ref{fig:partition-power}. The table reports numerically evaluated discrepancies for the displayed
finite designs.}\label{tab:approximation}
\begin{tabular}{lrr}\toprule
Design & Sum test & Likelihood-ratio test \\ \midrule
Balanced sizes & 0.00485508 & 0.00348368 \\
Unequal sizes & 0.00153149 & 0.00137553 \\
\bottomrule\end{tabular}\end{table}
\begin{table}[htbp]\centering
\caption{Powers for balanced Gaussian designs, $N=200$, $\Delta=0.2$, $\varepsilon=0.5$, and size $0.05$. The reference power for the test based on a pooled statistic privatized once is $0.764019$. The three tests use the same privatized center statistics.}\label{tab:power}
\begin{tabular}{rrrrr}\toprule
$m$ & $n_i$ & Likelihood ratio & Sum & Clipped sum \\ \midrule
1 & 200 & 0.764019 & 0.764019 & 0.764019 \\
2 & 100 & 0.690321 & 0.688974 & 0.688974 \\
4 & 50 & 0.591490 & 0.582049 & 0.582049 \\
5 & 40 & 0.555573 & 0.541952 & 0.541978 \\
10 & 20 & 0.439575 & 0.411449 & 0.417616 \\
20 & 10 & 0.331466 & 0.293942 & 0.320023 \\
25 & 8 & 0.300804 & 0.262261 & 0.293326 \\
50 & 4 & 0.221626 & 0.185209 & 0.220688 \\
100 & 2 & 0.165906 & 0.135704 & 0.165869 \\
200 & 1 & 0.129208 & 0.105035 & 0.129208 \\
\bottomrule\end{tabular}\end{table}
\clearpage
\begin{table}[htbp]\centering
\caption{Assignment of the fixed multisets in Table~\ref{tab:base}. Absolute worst-case MSEs and ratios to the inverse-variance MSE are shown together. The same-order equal-weight case is deliberately extreme; its MSE exceeds the constant estimator's $1/4$. Our variance-scaled variant remains near the optimum in both assignments.}\label{tab:assignments}
\begin{tabular}{llrr}\toprule
Assignment & Weighting rule & MSE & MSE / optimum \\ \midrule
Opposite ordering & Inverse-variance (optimal) & 0.000689331 & 1.000 \\
 & Sample-size & 0.005240414 & 7.602 \\
 & Equal & 0.001184093 & 1.718 \\
 & Li et al. weights & 0.001180693 & 1.713 \\
 & Variance-scaled variant & 0.000711394 & 1.032 \\
Same ordering & Inverse-variance (optimal) & 0.000104517 & 1.000 \\
 & Sample-size & 0.005240414 & 50.139 \\
 & Equal & 0.398796908 & 3815.617 \\
 & Li et al. weights & 0.000135403 & 1.296 \\
 & Variance-scaled variant & 0.000107919 & 1.033 \\
\bottomrule\end{tabular}\end{table}
\begin{table}[htbp]\centering
\caption{Ten-center base design, $N=2935$. Sizes and budgets are oppositely ordered. The final column gives the minimum-MSE fixed linear weights for this assignment. Reversing the budget assignment preserves both multisets.}\label{tab:base}
\begin{tabular}{rrrrr}\toprule
$i$ & $n_i$ & $\varepsilon_i$ & $v_i$ & $w_i^\star$ \\ \midrule
1 & 30 & 1.5 & 0.009321 & 0.07395 \\
2 & 45 & 1 & 0.006543 & 0.10535 \\
3 & 70 & 0.7 & 0.004404 & 0.15651 \\
4 & 100 & 0.4 & 0.003750 & 0.18382 \\
5 & 150 & 0.2 & 0.003889 & 0.17726 \\
6 & 220 & 0.1 & 0.005269 & 0.13084 \\
7 & 320 & 0.05 & 0.008594 & 0.08021 \\
8 & 450 & 0.025 & 0.016358 & 0.04214 \\
9 & 650 & 0.015 & 0.021423 & 0.03218 \\
10 & 900 & 0.008 & 0.038858 & 0.01774 \\
\bottomrule\end{tabular}\end{table}
\clearpage
\begin{table}[htbp]\centering
\caption{Finite-sample threshold comparison for the likelihood-ratio test at size $0.05$. Positive differences favor fixed $c=0.05$; they occur in five of fifteen designs. $N=200$ and $\Delta=0.2$ throughout.}\label{tab:clipping-choices}
\begin{tabular}{rrrrr}\toprule
$\varepsilon$ & $m$ & Power at $k^\star$ & Power at $c=0.05$ & Difference \\ \midrule
0.25 & 1 & 0.591708 & 0.578810 & -0.012897 \\
0.25 & 5 & 0.327724 & 0.328395 & +0.000671 \\
0.25 & 10 & 0.241069 & 0.241685 & +0.000616 \\
0.25 & 20 & 0.178271 & 0.178354 & +0.000083 \\
0.25 & 50 & 0.125091 & 0.124781 & -0.000310 \\
0.5 & 1 & 0.764019 & 0.713784 & -0.050235 \\
0.5 & 5 & 0.555573 & 0.545973 & -0.009599 \\
0.5 & 10 & 0.439575 & 0.437794 & -0.001781 \\
0.5 & 20 & 0.331466 & 0.332151 & +0.000686 \\
0.5 & 50 & 0.221626 & 0.221914 & +0.000288 \\
1 & 1 & 0.838497 & 0.758125 & -0.080372 \\
1 & 5 & 0.740984 & 0.698367 & -0.042617 \\
1 & 10 & 0.661005 & 0.636853 & -0.024151 \\
1 & 20 & 0.557814 & 0.548067 & -0.009746 \\
1 & 50 & 0.408899 & 0.408416 & -0.000483 \\
\bottomrule\end{tabular}\end{table}
\begin{table}[htbp]\centering
\caption{Independent mean-estimation simulation at $\theta=1/2$ for the base design. Each estimate uses $200{,}000$ Bernoulli--Laplace samples. SE is the empirical standard error of the average squared error.}\label{tab:mean-mc}
\begin{tabular}{lrrr}\toprule
Weights & Analytic MSE & Simulated MSE & SE \\ \midrule
Inverse-variance (optimal) & 0.00068933 & 0.00068864 & 0.00000224 \\
Sample-size & 0.00524041 & 0.00526499 & 0.00002217 \\
Equal & 0.00118409 & 0.00118596 & 0.00000419 \\
\bottomrule\end{tabular}\end{table}
\clearpage
\begin{longtable}{llrrrr}
\caption{Balanced-design simulation, $10^6$ samples per hypothesis and partition. SE is the Monte Carlo standard error. Difference is simulated minus numerical. Numerical targets are $0.05$ under the null and the calibrated powers under the alternative.}\label{tab:mc}\\
\toprule Design & Test/hypothesis & Numerical & Simulated & SE & Difference/SE \\ \midrule\endfirsthead
\toprule Design & Test/hypothesis & Numerical & Simulated & SE & Difference/SE \\ \midrule\endhead
$m=10$ & LR/H0 & 0.050000 & 0.049961 & 0.000218 & -0.18 \\
$m=10$ & Sum/H0 & 0.050000 & 0.050136 & 0.000218 & +0.62 \\
$m=10$ & Clipped sum/H0 & 0.050000 & 0.050054 & 0.000218 & +0.25 \\
$m=20$ & LR/H0 & 0.050000 & 0.050381 & 0.000219 & +1.74 \\
$m=20$ & Sum/H0 & 0.050000 & 0.050348 & 0.000219 & +1.59 \\
$m=20$ & Clipped sum/H0 & 0.050000 & 0.050321 & 0.000219 & +1.47 \\
$m=25$ & LR/H0 & 0.050000 & 0.050202 & 0.000218 & +0.93 \\
$m=25$ & Sum/H0 & 0.050000 & 0.050226 & 0.000218 & +1.03 \\
$m=25$ & Clipped sum/H0 & 0.050000 & 0.050134 & 0.000218 & +0.61 \\
$m=50$ & LR/H0 & 0.050000 & 0.049873 & 0.000218 & -0.58 \\
$m=50$ & Sum/H0 & 0.050000 & 0.049778 & 0.000217 & -1.02 \\
$m=50$ & Clipped sum/H0 & 0.050000 & 0.049774 & 0.000217 & -1.04 \\
$m=10$ & LR/H1 & 0.439575 & 0.439688 & 0.000496 & +0.23 \\
$m=10$ & Sum/H1 & 0.411449 & 0.411782 & 0.000492 & +0.68 \\
$m=10$ & Clipped sum/H1 & 0.417616 & 0.418192 & 0.000493 & +1.17 \\
$m=20$ & LR/H1 & 0.331466 & 0.331147 & 0.000471 & -0.68 \\
$m=20$ & Sum/H1 & 0.293942 & 0.292624 & 0.000455 & -2.90 \\
$m=20$ & Clipped sum/H1 & 0.320023 & 0.319167 & 0.000466 & -1.84 \\
$m=25$ & LR/H1 & 0.300804 & 0.300731 & 0.000459 & -0.16 \\
$m=25$ & Sum/H1 & 0.262261 & 0.261548 & 0.000439 & -1.62 \\
$m=25$ & Clipped sum/H1 & 0.293326 & 0.293373 & 0.000455 & +0.10 \\
$m=50$ & LR/H1 & 0.221626 & 0.221724 & 0.000415 & +0.24 \\
$m=50$ & Sum/H1 & 0.185209 & 0.185116 & 0.000388 & -0.24 \\
$m=50$ & Clipped sum/H1 & 0.220688 & 0.220839 & 0.000415 & +0.36 \\
\bottomrule\end{longtable}
\begin{longtable}{llrrrr}
\caption{Heterogeneous-design simulation, $500{,}000$ samples per hypothesis and design. SE is the Monte Carlo standard error. Difference is simulated minus numerical. Numerical targets are $0.05$ under the null and the calibrated powers under the alternative.}\label{tab:new-mc}\\
\toprule Design & Test/hypothesis & Numerical & Simulated & SE & Difference/SE \\ \midrule\endfirsthead
\toprule Design & Test/hypothesis & Numerical & Simulated & SE & Difference/SE \\ \midrule\endhead
Sizes $j=0$ & LR/H0 & 0.050000 & 0.050132 & 0.000309 & +0.43 \\
Sizes $j=0$ & Sum/H0 & 0.050000 & 0.050160 & 0.000309 & +0.52 \\
Sizes $j=0$ & LR/H1 & 0.439575 & 0.439596 & 0.000702 & +0.03 \\
Sizes $j=0$ & Sum/H1 & 0.411449 & 0.411534 & 0.000696 & +0.12 \\
Sizes $j=18$ & LR/H0 & 0.050000 & 0.050356 & 0.000309 & +1.15 \\
Sizes $j=18$ & Sum/H0 & 0.050000 & 0.050098 & 0.000309 & +0.32 \\
Sizes $j=18$ & LR/H1 & 0.531967 & 0.532390 & 0.000706 & +0.60 \\
Sizes $j=18$ & Sum/H1 & 0.516669 & 0.516518 & 0.000707 & -0.21 \\
Same order & LR/H0 & 0.050000 & 0.050288 & 0.000309 & +0.93 \\
Same order & Sum/H0 & 0.050000 & 0.050406 & 0.000309 & +1.31 \\
Same order & LR/H1 & 0.642301 & 0.642424 & 0.000678 & +0.18 \\
Same order & Sum/H1 & 0.637339 & 0.637678 & 0.000680 & +0.50 \\
Opposite order & LR/H0 & 0.050000 & 0.050388 & 0.000309 & +1.25 \\
Opposite order & Sum/H0 & 0.050000 & 0.050600 & 0.000310 & +1.94 \\
Opposite order & LR/H1 & 0.347438 & 0.346992 & 0.000673 & -0.66 \\
Opposite order & Sum/H1 & 0.313848 & 0.312752 & 0.000656 & -1.67 \\
\bottomrule\end{longtable}

\clearpage
\renewcommand{\thefigure}{S\arabic{figure}}\setcounter{figure}{0}
\renewcommand{\theHfigure}{supp.\arabic{figure}}
\section{Additional numerical comparisons}\label{sec:additional-figures}
\begin{figure}[htbp]\centering
\includegraphics[width=\textwidth]{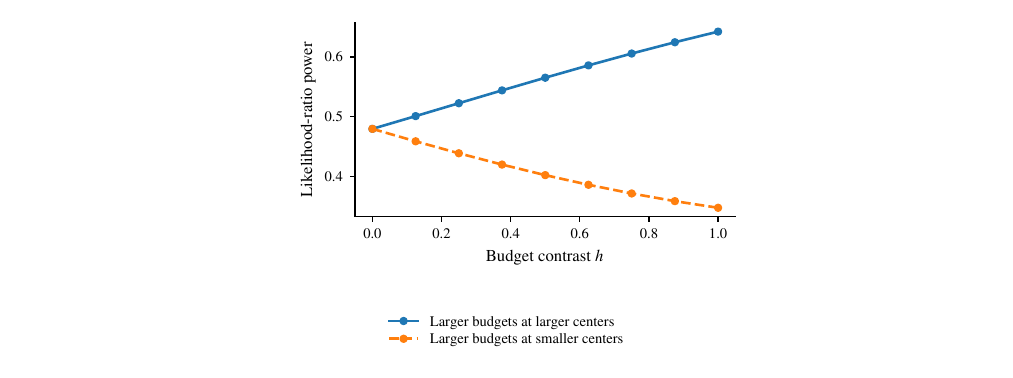}
\caption{\TrCaptionSOne}\label{fig:budget-alignment}
\end{figure}
\begin{figure}[htbp]\centering
\includegraphics[width=\textwidth]{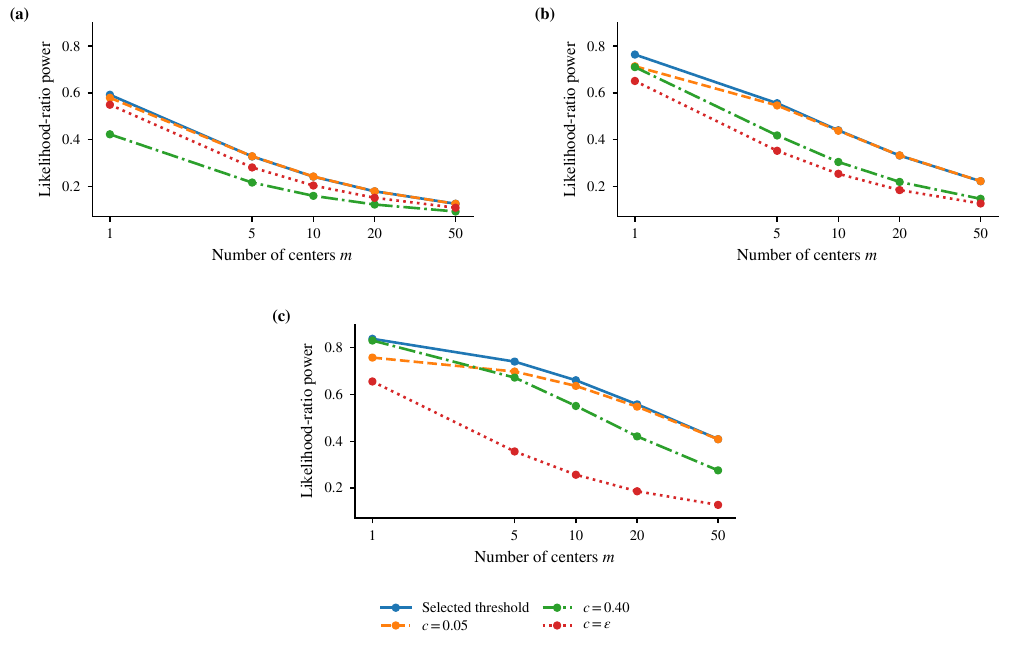}
\caption{\TrCaptionSTwo}\label{fig:clipping-power}
\end{figure}
\clearpage
\begin{figure}[htbp]\centering
\includegraphics[width=\textwidth]{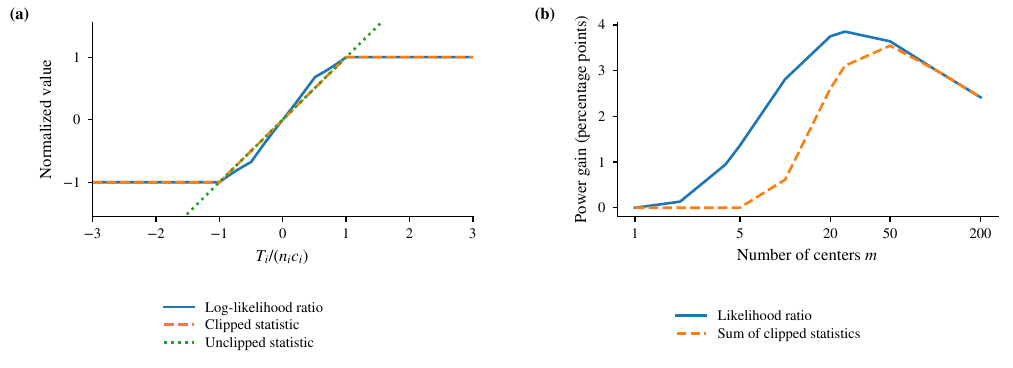}
\caption{\TrCaptionSThree}\label{fig:release-saturation}
\end{figure}
\begin{figure}[htbp]\centering
\includegraphics[width=\textwidth]{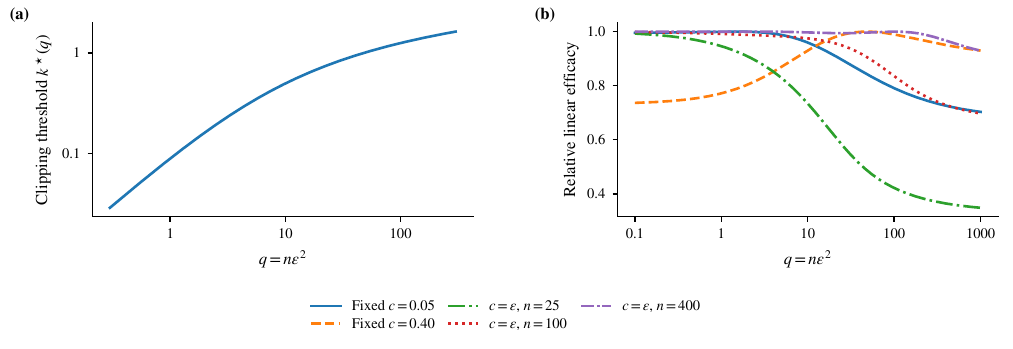}
\caption{\TrCaptionSFour}\label{fig:efficacy-support}
\end{figure}
\clearpage
\begin{figure}[htbp]\centering
\includegraphics[width=\textwidth]{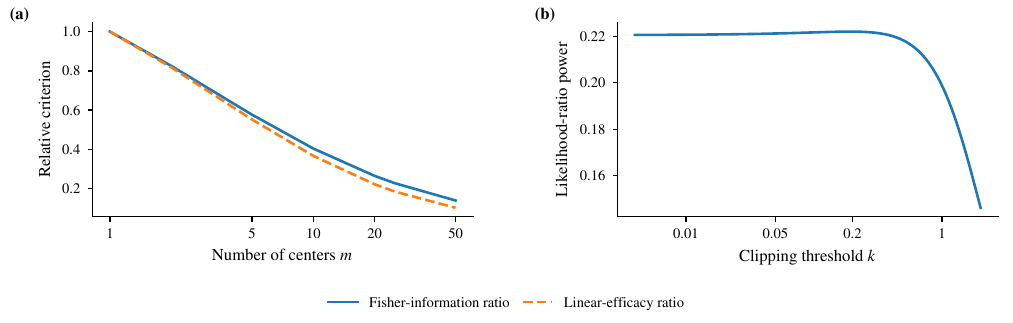}
\caption{\TrCaptionSFive}\label{fig:criteria}
\end{figure}
\begin{figure}[htbp]\centering
\includegraphics[width=\textwidth]{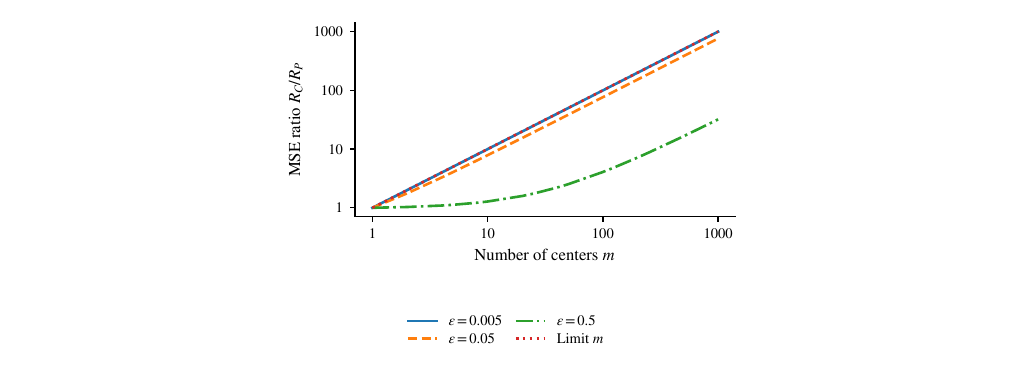}
\caption{\TrCaptionSSix}\label{fig:balanced-MSE-ratio}
\end{figure}
\clearpage
\begin{figure}[htbp]\centering
\includegraphics[width=\textwidth]{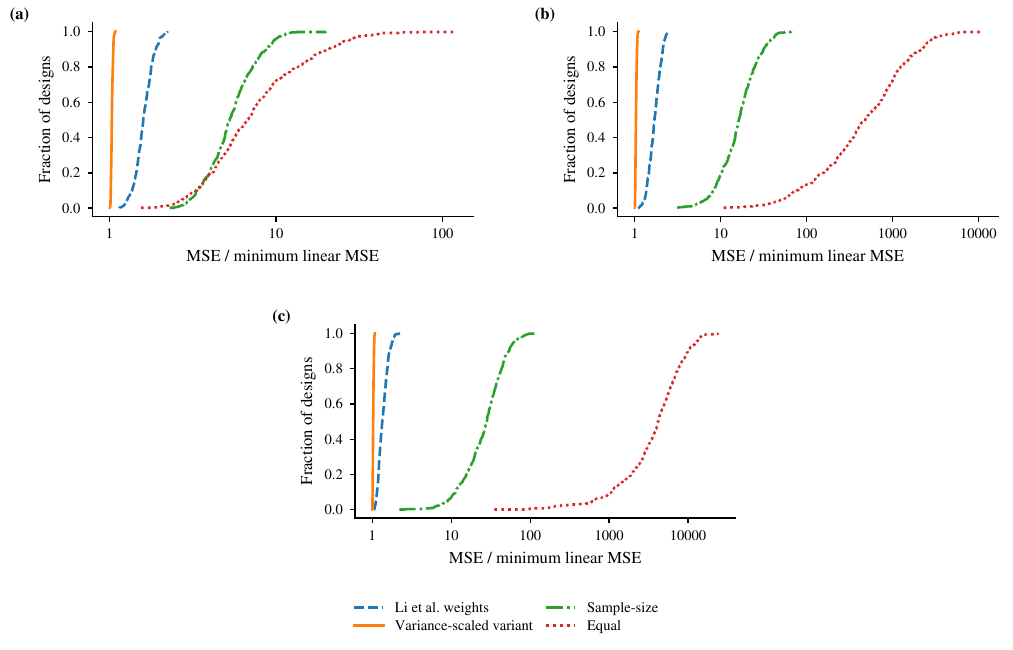}
\caption{\TrCaptionSSeven}\label{fig:random-configurations}
\end{figure}
\clearpage
\begin{figure}[htbp]\centering
\includegraphics[width=\textwidth]{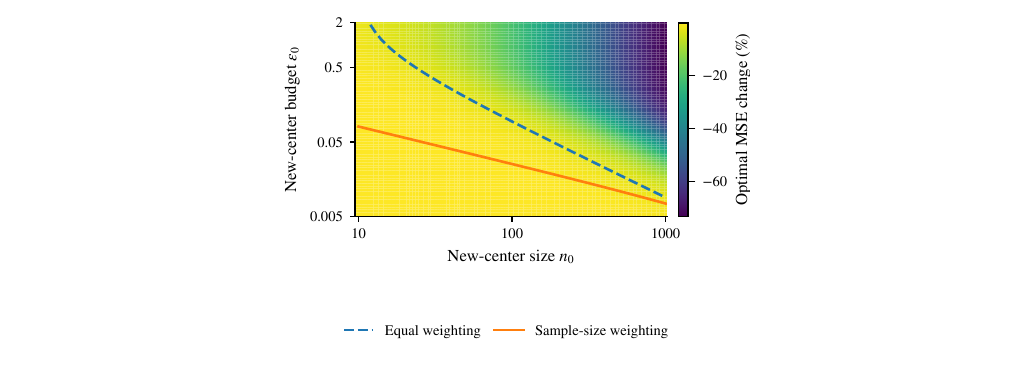}
\caption{\TrCaptionSEight}\label{fig:risk-joining}
\end{figure}
\clearpage
\begin{figure}[htbp]\centering
\includegraphics[width=\textwidth]{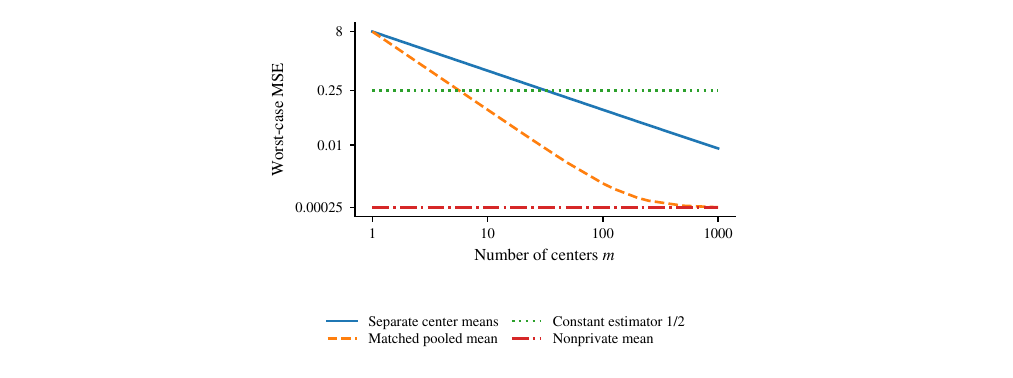}
\caption{\TrCaptionSNine}\label{fig:whole-center-extension}
\end{figure}
\begin{figure}[htbp]\centering
\raisebox{.16\textwidth}{\rotatebox[origin=c]{90}{
\footnotesize Power gain over count test}}\hspace{2pt}%
\includegraphics[width=.44\textwidth,
trim=147bp 0 125bp 0,clip]{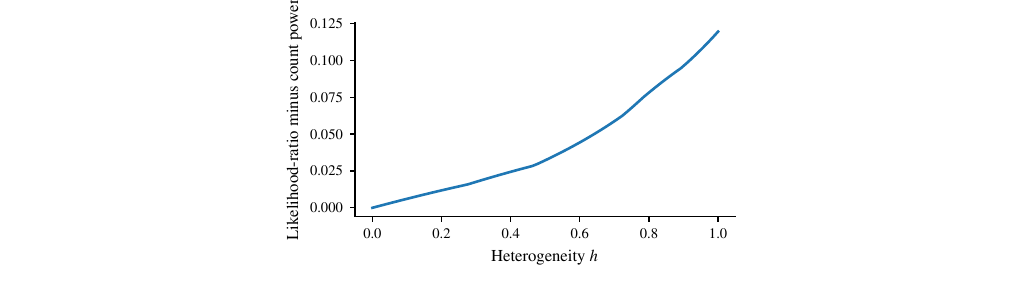}
\caption{\TrCaptionSTen}\label{fig:binary-sufficiency}
\end{figure}
\clearpage

\end{document}